\documentclass[final,3p,times]{elsarticle}

\usepackage{amssymb}
\usepackage{amsmath}
\usepackage{amsthm}
\usepackage{amsfonts}
\usepackage{booktabs}
\usepackage{caption}
\usepackage{graphicx}
\usepackage{subcaption}
\usepackage{float} 
\usepackage{graphicx}
\usepackage{appendix}
\usepackage{array}     
\usepackage{makecell} 
 \usepackage{booktabs}

\usepackage{mathrsfs}
\usepackage[numbers]{natbib}
\usepackage[numbers,sort&compress]{natbib}
\usepackage{enumitem}
\usepackage{subcaption}
\usepackage[colorlinks=true, linkcolor=blue, citecolor=red, urlcolor=magenta]{hyperref}
\usepackage{amsmath,amsthm}
\usepackage{amsmath} 
\newtheorem{theorem}{Theorem}[section]
\newtheorem{lemma}[theorem]{Lemma}

\theoremstyle{definition}

\newtheorem{assumption}{Assumption}[section]
\newtheorem{remark}{Remark}[section]

\numberwithin{equation}{section}
\biboptions{numbers,sort&compress}

 \usepackage{lineno}

\begin{document}
\begin{frontmatter}



\title{Long-term dynamics of a class of stochastic two-strain epidemic models with two-stage vaccination} 
\author{Hong Qiu\footnote{Corresponding authors: Hong Qiu: qiuhong1003@163.com, hqiu@cauc.edu.cn}, Jiaxue Fu\footnote{Jiaxue Fu: jiaxue1118@163.com}
\\
 {\footnotesize\textsl{College of Science, Civil Aviation University of China, Tianjin 300300, P.R. China}}}

\graphicspath{{P6/}}


\begin{abstract}
This paper studies the long-term dynamics of a class of stochastic
two-strain epidemic models with unidirectional strain conversion.
The model incorporates a general incidence function, white noise, and finite-state Markovian switching.
Owing to the unidirectional conversion between the two strains, the full model cannot be treated as a Kolmogorov system
in which renders its
analysis more difficult than that of the two-strain models previously
studied in the literature. By analyzing the boundary systems and
defining three thresholds $\lambda_1$, $\lambda_{\phi}$, and
$\lambda_{1|\phi}$, we characterize three types of long-time behavior
of the two strains. When strain~1 becomes extinct and the remaining components persist,
we construct a new logarithmic Lyapunov function with a positively
weighted correction $\ln[I_2/(1+N)]$. This correction makes the
singular influx term $\rho(r)I_1/I_2$ contribute nonnegatively to
the drift. In coexistence situation, we use the same argument
to derive a finite-time Foster--Lyapunov drift inequality from
the positivity of the invasion rate of strain~1 under every
ergodic stationary distribution on the invariant face $I_1=0$. Numerical examples
illustrate the threshold classification and examine how infection
noise intensities affect the thresholds and long-term outcomes.
\begin{keyword}
Two-strain epidemic model \sep 
Markovian switching \sep 
Persistence\sep 
Extinction \sep 
Invariant measure
\end{keyword}


\end{abstract}
\end{frontmatter}

\section{Introduction}
Infectious diseases such as influenza, dengue, COVID-19 and HIV are not caused by a single type of pathogen, but may instead be transmitted by several strains, serotypes or variants circulating together \cite{pazbailey2024,carabelli2023,williams2023}. Dengue virus exists as four serotypes. Antibody-dependent
enhancement between serotypes can aggravate clinical outcomes and
complicates the design of tetravalent vaccines \cite{pazbailey2024}.
Since late 2020, several variants of concern of SARS-CoV-2 have emerged in
succession, with mutations in the spike protein altering viral
transmissibility and antigenicity and driving immune escape
\cite{carabelli2023}. New subtypes and recombinant forms of
HIV-1 continue to appear, affecting disease progression, resistance to
antiretroviral therapy and vaccine development \cite{williams2023}. Global records of 12,102 outbreaks between 1980 and 2013 show significant increases in the total number of outbreaks and in the number and diversity of pathogens \cite{smith2014}. Therefore,
mathematical models that explicitly incorporate the interaction and
conversion mechanisms among strains are a prerequisite for understanding
the transmission dynamics of multi-strain diseases and for evaluating
vaccine-update and treatment strategies.

Because transmission processes and interventions cannot be tested reproducibly in human populations, mathematical models have become a primary tool for understanding transmission mechanisms and comparing control measures. Kermack
and McKendrick \cite{kermack1927} divided the population into susceptible, infected and removed classes in 1927, establishing the SIR paradigm from which a large family of compartmental models has since grown, incorporating latency,
waning immunity, vaccination and other interventions
\cite{hethcote2000,martcheva2015}.

Vaccination is among the most effective of these interventions
\cite{shattock2024}, and most schedules require two or more doses: hepatitis B vaccine is given in three doses \cite{whohepb2017}, and COVID-19 vaccines in two doses plus a booster \cite{andrews2022}. First-dose protection is incomplete and wanes over time and with pathogen evolution, so that some partially vaccinated individuals return to susceptibility \cite{andrews2022}.
A vaccinated/unvaccinated dichotomy therefore cannot capture this
heterogeneity: unvaccinated, partially vaccinated and fully vaccinated states must be distinguished. We describe vaccination by $S\to V_1\to V_2$, with susceptibles entering $V_1$ at rate $\alpha$, individuals in $V_1$ moving to the second-dose compartment $V_2$ at rate $\omega$ or returning to $S$ at rate
$\sigma$ \cite{hieu2024,niu2024}, doses after the first are aggregated in $V_2$, and no return flow from $V_2$ is included.

Regarding multi-strain interactions, several mathematical frameworks have used dynamical-systems methods to study cross-immunity, competitive exclusion and
coexistence \cite{park2024,songsalako2024}. One important mechanism is
unidirectional conversion between strains: under antibiotic or antiviral
treatment pressure, a drug-sensitive strain may mutate into a drug-resistant
strain, so that the two infected classes are linked by a sustained
unidirectional influx \cite{kuddus2023,song2024}. Building on this mechanism, Kuddus et al. \cite{kuddus2021} carried out a
deterministic analysis of the model, characterizing the disease-free
equilibrium, the two single-strain endemic equilibria and the coexistence
equilibrium of the two strains. Tithi, Paul and Kuddus \cite{tithi2023} went further
and incorporated both double-dose vaccination and strain conversion into a
two-strain SIR model. Retaining this compartmental structure but replacing the
bilinear incidence rate with a general incidence rate
, we obtain the deterministic model
\begin{equation}
\left\{
\begin{aligned}
\mathrm{d}S(t) &= \left[\Lambda
 - \frac{S(t)I_1(t)}{F(S(t),I_1(t))}
 - \frac{S(t)I_2(t)}{F(S(t),I_2(t))}
 - (\alpha + \mu)S(t) + \sigma V_1(t)\right]\mathrm{d}t\\
\mathrm{d}V_1(t) &= \left[\alpha S(t) - (\sigma + \omega + \mu)V_1(t)\right]\mathrm{d}t,\\
\mathrm{d}V_2(t) &= \left[\omega V_1(t) - (\kappa + \mu)V_2(t)\right]\mathrm{d}t\\
\mathrm{d}I_1(t) &= \left[\frac{S(t)I_1(t)}{F(S(t),I_1(t))}
 - (\delta + \psi_1 + \rho + \mu)I_1(t)\right]\mathrm{d}t\\
\mathrm{d}I_2(t) &= \left[\frac{S(t)I_2(t)}{F(S(t),I_2(t))} + \rho I_1(t)
 - (\psi_2 + \mu + \gamma)I_2(t)\right]\mathrm{d}t\\
\mathrm{d}R(t) &= \left[\delta I_1(t) + \gamma I_2(t) + \kappa V_2(t)
 - \mu R(t)\right]\mathrm{d}t,
\end{aligned}
\right.
\label{1.1}
\end{equation}
Here $S,V_1,V_2,I_1,I_2$ and $R$ denote the numbers of susceptible
individuals, first-dose vaccinees, individuals who have completed both doses,
individuals infected by the first and second strains, and recovered
individuals, respectively; $I_1$ corresponds to the drug-sensitive strain and
$I_2$ to the drug-resistant strain. $\Lambda$ is the recruitment rate into the
susceptible compartment, through birth and immigration, and $\mu$ is the
natural death rate common to the six continuous compartments. The vaccination
process is described by three rates: $\alpha$ is the rate at which susceptibles
receive the first dose, $\omega$ the rate at which first-dose vaccinees
complete the second dose or booster, and $\sigma$ the rate at which first-dose
vaccinees who do not complete the full schedule return to the susceptible
compartment, reflecting incomplete or waning protection after the first dose.
$\kappa$ is the rate at which fully vaccinated individuals leave $V_2$.
$\delta$ and $\gamma$ are the recovery rates of individuals infected by the
first and second strains, respectively, and $\psi_1,\psi_2$ the corresponding
disease-induced death rates.
$\rho>0$ is the unidirectional conversion rate from the first strain to the
second. The incidence rate is $\frac{S(t)I(t)}{F(S(t),I(t))}$, whose general
assumptions are given in Section~2. 

The deterministic model describes transmission with constant coefficients, yet
contact and removal rates fluctuate continuously with meteorological
conditions, the intensity of interventions and population behaviour. The
standard way to capture such small continuous perturbations is to introduce
multiplicative white noise driven by Brownian motion, which turns the ordinary
differential equations into stochastic differential equations
\cite{gray2011,mao2006}.

On the other hand, seasonal change, adjustments of control policy or shifts in
the state of medical resources can make the transmission environment jump
between a finite number of discrete states. Such large perturbations are not
adequately described by Brownian motion. They are better captured by a finite state continuous time Markov chain that together with white noise forms a switching diffusion system \cite{mao2006,yin2010}.
Epidemic models incorporating both types of random perturbation have been
studied: El Koufi et al. \cite{elkoufi2021} derived extinction and mean
persistence conditions for a switched SIRS model with two diseases; Hieu et al.
\cite{hieu2024} analyzed an SIRS model with imperfect vaccination and random
switching; Sabbar and Aldosary \cite{sabbar2026} examined competitive exclusion
and mean coexistence in an SIS model with a co-infection compartment,
Crowley--Martin incidence, Markov switching and L\'evy jumps; and Hening et al.
\cite{hening2025} obtained a single-threshold classification of the long-time
behaviour of an SIQRS model with both white noise and switching.

We now introduce both types of random perturbation into the deterministic model
(\ref{1.1}), and since $R$ receives only the three inflows
above and appears in no other equation, it is omitted in what follows. To simplify the notation, let $c_1(r(t)) = \sigma(r(t)) + \omega(r(t)) + \mu(r(t)), c_2(r(t)) = \kappa(r(t)) + \mu(r(t)),c_3(r(t)) = \delta(r(t)) + \psi_1(r(t)) + \rho(r(t)) + \mu(r(t)), c_4(r(t)) = \psi_2(r(t)) + \mu(r(t)) + \gamma(r(t)) $ . We thus
obtain

\begin{equation}\label{1.4}
\left\{
\begin{aligned}
\mathrm{d}S(t)={}&\left[\Lambda(r(t))
 -\frac{S(t)I_1(t)}{F(S(t),I_1(t),r(t))}
 -\frac{S(t)I_2(t)}{F(S(t),I_2(t),r(t))}
 -(\alpha(r(t))+\mu(r(t)))S(t)+\sigma(r(t))V_1(t)\right]\mathrm{d}t
 +\sigma_1(r(t))S(t)\,\mathrm{d}W_1,\\
\mathrm{d}V_1(t)={}&\left[\alpha(r(t))S(t)-c_1(r(t))V_1(t)\right]\mathrm{d}t
 +\sigma_2(r(t))V_1(t)\,\mathrm{d}W_2,\\
\mathrm{d}V_2(t)={}&\left[\omega(r(t))V_1(t)-c_2(r(t))V_2(t)\right]\mathrm{d}t
 +\sigma_3(r(t))V_2(t)\,\mathrm{d}W_3,\\
\mathrm{d}I_1(t)={}&\left[\frac{S(t)I_1(t)}{F(S(t),I_1(t),r(t))}-c_3(r(t))I_1(t)\right]\mathrm{d}t
 +\sigma_4(r(t))I_1(t)\,\mathrm{d}W_4,\\
\mathrm{d}I_2(t)={}&\left[\frac{S(t)I_2(t)}{F(S(t),I_2(t),r(t))}+\rho(r(t))I_1(t)-c_4(r(t))I_2(t)\right]\mathrm{d}t
 +\sigma_5(r(t))I_2(t)\,\mathrm{d}W_5.
\end{aligned}
\right.
\end{equation}
where \(\sigma_i \neq 0\) for \(i = 1, \dots, 5\), and the other parameters are same in  (\ref{1.1}).
Throughout, all random elements are defined on a complete filtered probability
space $(\Omega,\mathcal F,\{\mathcal F_t\}_{t\ge0},\mathbb{P})$ satisfying the usual
conditions. The switching mechanism is described by a right-continuous
time-homogeneous Markov chain $\{r(t),\,t\ge0\}$ whose state space is the finite
set $\mathcal M=\{1,\ldots,m\}$. Its generator is denoted by
$Q=(q_{k\ell})_{m\times m}$, and $Q$ is assumed to be irreducible. Under this
assumption $r$ admits exactly one stationary probability vector
$\varpi=(\varpi_1,\ldots,\varpi_m)$, namely the normalized element of the null
space of $Q$:
$$
\varpi Q=0,\qquad \varpi_k>0,\qquad \sum_{k}\varpi_k=1 .
$$
Let $W_1,\ldots,W_5$ be mutually independent standard Brownian motions, taken
independent of $r$ as well. By definition, for $k\ne\ell$ the transition probabilities of $\{r(t)\}$ over
an interval of length $\Delta$ satisfy
\begin{equation}\label{eq:markovjump-en}
\left\{\begin{aligned}
\mathbb{P}\{r(t+\Delta)=\ell\mid r(t)=k,\ \mathcal F_t\}&=q_{k\ell}\Delta+o(\Delta),\\
\mathbb{P}\{r(t+\Delta)=k\mid r(t)=k,\ \mathcal F_t\}&=1+q_{kk}\Delta+o(\Delta),
\end{aligned}\right.
\end{equation}
where $q_{kk}=-\sum_{\ell\ne k}q_{k\ell}$ and $-q_{kk}$ is the total
rate of leaving state $k$.

The threshold analysis in this paper builds on the boundary approach
developed for stochastic Kolmogorov systems. Hening and
Nguyen~\cite{Hening2018} characterized coexistence and extinction
in terms of invariant measures on the boundary and the associated
average per-capita growth rates. Bena\"{\i}m~\cite{benaim2023}
gave a systematic account of stochastic persistence theory.
Applications of this boundary approach to stochastic ecological
models can be found in
\cite{zou2021,hening2022classification,hening2023plankton,liu2024}.

For single-strain epidemic models with general incidence, vaccination
and regime switching, Nguyen, Yin and Zhu~\cite{nguyen2020} studied
extinction, persistence and convergence in distribution by combining
the ergodicity of the disease-free boundary process with estimates
for solutions over long but finite time intervals. Hieu
et al.~\cite{hieu2024} and Hening et al.~\cite{hening2025} used
related arguments for an SIRS model with incomplete vaccination
and an SIQRS model with white noise and environmental switching,
respectively. In these single-strain models, the threshold is the
average logarithmic growth rate of the infection under the
disease-free stationary distribution. In our two-strain model,
this distribution yields two invasion rates, one for each strain.
When the second strain persists on the boundary where the first
strain is absent, its stationary distribution yields a third
threshold, the invasion rate of the first strain in the presence
of the second.

In the stochastic Kolmogorov framework, the multiplicative structure
allows the logarithmic drift to be averaged over boundary stationary
laws. In our model, the one-way influx into strain~2 introduces
the singular term $\rho(r)I_1/I_2$ into its logarithmic drift.
This term has no continuous extension to the disease-free boundary
and therefore requires a separate treatment in the boundary
averaging argument.

\noindent\textbf{Our contributions.}
The contributions of this paper can be summarized in the following three points.

\begin{itemize}
    \item \textbf{A boundary analysis adapted to one-way strain conversion.}
    The additive influx $\rho(k)I_1$ breaks the multiplicative structure
    of the strain-2 equation and creates an asymmetric infection boundary.
    The face $\{I_1=0\}$ is invariant, while trajectories starting with
    $I_1>0$ and $I_2=0$ immediately enter $\{I_2>0\}$.
    To prove coexistence, we first characterize the ergodic invariant
    measures on $\{I_1=0\}$ by analyzing the autonomous dynamics of
    strain~2 on this face. In both coexistence regimes, we use the
    positivity of the strain-1 invasion rate under every such measure
    to derive a finite-time Foster--Lyapunov drift inequality.
    To prove partial extinction, we construct a new logarithmic
    Lyapunov function by adding
    $\theta\log[I_2/(1+N)]-aN$ to $-\log I_1$, with $\theta,a>0$.
    The singular influx then contributes the nonnegative term
    $\theta\rho(k)I_1/I_2$ to the drift. This allows us to establish
    a positive average for the continuous part of the drift under both
    the disease-free and the strain-2-only stationary distributions.

    \item \textbf{A threshold classification of noncritical dynamics.}
    The three invasion rates $\lambda_1$, $\lambda_\phi$, and
    $\lambda_{1\mid\phi}$ classify five noncritical regimes into
    coexistence, persistence of strain~2 alone, and joint extinction.
    In particular, the influx sustains coexistence when
    $\lambda_1>0>\lambda_\phi$. When $\lambda_1$ and $\lambda_\phi$
    are both positive, the sign of $\lambda_{1\mid\phi}$ determines
    whether strain~1 persists.

    \item \textbf{Exact extinction exponents and limiting distributions.}
    Under joint extinction, the almost-sure logarithmic extinction
    exponents are $\lambda_1$ and $\max\{\lambda_1,\lambda_\phi\}$
    for strains~1 and~2, respectively. Under partial extinction,
    strain~1 has exponent $\lambda_{1\mid\phi}$, and the joint law
    of the remaining components converges in total variation to the
    strain-2 boundary stationary distribution. Under coexistence,
    the transition law converges exponentially fast in total variation
    to a unique interior invariant probability measure.
\end{itemize}

The remainder of the paper is organized as follows.
Section~2 states the main results and the lemmas used later.
Sections~3--4 prove the  partial extinction,
and coexistence theorems, respectively.
Section~5 presents the numerical simulations and illustrates
the theoretical results. The proofs of the joint-extinction theorem and several lemmas are given
in Appendix.

\section{Main results}\label{sec2}
\subsection{Preliminary results for \eqref{1.4}}
Throughout this paper, lowercase letters $s,v_1,v_2,i_1,i_2$ denote the initial
values of $S(t),V_1(t),V_2(t),I_1(t),I_2(t)$, respectively, and we write
$z=(z_1,z_2,z_3,z_4,z_5)=(s,v_1,v_2,i_1,i_2)$.
Denote $Z(t):=(S(t),V_1(t),V_2(t),I_1(t),I_2(t))$, $\mathbb{R}^5_+ := \{(s, v_1,v_2,i_1,i_2) \in \mathbb{R}^5 : s \geq 0, v_1 \geq 0, v_2 \geq 0, i_1 \geq 0,i_2 \geq 0\}$, $\mathbb{R}^{5,*}_+ := \{(s, v_1,v_2,i_1,i_2) \in \mathbb{R}^5 : s > 0, v_1 > 0, v_2 > 0, i_1 > 0,i_2 > 0\}$, and $\mathbb{R}^{5,*}_- := \{(s, v_1,v_2,i_1,i_2) \in \mathbb{R}^5 : s \geq 0,v_1 \geq 0,v_2 \geq 0, i_1 > 0, i_2 > 0\}$. $
E_0=\{(s, v_1,v_2,i_1,i_2) \in \mathbb{R}^5_+ :i_1=0\},
E_{00}=\{(s, v_1,v_2,i_1,i_2) \in \mathbb{R}^5_+ :i_1=i_2=0\}$, Moreover, to simplify the notation, we let $\breve{a} := \max_{k \in \mathcal{M}}\{a(k)\}$, $\hat{a} := \min_{k \in \mathcal{M}}\{a(k)\}$ and $a^+=\max\{a,0\}$. Let $N(t)=S(t)+V_1(t)+V_2(t)+I_1(t)+I_2(t)$.

\begin{assumption}\label{ass:H2}
For each $k\in\mathcal M$, $F(\cdot,\cdot,k)$ is locally Lipschitz on
$[0,\infty)^2$, and there exists a constant $c_0>0$ such that $F(s,i,k)\ge c_0$. Let $h(s, i, k) = \frac {s}{F(s, i, k)}$, the function $s\mapsto h(s,0,k)$ is nondecreasing, and
\begin{equation}\label{eq:H2-en}
\lim_{i\to0}\ \sup_{\substack{s\ge0,\ k\in\mathcal M}}
\bigl|h(s,i,k)-h(s,0,k)\bigr|=0 .
\end{equation}
In particular, $h$ is continuous on the closed nonnegative quadrant and
$0\le h(s,i,k)\le s/c_0$.
\end{assumption}

\begin{remark}
Assumption \ref{ass:H2} covers most of the incidence rates used in the literature. Taking
\(F\equiv1/\beta(k)\) gives the bilinear rate \(\beta(k)SI_j\). Taking
\(F(s,i,k)=(1+m_1(k)s)/\beta(k)\) gives the Holling type~II rate
\(\beta(k)SI_j/(1+m_1(k)s)\). Taking \(F(s,i,k)=(1+m_1(k)s+m_2(k)i)/\beta(k)\)
gives the Beddington--DeAngelis rate. In each case \(m_1,m_2\) and \(\beta\) may depend
on the state \(k\). Since \(\mathcal M\) is finite, verifying the conditions for each
\(k\) and setting \(c_0=\min_kc_0(k)\) yields the version uniform in \(k\). Note also
that the incidence in our setting is \(h(S,I_j,r)I_j=SI_j/F(S,I_j,r)\), that is, \(h\)
multiplied by \(I_j\), and not \(h\) itself. 
\end{remark}

We start with a theorem about the well-posedness of the model.
\begin{theorem}\label{ju}
 \textit{The system (\ref{1.4}) has the following properties:}
\begin{itemize}
        \item[(i)] \textit{For any initial value \((z,k) \in \mathbb{R}_+^5 \times \mathcal{M}\), there exists a unique global solution $(S(t), V_1(t),V_2(t),$
        $I_1(t),I_2(t),r(t))$ to (\ref{1.4}) such that \(\mathbb{P}_{z,k} \{(S(t), V_1(t),V_2(t),I_1(t),I_2(t)) \in \mathbb{R}_+^5, \ \forall t \ge 0\} = 1\). Moreover, for all $z=(s,v_1,v_2,i_1,i_2)$ with
$i_1=0$ and $s,v_1,v_2,i_2\geq 0$,
\[
\mathbb{P}_{z,k}\{I_1(t)=0,\ \forall t\geq 0\}
=\mathbb{P}_{z,k}\{S(t)>0,V_1(t)>0,V_2(t)>0,
\ \forall t>0\}=1,
\]
and for all $z=(s,v_1,v_2,i_1,i_2)$ with
$i_1>0$, $s,v_1,v_2,i_2\geq 0$,
\[
\mathbb{P}_{z,k}\{Z(t)\in\mathbb{R}_+^{5,*},
\ \forall t>0\}=1.
\]
If $i_1+i_2=0$, then $I_2(t)\equiv 0$ almost surely.
If $i_1+i_2>0$, then $I_2(t)>0$ for all $t>0$
with probability 1. In addition, the solution process \((S(t), V_1(t),  V_2(t)$, $I_1(t),I_2(t), r(t))\) is a Markov-Feller process with transition probability denoted by \(P(t, s, v_1,v_2,i_1,i_2, k, \cdot)\).}
    \item[(ii)] \textit{For any \(p > 0\) sufficiently small, there exist \(C_p > 0\) and \(D_p > 0\) such that}
    \begin{equation}\label{fangc2.2}
        \mathbb{E}_{z,k} (S(t) +V_1(t)+V_2(t)+ I_1(t) + I_2(t) )^{1+p} \le \frac{(1 + s +v_1+v_2+i_1+ i_2 )^{1+p}}{e^{D_p t}} + \frac{C_p}{D_p}, \quad \forall t \ge 0. 
    \end{equation}
    \textit{Moreover, for any \(H, \varepsilon, T > 0\), there exists an \(M_{H,\varepsilon,T} > 0\) such that}
    \begin{equation}\label{fangc2.3}
        \mathbb{P}_{z,k} \left\{ \sup_{t \in [0,T]} \{S(t) + V_1(t)+V_2(t)+I_1(t) + I_2(t) \} \le M_{H,\varepsilon,T} \right\} \ge 1 - \varepsilon, \ \forall (z,k) \in [0, H]^5 \times \mathcal{M}.
    \end{equation}
    \end{itemize}
    \item[(iii)] \textit{For any \(p > 0\) sufficiently small and initial value \((z,k) \in \mathbb{R}_+^5 \times \mathcal{M}\), almost surely we have}
\begin{equation} \label{fangc2.4} 
    \limsup_{t \to \infty} \frac{1}{t} \int_0^t (1 + S(u) + V_1(u)+V_2(u)+I_1(u) + I_2(u))^{p+1} \, \mathrm{d}u \le \frac{C_p}{D_p} < \infty, \\
\end{equation} 
\begin{equation} \label{fangc2.5} 
    \limsup_{t \to \infty} \frac{\ln (1 + S(t) + V_1(t) + V_2(t) + I_1(t) + I_2(t))}{t} \le 0. 
\end{equation}
\end{theorem}

\begin{proof}
Since the proof is standard, it is omitted here.
\end{proof}

\begin{remark}
In stochastic Kolmogorov models with multiplicative infection
equations, the absence of a strain defines an invariant face.
In our model, the additive influx $\rho(r(t))I_1(t)$ makes
$I_2(t)>0$ for every $t>0$ almost surely whenever $i_1>0$,
even if $i_2=0$. Thus trajectories starting on
$\{I_1>0,\ I_2=0\}$ immediately leave that face, while
$\{I_1=0\}$ is invariant. Consequently, a stationary regime
with exactly one strain present can occur only on
$\{I_1=0,\ I_2>0\}$.
\end{remark}

\subsection{A complete characterization of longtime behavior}

In this section, threshold $\lambda_1$ , $\lambda_{\phi}$ and $\lambda_{1|\phi}$ will be introduced. Those thresholds  will completely characterize the long time property of system (\ref{1.4}). The
threshold $\lambda_1$ and $\lambda_{\phi}$ will be determined from the dynamics of the system on the boundary, that is, when $I_1(t)=I_2(t)=0$ in which, $(\bar{S}(t),\bar{V}_1(t),\bar{V}_2(t)))$
follows the system
\begin{equation}
\left\{
\begin{aligned}
\mathrm{d}\bar{S}(t)
    &= \left[\Lambda(r(t)) - (\alpha(r(t)) + \mu(r(t)))\bar{S}
       + \sigma(r(t))\bar{V}_1(t)\right]\,\mathrm{d}t
       + \sigma_1(r(t))\bar{S}(t)\,\mathrm{d}W_1, \\
\mathrm{d}\bar{V}_1(t)
    &= \left[\alpha(r(t))\bar{S}(t)
       - c_1(r(t))\bar{V}_1(t)\right]\,\mathrm{d}t
       + \sigma_2(r(t))\bar{V_1}(t)\,\mathrm{d}W_2, \\
\mathrm{d}\bar{V}_2(t)
    &= \left[\omega(r(t))\bar{V}_1(t)
       - c_2(r(t))\bar{V}_2(t)\right]\,\mathrm{d}t
       + \sigma_3(r(t))\bar{V}_2(t)\,\mathrm{d}W_3,
\end{aligned}
\right.
\label{2.1}
\end{equation}
Lemma \ref{lem:boundary} will show that the process
$(\overline S(t),\overline V_1(t),\overline V_2(t),r(t))$ possesses a unique
invariant probability measure $\nu_0$ on $(0,\infty)^3\times\mathcal M$. This
measure is supported on the disease-free boundary, i.e. on the subsystem of
\eqref{1.4} with $I_1=I_2=0$; upon adjoining the zero infection
coordinates, $(s,v_1,v_2)\mapsto(s,v_1,v_2,0,0)$, it can be regarded as the unique
invariant probability measure $\widehat\nu_0$ of the full system on the boundary
$\{i_1=i_2=0\}$. 
Let
\begin{equation}\label{eq:lambda1-alt}
\lambda_1=\sum_{k\in\mathcal M}\int_{(0,\infty)^3}
\left[h(s,0,k)-c_3(k)-\frac{\sigma_4^2(k)}{2}\right]
\nu_{0,k}(\mathrm{d}s,\mathrm{d}v_1,\mathrm{d}v_2),
\end{equation}

\begin{equation}\label{eq:lambdaphi}
\lambda_{\phi}=\sum_{k\in\mathcal M}\int_{(0,\infty)^3}
\left[h(s,0,k)-c_4(k)-\frac{\sigma_5^2(k)}{2}\right]
\nu_{0,k}(\mathrm{d}s,\mathrm{d}v_1,\mathrm{d}v_2).
\end{equation}

Fix \(I_1=0\) in model \eqref{1.4} and take \(I_2(0)>0\). The resulting boundary
process is \((S,V_1,V_2,I_2,r)\). By the lemma \ref{lem:boundary}, when \(\lambda_\phi>0\) this process
has a unique invariant probability measure \(\mu_\phi\) on
\((0,\infty)^4\times\mathcal M\). For each \(k\in\mathcal M\) define
\(\mu_{\phi,k}(A)=\mu_\phi(A\times\{k\})\), where \(A\) is a Borel set in
\((0,\infty)^4\). Define the conditional invasion rate of the first strain relative
to the boundary on which the second strain persists alone:
\begin{equation}
\lambda_{1\mid\phi}
=
\sum_{k\in\mathcal M}
\int_{(0,\infty)^4}
\left[
h(s,0,k)-c_3(k)-\frac{\sigma_4^2(k)}{2}
\right]
\mu_{\phi,k}(\mathrm{d}s,\mathrm{d}v_1,\mathrm{d}v_2,\mathrm{d}j),
\label{eq:lambda-one-given-phi}
\end{equation}
where \(j\) denotes the state value of the second-strain infection variable \(I_2\).
The quantity \(\lambda_{1\mid\phi}\) measures the average logarithmic growth rate of
a rare first strain while the second strain sits in its positive stationary state.

The following is our general persistence result.

\begin{theorem}\label{theorem2}
Consider the following two situations: (A) \(\lambda_1 > 0\), \(\lambda_\phi > 0\), \(\lambda_{1|\phi} < 0\); (B) \(\lambda_1 < 0\), \(\lambda_\phi > 0\). For any \((z,k) \in \mathbb{R}^{5,*}_+ \times \mathcal{M}\),  the following two conclusions hold.

\begin{enumerate}
    \item[(i)] $I_1(t)$ goes extinct exponentially almost surely, with its exact sample growth rate given by
    \begin{equation}
        \mathbb{P}_{z,k} \left\{ \lim_{t\to\infty} \frac{\ln I_1(t)}{t} = \lambda_{1|\phi} < 0 \right\} = 1. 
    \end{equation}

    \item[(ii)] The distribution of the remaining components at time \(t\) converges to the unique invariant probability measure of the boundary system of $I_2(t)$. Specifically, if
        $Y(t) = (S(t), V_1(t), V_2(t), I_2(t), r(t))$, then
    \begin{equation}
        \lim_{t\to\infty} \|\operatorname{Law}_{z,k}(Y(t)) - \mu_\phi\|_{\text{TV}} = 0. 
    \end{equation}
\end{enumerate}
where $\| \cdot,\cdot \|_{\text{TV}}$ is the total variation norm and $\operatorname{Law}_{z,k}(Y(t))$ denotes the
distribution of $Y(t)$ with initial condition $(z,k)$.
\end{theorem}

\begin{remark}
We restrict attention to $\lambda_1\ne0$. The exact logarithmic
extinction exponent of strain~1 is $\lambda_{1\mid\phi}$, so strain~1
becomes extinct even when $\lambda_1>0$ in case~(A).
From interior initial states, $I_1(t)>0$ almost surely at every
finite time. The full law is therefore mutually singular with
the embedded boundary law, which is concentrated on $\{I_1=0\}$.
Removing $I_1$ gives a projected law that converges in total
variation, and the full law converges weakly to the embedded
boundary law. The exponential decay of $I_1/I_2$ controls the
normalized influx and enables a stopped Girsanov comparison
with the boundary process.
\end{remark}

\begin{theorem}\label{theorem3}
If $\lambda_1 > 0,\lambda_{\phi} >0, \lambda_{1|\phi} >0$ or $\lambda_1 > 0,\lambda_{\phi} < 0$, then System (\ref{1.4}) is strongly persistent. Specifically, there exists a unique exponentially ergodic
invariant probability measure $\pi^*$ supported on
$\mathbb{R}_+^{5,*}\times\mathcal{M}$.
Moreover, there exists a constant $m>0$ such that,
for any initial value
$(z,k)\in\mathbb{R}_+^{5,*}\times\mathcal{M}$,
\[
\lim_{t\to\infty}e^{mt}
\left\|P(t,(z,k),\cdot)-\pi^*(\cdot)\right\|_{\mathrm{TV}}
=0.
\]
\end{theorem}

\begin{remark}
The regime $\lambda_1>0>\lambda_\phi$ highlights how the one-way
influx sustains coexistence. When $\lambda_\phi<0$, the disease-free
law is the only invariant probability measure on the face
$\{I_1=0\}$. In the full system, strain~1 persists and provides
a sustained influx $\rho(r(t))I_1(t)$ into strain~2. This influx
allows both strains to be strongly persistent even though
strain~2 cannot persist on its own.
\end{remark}

\begin{theorem}\label{theorem1}
If $\lambda_1 < 0$ and  $\lambda_{\phi} < 0$, $I_1(t)$ converges to $0$ exponentially fast and $I_2(t)$ converges to $0$ exponentially fast almost surely. More precisely,
\begin{equation}
\mathbb{P}_{\mathbf{z},k}\left\{ \lim_{t\to\infty} \frac{\ln I_1(t)}{t} = \lambda_1, \quad \lim_{t\to\infty}\frac{\ln I_2(t)}{t} =\max \left\{ \lambda_1,\lambda_{\phi}\right\}\right\} = 1.\label{2.2}
\end{equation}
In addition, $(S(t), V_1(t),V_2(t))$ converges (weakly) to the solution of (\ref{2.1}).
\end{theorem}

\begin{remark}
The proof of joint extinction is based on comparison with the
disease-free subsystem and standard stopping-time arguments.
The proof follows a standard extinction argument and is given in
 \ref{app:joint-extinction}.
\end{remark}

\begin{table}[htbp]
    \centering
    \caption{Threshold analysis of model~(1.4).
    E and P stand for extinction and persistence, respectively.}
    \label{tab:threshold-analysis}
    \normalsize
    \renewcommand{\arraystretch}{1.12}
    \setlength{\tabcolsep}{4pt}
    \begin{tabular}{@{}ccccc l cc l@{}}
        \toprule
        $\lambda_1$ & $\lambda_\phi$ & $\nu_0$ & $\mu_\phi$
        & $\lambda_{1\mid\phi}$
        & Distributional convergence
        & $I_1(t)$ & $I_2(t)$ & Theorem \\
        \midrule

        $>0$ & $>0$ & $\exists$ & $\exists$ & $<0$
        & $\operatorname{Law}_{z,k}(Y(t))
            \xrightarrow{\mathrm{TV}}\mu_\phi$
        & E & P & Theorem~\ref{theorem2} \\

        $<0$ & $>0$ & $\exists$ & $\exists$ & $<0$
        & $\operatorname{Law}_{z,k}(Y(t))
            \xrightarrow{\mathrm{TV}}\mu_\phi$
        & E & P & Theorem~\ref{theorem2} \\

        $>0$ & $<0$ & $\exists$ & $\nexists$ & ---
        & $P(t,(z,k),\cdot)\xrightarrow{\mathrm{TV}}\pi^*$
        & P & P & Theorem~\ref{theorem3} \\

        $>0$ & $>0$ & $\exists$ & $\exists$ & $>0$
        & $P(t,(z,k),\cdot)\xrightarrow{\mathrm{TV}}\pi^*$
        & P & P & Theorem~\ref{theorem3} \\

        $<0$ & $<0$ & $\exists$ & $\nexists$ & ---
        & Weak convergence to the boundary law
        & E & E & Theorem~\ref{theorem1} \\
        \bottomrule
    \end{tabular}
\end{table}

\subsection{Preliminary lemmas}\label{sec2.3}
The lemmas presented in this section will be used in the subsequent theorems. For the sake of coherence, all proofs are deferred to the \ref{app:prelim}.

\begin{lemma}\label{lem1}
Suppose that Assumption \ref{ass:H2} hold. For any initial state
$(s,v_1,v_2,i_1,i_2,k)\in\mathbb{R}_+^5\times\mathcal{M}$,
define the random occupation measure by
\[
    \widehat{\Pi}_t(\cdot)
    = \frac{1}{t}\int_0^t \delta_{(Z(u),r(u))}(\cdot)\,\mathrm{d}u,
    \qquad t>0.
\]
Then the family of probability measures $\{\widehat\Pi_t: t\ge1\}$ is almost
surely relatively compact, and every weak subsequential limit along
$t_n\to\infty$ is an invariant probability measure for system (\ref{1.4}).
\end{lemma}

\begin{lemma}\label{lem2}
Suppose that Assumption \ref{ass:H2} hold. Let
$\widehat{\Pi}_t$ be the random occupation measure of the joint process
$(Z(t),r(t))$. For each initial state
$x\in\mathbb{R}_+^5\times\mathcal M$, the following holds
with $\mathbb{P}_x$-probability one.

Let $(T_n)$ be any sequence such that $T_n\to\infty$ and
$\widehat{\Pi}_{T_n}\Rightarrow\pi$, where $\pi$ is an invariant
probability measure of $(Z(t),r(t))$ on
$\mathbb{R}_+^5\times\mathcal M$. Then, for every
$g\in C(\mathbb{R}_+^5\times\mathcal M)$ satisfying
$|g(z,k)|\leq C(1+N(z))$ for some constant $C>0$ and all
$(z,k)\in\mathbb{R}_+^5\times\mathcal M$, we have
\[
    \int_{\mathbb{R}_+^5\times\mathcal M}
        g(z,k)\,\widehat{\Pi}_{T_n}(\mathrm{d}z,\mathrm{d}k)
    \longrightarrow
    \int_{\mathbb{R}_+^5\times\mathcal M}
        g(z,k)\,\pi(\mathrm{d}z,\mathrm{d}k),
    \qquad n\to\infty.
\]
\end{lemma}

\begin{lemma}\label{lem3}
Let $Z(t)$ denote the continuous state of the disease-free subsystem,
the second-strain boundary subsystem, or the full system, and let
$d=3,4,5$, respectively. For any $T>0$, the Markov chain
\[
    \bigl\{(X(nT),r(nT)) : n\in\mathbb{N}\bigr\}
    \quad\text{on } (0,\infty)^d\times\mathcal{M}
\]
is irreducible and aperiodic. Moreover, every compact set
$K\subset (0,\infty)^d\times\mathcal{M}$ is petite.
\end{lemma}

\begin{lemma}\label{lem:boundary}
The disease-free subsystem admits a unique invariant probability
measure $\nu_0$, with
$    \nu_0\bigl((0,\infty)^3\times\mathcal M\bigr)=1$.
Suppose that $\lambda_\phi>0$. Then the boundary subsystem with
$I_1=0$ and $I_2>0$ admits a unique invariant probability measure
$\mu_\phi$ on $E_\phi=(0,\infty)^4\times\mathcal M$.
Its transition kernel $P_t^\phi$ satisfies
\begin{equation}\label{eq:boundaryTV}
    \lim_{t\to\infty}
    \bigl\|P_t^\phi(y,\cdot)-\mu_\phi\bigr\|_{\mathrm{TV}}=0,
    \qquad y\in E_\phi.
\end{equation}

Let $\widehat{\nu}_0$ and $\widehat{\mu}_\phi$ denote the embeddings
of $\nu_0$ and $\mu_\phi$ into $\mathbb R_+^5\times\mathcal M$,
obtained by setting $i_1=i_2=0$ and $i_1=0$, respectively.
For $\lambda_\phi>0$, the invariant probability measures on
$E_0\times\mathcal M$ are precisely the convex combinations
\begin{equation}\label{eq:boundarymeasures}
    \mathcal P_{\mathrm{inv}}(E_0\times\mathcal M)
    =
    \left\{
        a\widehat{\nu}_0+(1-a)\widehat{\mu}_\phi
        \,\middle|\, 0\leq a\leq 1
    \right\}.
\end{equation}

Under the stationary law of the second-strain boundary subsystem,
the logarithmic growth rate of the resident strain has zero mean.
\begin{equation}\label{eq:stationaryf2}
   \sum_{k\in\mathcal M} \int_{E_0}
    \left[
        h(s,i_2,k)-c_4(k)-\frac{\sigma_5^2(k)}{2}
    \right]
    \widehat{\mu}_\phi(\mathrm{d}z,\mathrm{d}k)=0.
\end{equation}

The three invasion rates satisfy
\begin{equation}\label{eq:threshold-identities}
\begin{aligned}
    \sum_{k\in\mathcal M}\int_{E_0}
    \left[
        h(s,0,k)-c_3(k)-\frac{\sigma_4^2(k)}{2}
    \right]
    \widehat{\nu}_0(\mathrm{d}z,\mathrm{d}k)
    &=\lambda_1,\\
   \sum_{k\in\mathcal M} \int_{E_0}
    \left[
        h(s,0,k)-c_4(k)-\frac{\sigma_5^2(k)}{2}
    \right]
    \widehat{\nu}_0(\mathrm{d}z,\mathrm{d}k)
    &=\lambda_\phi,\\
   \sum_{k\in\mathcal M} \int_{E_0}
    \left[
        h(s,0,k)-c_3(k)-\frac{\sigma_4^2(k)}{2}
    \right]
    \widehat{\mu}_\phi(\mathrm{d}z,\mathrm{d}k)
    &=\lambda_{1\mid\phi}.
\end{aligned}
\end{equation}
\end{lemma}

\begin{lemma}\label{lem:comparison}
Suppose that Assumption \ref{ass:H2} hold. Suppose that the disease-free system and the
second-strain boundary system are driven by the same environmental chain and the
same Brownian motions, and initial values. Then
$$
S_\phi(t)\le \overline{S}(t),\qquad
V_{1,\phi}(t)\le \overline{V}_1(t),\qquad
V_{2,\phi}(t)\le \overline{V}_2(t)
$$
almost surely for all $t\ge0$. Moreover, if $\lambda_\phi>0$ and the
second-strain boundary system admits the corresponding ergodic invariant
probability measure $\widehat\mu_\phi$, then
$\lambda_{1\mid\phi}\le\lambda_1$.
\end{lemma}

\section{Proof of strain-1 extinction and strain-2 persistence}

It follows from the lemma \ref{lem:comparison} that \(\lambda_\phi > 0\) and \(\lambda_{1|\phi} < 0\). Take
$\theta = 1 + \frac{\lambda_1^+}{\lambda_\phi},a > \frac{1}{c_0 \hat{\mu}}$, define the Lyapunov function
\[
V_e(z,k)=-\ln i_1+\theta\ln\frac{i_2}{1+N}-aN,
\qquad (z,k)\in\mathbb{R}_+^{5,*}\times\mathcal{M}.
\]

\begin{remark}
The one-way influx $\rho(k)i_1$ gives the $I_2$ equation a
non-Kolmogorov structure. In particular, its drift is positive
at $i_2=0$ whenever $i_1>0$. Taking logarithms in the interior
produces the singular term $\rho(k)i_1/i_2$, which has no
continuous extension to the disease-free boundary. To adapt
the boundary-averaging argument to this structure, we assign
a positive weight to the logarithmic correction for strain~2.
The singular influx then contributes a nonnegative term to
the Lyapunov drift, leaving a continuous lower bound whose
averages are positive under both boundary stationary laws.
\end{remark}

By Itô's formula,
\begin{equation}\label{ito}
\begin{aligned}
\mathrm{d}V_e &= \Bigg[ -h(s, i_1, k) + c_3(k) + \frac{\sigma_4^2(k)}{2} + \theta \left( h(s, i_2, k) - c_4(k) - \frac{\sigma_5^2(k)}{2} \right) - \theta \left( \frac{b_N(z, k)}{1 + N} - \frac{a_N(z, k)}{2(1 + N)^2} \right) \\
&\qquad  - a b_N(z, k) + \theta \rho(k) \frac{i_1}{i_2} \Bigg] \mathrm{d}t - \sigma_4(k) \mathrm{d}W_4  + \theta \sigma_5(k) \mathrm{d}W_5 - \left( a + \frac{\theta}{1 + N} \right) \sum_{j=1}^5 \sigma_j(k) z_j \mathrm{d}W_j\\
&:= \left( H_e(z, k) + \theta \rho(k) \frac{i_1}{i_2} \right) \mathrm{d}t + \mathrm{d}M_e(t)  \\
&:= \mathcal{L}V_e(z, k) \mathrm{d}t + \mathrm{d}M_e(t). 
\end{aligned}
\end{equation}
where
\begin{equation}\label{InN}
\begin{aligned}
b_N(z, k) &= \Lambda(k) - \mu(k)N - \kappa(k)v_2 - (\delta(k) + \psi_1(k))i_1 - (\psi_2(k) + \gamma(k))i_2, \\
a_N(z, k) &= \sum_{j=1}^5 \sigma_j^2(k)z_j^2, \quad \sup_{(z,k)\in\mathbb{R}_+^5\times\mathcal{M}}
\left|
\frac{b_N(z,k)}{1+N}
-\frac{a_N(z,k)}{2(1+N)^2}
\right|=:C_\ell<\infty.
\end{aligned}
\end{equation}

From \(0 \le h(s, i, k) \le N/c_0\), we have:
\begin{equation}\label{Hcguji}
\begin{aligned}
H_e(z,k)\geq (a\hat{\mu}-c_0^{-1})N
-\left(\theta\check{c}_4+
\frac{\theta\check{\sigma}_5^2}{2}
+\theta C_\ell+a\check{\Lambda}\right),
\quad |H_e(z,k)|\leq C(1+N).
\end{aligned}
\end{equation}

Fix $\pi\in\mathcal{P}_{\mathrm{inv}}(E_0\times\mathcal{M})$.
By the invariance of $\pi$ and Theorem~\ref{ju}, we obtain
\begin{equation}\label{pingwen}
\begin{aligned}
\sum_{k\in\mathcal M}
\int_{E_0} b_N(z,k)\,\pi_k(dz)
=0,\quad
\sum_{k\in\mathcal M}
\int_{E_0}
\left[
  \frac{b_N(z,k)}{1+N(z)}
  -\frac{a_N(z,k)}{2(1+N(z))^2}
\right]\pi_k(dz)
=0.
\end{aligned}
\end{equation}

By (\ref{ito}) and (\ref{pingwen})
\[
\begin{aligned}
\sum_{k\in\mathcal M}
\int_{E_0} H_e(z,k)\,\pi_k(dz)
={}&-\sum_{k\in\mathcal M}
\int_{E_0}
\left[
  h(s,0,k)-c_3(k)-\frac{\sigma_4^2(k)}{2}
\right]\pi_k(dz)+\theta\sum_{k\in\mathcal M}
\int_{E_0}
\left[
  h(s,i_2,k)-c_4(k)-\frac{\sigma_5^2(k)}{2}
\right]\pi_k(dz).
\end{aligned}
\]

Taking $\pi=\widehat\nu_0$ and $\pi=\widehat\mu_\phi$ ,
we deduce from (\ref{eq:threshold-identities}) that
\[
\begin{aligned}
\sum_{k\in\mathcal M}
\int_{E_0} H_e(z,k)\,\widehat\nu_{0,k}(dz)
&=\theta\lambda_\phi-\lambda_1>0,\quad
\sum_{k\in\mathcal M}
\int_{E_0} H_e(z,k)\,\widehat\mu_{\phi,k}(dz)
&=-\lambda_{1\mid\phi}>0.
\end{aligned}
\]

Set $\alpha_*:=
\min\{\theta\lambda_\phi-\lambda_1,\,-\lambda_{1\mid\phi}\}>0$. By (\ref{Hcguji}) and  Theorem \ref{ju}, $H_e$ is
integrable under both $\widehat\nu_0$ and $\widehat\mu_\phi$.
Since every invariant probability measure on
$E_0\times\mathcal{M}$ is a convex combination of
$\widehat{\nu}_0$ and $\widehat{\mu}_\phi$,
we may choose a constant $L\geq 1$ such that
\[
\inf_{\pi\in\mathcal P_{\mathrm{inv}}(E_0)}
\sum_{k\in\mathcal M}
\int_{E_0}\widetilde H_e(z,k)\,\pi_k(dz)
\ge \frac{3\alpha_*}{4}.
\]
where $\widetilde H_e(z,k):=H_e(z,k)\wedge L$. Let 
$B_*:=
\max\{L,\,\theta\hat b_2+\theta C_\ell+a\hat\Lambda\}$. By (\ref{Hcguji}) and the definition of $\widetilde H_e$,
\begin{equation}\label{jieduanH}
-B_*\le \widetilde H_e(z,k)\le B_*,
\qquad (z,k)\in \mathbb{R}_+^5\times\mathcal{M}.
\end{equation}
Finally, choosing
$0<\delta_*<\min\{1/8,\alpha_*/16\}$ yields
\begin{equation}\label{E0bubian}
\inf_{\pi\in\mathcal P_{\mathrm{inv}}(E_0)}
\sum_{k\in\mathcal M}
\int_{E_0}\widetilde H_e(z,k)\,\pi_k(dz)
>4\delta_*.
\end{equation}

Let
\[
 R > \max \left\{ 1, \frac{\theta\check{b}_2 + \theta C_\ell + a\check{\Lambda} + 1}{a\hat{\mu} - c_0^{-1}} \right\}, \quad C_R := \{(z,k) \in \mathbb{R}_+^5\times\mathcal{M} : N(z) \le R\}.
\]
Combining (\ref{ito}), (\ref{Hcguji}) and \(L \ge 1\), when \(N(z) > R\), we have
\begin{equation}\label{NdayuR}
\mathcal{L}V_e(z,k) \ge H_e(z,k) \ge \widetilde{H}_e(z,k) \ge 1, \quad (z,k) \in \mathbb{R}_+^{5,*}\times\mathcal{M}. 
\end{equation}

\begin{lemma}
\textit{There exists a  constant \(T_0 > 0\) such that for all \(t \ge T_0\) and $(z,k)\in C_R\cap(E_0\times\mathcal{M})$, we have}
\begin{equation}\label{lem2guji1}
\frac{1}{t} \mathbb{E}_{z,k} \int_0^t \widetilde{H}_e(Z(s), r(s)) \, \mathrm{d}s \ge 3\delta_*. 
\end{equation}
\textit{Furthermore, for any given finite \(T_* \ge T_0\), there exists \(d \in (0,1)\) such that for all \((z,k) \in C_R \cap(\mathbb{R}_+^{5,*}\times\mathcal{M})\), \(0 < i_1 < d\), and \(t \in [T_0, T_*]\), we have}
\begin{equation}\label{lem2guji2}
\mathbb{E}_{z,k} \int_0^t \widetilde{H}_e(Z(s), r(s)) \, \mathrm{d}s \ge 2\delta_* t. 
\end{equation}
\end{lemma} 

\begin{proof}

By the theorem \ref{ju}, \(\{Z(t), r(t)\}\) is a Markov-Feller process on \(\mathbb{R}_+^5 \times \mathcal{M}\). When \(z_n \in C_R \cap (E_0\times\mathcal{M})\) and \(T_n \to \infty\), \(\{\Pi_{z_n,k_n}^{T_n}\}\) is relatively compact, and any of its weak limits belongs to \(\mathcal{P}_{\text{inv}}(E_0)\). If (\ref{lem2guji1}) does not hold, then one can take the above sequence and a weakly convergent subsequence \(\Pi_{z_n,k_n}^{T_n}\) converging to an invariant probability measure, such that
\begin{equation}
\sum_{k\in\mathcal{M}}\int_{E_0}
\widetilde{H}_e(y,k)\pi_k(dy)
=\lim_{n\to\infty}
\sum_{k\in\mathcal{M}}\int_{E_0}
\widetilde{H}_e(y,k)\Pi_{z_n,k_n}^{T_n}(dy,k)
\leq 3\delta_*.  
\end{equation}
which contradicts (\ref{E0bubian}), thus (\ref{lem2guji1}) holds.

Fixing \(T_* \ge T_0\), by the joint Feller property and \(\widetilde{H} \in C_b(\mathbb{R}_+^{5}\times\mathcal{M})\), the function
$(z,k,t) \mapsto \frac{1}{t}\mathbb{E}_{z,k}\int_0^t \widetilde{H}(Z(s),r(s)) \, \mathrm{d}s$
is uniformly continuous on the compact set \(C_R \times [T_0, T_*]\). Therefore, by (\ref{lem2guji1}), we can choose \(d \in (0,1)\) such that when \(0 < i_1 < d\), the above average is uniformly bounded below by \(2\delta_*\), which yields (\ref{lem2guji2}). 
\end{proof}

\begin{lemma} \label{yangyinli}\textit{For any \(K \ge 1\), \(\eta > 0\), and \(\varepsilon \in (0,1)\), there exists a constant \(R_M = R_M(K, \eta, \varepsilon) > 0\) such that}
\begin{equation}\label{yang}
\inf_{(z,k) \in (0,K]^5 \times \mathcal{M}} \mathbb{P}_{z,k}\{M_e(t) \ge -R_M - \eta t, \ \forall t \ge 0\} \ge 1 - \varepsilon. 
\end{equation}
\end{lemma}

\begin{proof}
 By (\ref{ito}),
\begin{align*}
M_e(t) &= -\sum_{j=1}^3 \int_0^t \left( a + \frac{\theta}{1+N} \right) \sigma_j(r(s))Z_j(s) \, \mathrm{d}W_j(s)  - \int_0^t \sigma_4(r(s)) \left( 1 + aI_1(s) + \frac{\theta}{1+N}I_1(s) \right) \mathrm{d}W_4(s) \\
&\quad + \int_0^t \sigma_5(r(s)) \left( \theta - aI_2(s) - \frac{\theta}{1+N}I_2(s) \right) \mathrm{d}W_5(s).
\end{align*}
By the independence of Brownian motions and the boundedness of model parameters, its quadratic variation satisfies \(\mathrm{d}\langle M_e \rangle_t / \mathrm{d}t \le C(1+N)^2\). By Theorem \ref{ju}(ii), taking a sufficiently small \(p \in (0,1)\) and letting \(v = 1+p\), we have \(0 < v/2 < 1\). By the BDG inequality and population moment estimates, for any \((z,k) \in (0,K]^5 \times \mathcal{M}\), we have
\begin{align*}
\mathbb{E}_{z,k} \sup_{0 \le s \le t} |M_e(s)|^v &\le C_v \mathbb{E}_{z,k} \left( \int_0^t (1+N(u))^2 \, \mathrm{d}u \right)^{v/2} \\
&\le C_v \mathbb{E}_{z,k} \sum_{j=0}^{\lfloor t \rfloor - 1} \left( \int_j^{j+1} (1+N(u))^2 \, \mathrm{d}u \right)^{v/2} + C_v \mathbb{E}_{z,k} \left( \int_{\lfloor t \rfloor}^t (1+N(u))^2 \, \mathrm{d}u \right)^{v/2} \\
&\le C_v \sum_{j=0}^{\lfloor t \rfloor - 1} \mathbb{E}_{z,k} \sup_{j \le u \le j+1} (1+N(u))^v + C_v \mathbb{E}_{z,k} \sup_{\lfloor t \rfloor \le u \le \lfloor t \rfloor + 1} (1+N(u))^v \\
&\le C_{K,v}(1+t).
\end{align*}

By Fatou's lemma, we obtain
\begin{equation}\label{yangguj}
\sup_{(z,k)\in(0,K]^5 \times \mathcal{M}} \mathbb{E}_{z,k} \sup_{0\le s\le t} |M_e(s)|^v \le C_{K,v}(1+t). 
\end{equation}

Take \(L_M \ge 1\), and divide the time into \([0, L_M]\) and \([2^j L_M, 2^{j+1} L_M], \ j \ge 0\). If there exists \(t\) such that \(M_e(t) < -L_M - \eta t\), then for \(0 \le t \le L_M\) we have \(\sup_{s \le L_M} |M_e(s)| > L_M\), and for \(2^j L_M \le t \le 2^{j+1} L_M\) we have \(\sup_{s \le 2^{j+1} L_M} |M_e(s)| > \eta 2^j L_M\). By Markov's inequality and (\ref{yangguj}),
\begin{align*}
\sup_{(z,k)\in(0,K]^5 \times \mathcal{M}} \mathbb{P}_{z,k}\{\exists t \ge 0 : M_e(t) < -L_M - \eta t\} &\le \frac{C_{K,v}(1+L_M)}{L_M^v} + \sum_{j=0}^{\infty} \frac{C_{K,v}(1+2^{j+1}L_M)}{(\eta 2^j L_M)^v} \\
&\le C'_{K,v}(1+\eta^{-v})L_M^{1-v}.
\end{align*}
Since \(v > 1\), taking \(L_M = R_M(K,\eta,\varepsilon)\) sufficiently large such that the right-hand side does not exceed \(\varepsilon\), we obtain (\ref{yang}). 
\end{proof}

Take
\[
T_* \ge 2(B_* + 1)T_0, \qquad d = d(T_*) \in (0,1), \qquad u_0 = \ln\frac{2}{d},
\]
let \(t_n = nT_*\), and define
\[
\tau_n^* := \inf\{t \ge t_n : N(t) \le R\} \wedge t_{n+1}, \qquad \tau_{u_0}^* := \inf\{t \ge 0 : V_e(Z(t),r(t)) \le u_0\}.
\]

\begin{lemma}\label{lemi1miejue}
\textit{If \(\lambda_1 > 0\), \(\lambda_\phi > 0\), \(\lambda_{1|\phi} < 0\) or \(\lambda_1 < 0\), \(\lambda_\phi > 0\), then for any \(H_0 \ge 1\) and \(\varepsilon \in (0,1)\), there exists \(d_* = d_*(H_0, \varepsilon) \in (0,1]\) such that for all \((z,k) \in D_{H_0, d_*} = (0, H_0]^3 \times (0, d_*] \times [H_0^{-1}, H_0] \times \mathcal{M}\), we have}
\begin{equation}\label{i1miejue}
\mathbb{P}_{z,k}\left\{ \limsup_{t\to\infty} \frac{\ln I_1(t)}{t} \le -\frac{3\delta_*}{4} \right\} \ge 1 - \varepsilon. 
\end{equation}

\textit{Furthermore, the complete system has no interior invariant probability measure, i.e., \(\mathcal{P}_{\text{inv}}(\mathbb{R}_+^{5,*}\times\mathcal{M}) = \varnothing\).}
\end{lemma}

\begin{proof}
Define the increments 
\begin{equation}\label{zengliang}
\Delta_n := \mathbf{1}_{\{\tau_n^* \le t_{n+1}-T_0\}} \left\{ \int_{\tau_n^*}^{t_{n+1}} \widetilde{H}_e(Z(s),r(s)) \, \mathrm{d}s - \mathbb{E}\left[ \int_{\tau_n^*}^{t_{n+1}} \widetilde{H}_e(Z(s),r(s)) \, \mathrm{d}s \bigg| \mathcal{F}_{\tau_n^*} \right] \right\}. 
\end{equation}

Since \(\{\tau_n^* \le t_{n+1}-T_0\} \in \mathcal{F}_{\tau_n^*}\), by using (\ref{jieduanH}) and the properties of conditional expectation, we obtain
\begin{equation}\label{zengliangxz}
|\Delta_n| \le 2B_*T_*, \qquad \mathbb{E}[\Delta_n \mid \mathcal{F}_{t_n}] = 0. 
\end{equation}

Next, assume \(t_n < \tau_{u_0}^*\) and discuss the following three mutually exclusive events.

Case 1: \(\tau_n^* \le \{\tau_{u_0}^* \wedge (t_{n+1} - T_0)\}\).
By (\ref{NdayuR}), (\ref{lem2guji2}) and the strong Markov property,
we have
\begin{equation}\label{qingkuang1}
\begin{aligned}
&\int_{t_n}^{\tau_n^*} \widetilde{H}_e(Z(s),r(s)) \, \mathrm{d}s \ge \tau_n^* - t_n, \\
&\mathbb{E}\left[ \int_{\tau_n^*}^{t_{n+1}} \widetilde{H}_e(Z(s),r(s)) \, \mathrm{d}s \bigg| \mathcal{F}_{\tau_n^*} \right] \ge 2\delta_*(t_{n+1} - \tau_n^*). 
\end{aligned}
\end{equation}
Since \(2\delta_* < 1\), substituting (\ref{zengliang}) and (\ref{qingkuang1}) yields
\begin{align*}
\int_{t_n}^{t_{n+1}} \widetilde{H}_e(Z(s), r(s)) \, \mathrm{d}s &= \int_{t_n}^{\tau_n^*} \widetilde{H}_e(Z(s), r(s)) \, \mathrm{d}s + \int_{\tau_n^*}^{t_{n+1}} \widetilde{H}_e(Z(s), r(s)) \, \mathrm{d}s \\
&= \int_{t_n}^{\tau_n^*} \widetilde{H}_e(Z(s), r(s)) \, \mathrm{d}s + \mathbb{E}\left[ \int_{\tau_n^*}^{t_{n+1}} \widetilde{H}_e(Z(s), r(s)) \, \mathrm{d}s \Bigg| \mathcal{F}_{\tau_n^*} \right] + \Delta_n \\
&\ge (\tau_n^* - t_n) + 2\delta_*(t_{n+1} - \tau_n^*) + \Delta_n \ge 2\delta_* T_* + \Delta_n.
\end{align*}

Case 2: \(\{\tau_n^* \wedge \tau_{u_0}^*\} > (t_{n+1} - T_0)\). In this case, (\ref{zengliang}) implies \(\Delta_n = 0\). Applying (\ref{jieduanH}) and (\ref{NdayuR}), we obtain
\begin{align*}
\int_{t_n}^{t_{n+1}} \widetilde{H}_e(Z(s), r(s)) \, \mathrm{d}s &= \int_{t_n}^{\tau_n^*} \widetilde{H}_e(Z(s), r(s)) \, \mathrm{d}s + \int_{\tau_n^*}^{t_{n+1}} \widetilde{H}_e(Z(s), r(s)) \, \mathrm{d}s \\
&\ge (\tau_n^* - t_n) - B_*(t_{n+1} - \tau_n^*) \ge T_* - (B_* + 1)T_0 \ge 2\delta_* T_*.
\end{align*}

Case 3: $\tau_{u_0}^*<\tau_n^*$ and
$\tau_{u_0}^*\leq t_{n+1}-T_0$. By (\ref{jieduanH}), we have
\[
\int_{t_n}^{t \wedge \tau_{u_0}^*} \widetilde{H}_e(Z(s), r(s)) \, \mathrm{d}s \ge -B_* T_*, \qquad t \in [t_n, t_{n+1}].
\]
In particular, if \(t_{n+1} < \tau_{u_0}^*\), then only Case 1 or Case 2 can occur, hence
\begin{equation}\label{teshu}
\int_{t_n}^{t_{n+1}} \widetilde{H}_e(Z(s), r(s)) \, \mathrm{d}s \ge 2\delta_* T_* + \Delta_n, \qquad t_{n+1} < \tau_{u_0}^*.
\end{equation}

Let \(M_n^\Delta = \sum_{j<n} \Delta_j\). By (\ref{zengliangxz}), \(M_n^\Delta\) is a discrete martingale with bounded increments. Using the conditional Hoeffding's lemma \cite{Hoeffding1994}, For any \(\theta_1 > 0\), we have \(\mathbb{E}[e^{-\theta_1 \Delta_n} \mid \mathcal{F}_{t_n}] \le e^{2\theta_1^2 B_*^2 T_*^2}\).
Now consider the exponential process \(J_n = e^{-\theta_1 M_n^\Delta - \theta_1 \delta_* T_* n}\). Taking conditional expectation yields
\begin{align*}
\mathbb{E}[J_{n+1} \mid \mathcal{F}_{t_n}] &= J_n e^{-\theta_1 \delta_* T_*} \mathbb{E}[e^{-\theta_1 \Delta_n} \mid \mathcal{F}_{t_n}] \le J_n e^{2\theta_1^2 B_*^2 T_*^2 - \theta_1 \delta_* T_*}.
\end{align*}

Let \(\theta_1 = \delta_* / (2B_*^2 T_*)\), then we have \(\mathbb{E}[J_{n+1} \mid \mathcal{F}_{t_n}] \le J_n\), and \(J_n\) is a non-negative supermartingale with initial value \(1\). Therefore, by Doob's martingale maximal inequality,
\[
\mathbb{P}_{z,k}\{\exists n \ge 0 : M_n^\Delta < -q - \delta_* T_* n\} \le e^{-\delta_* q / (2B_*^2 T_*)}, \qquad q > 0.
\]

By Lemma \ref{yangyinli} , take \(\eta = \delta_* / 4\). For given \(H_0\) and \(\varepsilon\), take
$A \ge \max \left\{ 1, R_M \left( H_0, \frac{\delta_*}{4}, \frac{\varepsilon}{2} \right), \frac{2B_*^2 T_*}{\delta_*} \ln \frac{2}{\varepsilon} \right\}$,
such that
\begin{equation}\label{bingji}
\begin{aligned}
\inf_{(z,k) \in (0, H_0]^5 \times \mathcal{M}} \mathbb{P}_{z,k} \left\{ M_e(t) \ge -A - \frac{\delta_*}{4}t, \ \forall t \ge 0 \right\} &\ge 1 - \frac{\varepsilon}{2}, \\
\mathbb{P}_{z,k}\{\exists n \ge 0 : M_n^\Delta < -A - \delta_* T_* n\} &\le \frac{\varepsilon}{2}.
\end{aligned} 
\end{equation}
Define
\[
G := \left\{ M_e(t) \ge -A - \frac{\delta_*}{4}t, \ \forall t \ge 0 \right\} \cap \{M_n^\Delta \ge -A - \delta_* T_* n, \ \forall n \ge 0\}.
\]

By (\ref{bingji}), using the union bound for probabilities, we obtain
\[
\inf_{(z,k) \in (0, H_0]^5 \times \mathcal{M}} \mathbb{P}_{z,k}(G) \ge 1 - \varepsilon.
\]
Define the constant \(u_{H_0, \varepsilon} := u_0 + 2A + (B_* + \delta_*)T_* + 1\). Let
\[
C_e(H_0) := \theta \ln(H_0(1 + 5H_0)) + 5aH_0, \qquad d_*(H_0, \varepsilon) := \min\{1, e^{-u_{H_0, \varepsilon} - C_e(H_0)}\}.
\]
For any \((z_0, k_0) \in D_{H_0, d_*}\), we have \(N(z_0) \le 5H_0\) and \(i_{2,0} \ge H_0^{-1}\), hence
\begin{align*}
V_e(Z(0), r(0)) &= -\ln i_{1,0} + \theta \ln \frac{i_{2,0}}{1 + N(Z(0))} - aN(Z(0)) \\
&\ge -\ln d_* - \theta \ln(H_0(1 + 5H_0)) - 5aH_0 \ge u_{H_0, \varepsilon} > u_0.
\end{align*}
In particular, \(d_*(H_0, \varepsilon) < e^{-u_0} = d/2\). Now fix \((z, k) \in D_{H_0, d_*}\). On \(G\), for any \(t < \tau_{u_0}^*\), take \(M\) such that \(t \in [t_M, t_{M+1})\), then \(t \le (M+1)T_*\). By (\ref{jieduanH}) and (\ref{teshu}), we have
\begin{align*}
\int_0^t \widetilde{H}_e(Z(s), r(s)) \, \mathrm{d}s &= \sum_{m=0}^{M-1} \int_{t_m}^{t_{m+1}} \widetilde{H}_e(Z(s), r(s)) \, \mathrm{d}s + \int_{t_M}^t \widetilde{H}_e(Z(s), r(s)) \, \mathrm{d}s \\
&\ge \sum_{m=0}^{M-1} (2\delta_* T_* + \Delta_m) - B_* T_* \\
&\ge \delta_* M T_* - A - B_* T_* \\
&\ge \delta_* (t - T_*) - A - B_* T_* \\
&\ge \delta_* t - A - (B_* + \delta_*) T_*.
\end{align*}

By Itô's formula,
\begin{equation}\label{ve}
\begin{aligned}
V_e(Z(t), r(t)) &\ge V_e(Z(0), r(0)) + \int_0^t \widetilde{H}_e(Z(s), r(s)) \, \mathrm{d}s + M_e(t)\\
&\ge V_e(Z(0), r(0)) - 2A - (B_* + \delta_*)T_* + \frac{3\delta_*}{4}t  \\
&\ge u_0 + 1 + \frac{3\delta_*}{4}t. 
\end{aligned}
\end{equation}

If \(\tau_{u_0}^* < \infty\), let \(t \to \tau_{u_0}^*\). By path continuity, we obtain \(V_e(Z(\tau_{u_0}^*), r(\tau_{u_0}^*)) \ge u_0 + 1\), which contradicts the definition of the stopping time. Hence, \(\tau_{u_0}^* = \infty\) on \(G\), and thus
\[
\mathbb{P}_{z,k}\{\tau_{u_0}^* < \infty\} \le \mathbb{P}_{z,k}(G^c) \le \varepsilon, \qquad (z,k) \in D_{H_0, d_*(H_0, \varepsilon)}.
\]

On the event \(G\), (\ref{ve}) holds for all \(t \ge 0\). Furthermore, from \(\ln I_1(t) \le -V_e(Z(t), r(t))\), we obtain the explicit pathwise exponential upper bound
\[
I_1(t) \le e^{-u_0 - 1} \exp\left(-\frac{3\delta_*}{4}t\right), \qquad t \ge 0, \ \omega \in G.
\]

Combining (\ref{ve}) and \(\mathbb{P}_{z,k}(G) \ge 1 - \varepsilon\), we obtain (\ref{i1miejue}). Take \(H_0 = 2\) and \(\varepsilon = 1/10\), denote \(\delta_0 = d_*(2, 1/10) \in (0, 1]\). Fix arbitrary \(k_* \in \mathcal{M}\), and choose the interior initial value \((z_*, k_*) = (1, 1, 1, \delta_0/2, 1, k_*) \in D_{2, \delta_0}\). From (\ref{i1miejue}), we have
\begin{equation}\label{jutii1}
\mathbb{P}_{z_*, k_*}\left\{ \limsup_{t \to \infty} \frac{\ln I_1(t)}{t} \le -\frac{3\delta_*}{4} \right\} \ge \frac{9}{10}. 
\end{equation}

 Suppose there exists an interior invariant probability measure $\pi_c\in\mathcal{P}_{\mathrm{inv}}
(\mathbb{R}_+^{5,*}\times\mathcal{M})$. By Lemma \ref{lem3}, the interior process is positive Harris recurrent, and the ergodic strong law of large numbers holds. Take \(n_K\) sufficiently large such that \(A_{n_K} = [n_K^{-1}, n_K]^5 \times \mathcal{M}\), \(\pi_{\text{c}}(A_{n_K}) > 0\). Then starting from the initial value \((z_*, k_*)\), almost surely we have
\[
\frac{1}{t}\int_0^t \mathbf{1}_{A_{n_K}}(Z(s), r(s)) \, \mathrm{d}s \to \pi_{\text{c}}(A_{n_K}) > 0.
\]

On the other hand, on the positive probability event in (\ref{jutii1}), \(I_1(t) \to 0\), so the trajectory eventually leaves \(A_{n_K}\) permanently, and thus \(\frac{1}{t}\int_0^t \mathbf{1}_{A_{n_K}}(Z(s), r(s)) \, \mathrm{d}s \to 0\), a contradiction. Therefore, $\mathcal{P}_{\mathrm{inv}}(\mathbb{R}_+^{5,*}
\times\mathcal{M})=\emptyset$.
\end{proof} 

\begin{proof}[\bfseries Proof of Theorem 2.2]

(i)Given \(\rho > 0\), the set \(\{I_1 > 0, I_2 = 0\}\) is instantly exited into \(\{I_2 > 0\}\), which precludes the existence of an invariant measure supported on this part of the boundary. The boundary \(\{s v_1 v_2 = 0\}\) admits no invariant measure either. More precisely, define
\[
D_{\text{f}} = \{(z,k) \in \mathbb{R}_+^{5}\times\mathcal{M} : sv_1v_2 = 0\} \cup \{(z,k) \in \mathbb{R}_+^{5}\times\mathcal{M} : i_1 > 0, i_2 = 0\}.
\]

The aforementioned positivity result implies that \(P_t((z,k), D_{\text{f}}) = 0\) for every \(t > 0\) and \((z,k) \in \mathbb{R}_+^{5}\times\mathcal{M}\). Consequently, any invariant probability measure \(\pi\) of the full system satisfies \(\pi(D_{\text{f}}) = 0\). Moreover, as the sign of \(I_1\) is invariant, the sets \(\{i_1 = 0\}\) and \(\{i_1 > 0\}\) are mutually inaccessible in finite time. Suppose \(\pi(\{i_1 > 0\}) > 0\). Then the restriction of \(\pi\) to this set, normalized to a probability measure, remains invariant. As it is supported away from \(D_{\text{f}}\), this yields an invariant probability measure on \(\mathbb{R}_+^{5,*}\times\mathcal{M}\), thereby contradicting Lemma \ref{lemi1miejue}. Hence, \(\pi(E_0) = 1\). From the relative compactness and limit invariance in Lemma \ref{lem1}, it follows that any weak limit of
$\widehat{\Pi}_t(\cdot)$ as $t\to\infty$ must be
of the form
\[
\pi = b\widehat{\nu}_0 + (1-b)\widehat{\mu}_\phi, \quad b \in [0,1].
\]

Let
\[
M_4(t) = \int_0^t \sigma_4(r(u)) \, \mathrm{d}W_4(u), \qquad M_5(t) = \int_0^t \sigma_5(r(u)) \, \mathrm{d}W_5(u).
\]

By the law of large numbers, \(M_j(t)/t \to 0\) almost surely,
\begin{align}
\frac{\ln I_1(t)}{t}
&=\frac{\ln i_1}{t}
+\sum_{k\in\mathcal{M}}\int_{\mathbb{R}_+^5}
\left(h(s,i_1,k)-c_3(k)-\frac{\sigma_4^2(k)}{2}\right)
\widehat{\Pi}_t(\mathrm{d}z,k)
+\frac{M_4(t)}{t},\label{Ini1}\\ 
\frac{\ln I_2(t)}{t}
&=\frac{\ln i_2}{t}
+\sum_{k\in\mathcal{M}}\int_{\mathbb{R}_+^5}
\left(h(s,i_2,k)-c_4(k)-\frac{\sigma_5^2(k)}{2}\right)
\widehat{\Pi}_t(\mathrm{d}z,k)
+\frac{1}{t}\int_0^t\rho(r(u))
\frac{I_1(u)}{I_2(u)}\mathrm{d}u
+\frac{M_5(t)}{t}. \label{Ini2}
\end{align}

For any subsequence \(t_n \to \infty\), if $\widehat{\Pi}_{t_n}(\cdot)$ converges weakly to an invariant probability measure \(\pi\), then by Lemma \ref{lem2} and (\ref{eq:threshold-identities}) we obtain
\begin{align*}
&\lim_{n \to \infty} \sum_{k \in \mathcal{M}} \int_{\mathbb{R}_+^5} \left( h(s, i_2, k) - c_4(k) - \frac{\sigma_5^2(k)}{2} \right) \widehat{\Pi}_{t_n}(\mathrm{d}z)  = \sum_{k \in \mathcal{M}} \int_{\mathbb{R}_+^5} \left( h(s, i_2, k) - c_4(k) - \frac{\sigma_5^2(k)}{2} \right) \pi_k(\mathrm{d}z) = b\lambda_\phi.
\end{align*}

Along this weakly convergent subsequence, we rewrite  (\ref{Ini2}):
\[
\frac{\ln I_2(t_n)}{t_n} = \frac{\ln i_2}{t_n} + \sum_{k \in \mathcal{M}} \int_{\mathbb{R}_+^5} \left( h(s, i_2, k) - c_4(k) - \frac{\sigma_5^2(k)}{2} \right)\widehat{\Pi}_{t_n}(\mathrm{d}z) + \frac{1}{t_n} \int_0^{t_n} \rho(r(u)) \frac{I_1(u)}{I_2(u)} \, \mathrm{d}u + \frac{M_5(t_n)}{t_n}.
\]

The integral source term is non-negative, and both the initial value term and the martingale term tend to zero, so taking the limit inferior yields \(\liminf_{n \to \infty} \ln I_2(t_n)/t_n \ge b\lambda_\phi\). On the other hand, \(I_2(t) \le 1 + N(t)\) and (\ref{fangc2.5}) of Theorem \ref{ju} give
\[
\limsup_{n \to \infty} \frac{\ln I_2(t_n)}{t_n} \le \limsup_{t \to \infty} \frac{\ln(1 + N(t))}{t} \le 0.
\]

Therefore,
\[
b\lambda_\phi \le \liminf_{n \to \infty} \frac{\ln I_2(t_n)}{t_n} \le \limsup_{n \to \infty} \frac{\ln I_2(t_n)}{t_n} \le 0.
\]

Since $b\geq 0$ and $\lambda_\phi>0$, we must have
$b=0$. Hence,
\begin{equation}\label{cedumu2}
\widehat{\Pi}_t(\cdot)
\text{ converges weakly to }
\widehat{\mu}_\phi
\text{ as } t\to\infty,\quad \text{a.s.}
\end{equation}

Since assumption \ref{ass:H2}, by (\ref{cedumu2}) and Lemma \ref{lem2}, we obtain
\begin{align*}
\lim_{t \to \infty} \sum_{k \in \mathcal{M}} \int_{\mathbb{R}_+^5} \left( h(s, i_1, k) - c_3(k) - \frac{\sigma_4^2(k)}{2} \right) \widehat{\Pi}_{t, k}(\mathrm{d}z) &= \sum_{k \in \mathcal{M}} \int_{ E_0} \left( h(s, i_1, k) - c_3(k) - \frac{\sigma_4^2(k)}{2} \right) \widehat{\mu}_{\phi, k}(\mathrm{d}z) \\
&= \sum_{k \in \mathcal{M}} \int_{(0, \infty)^4} \left( h(s, 0, k) - c_3(k) - \frac{\sigma_4^2(k)}{2} \right) \mu_{\phi, k}(\mathrm{d}s, \mathrm{d}v_1, \mathrm{d}v_2, \mathrm{d}i_2) \\
&= \lambda_{1|\phi}, \qquad \text{a.s.}
\end{align*}

On the other hand, by the strong law of large numbers for continuous martingales,
\[
\lim_{t \to \infty} \frac{\int_0^t \sigma_4(r(u)) \, \mathrm{d}W_4(u)}{t} = 0, \qquad \text{a.s.}
\]

Let \(\Omega_*\) denote the event that both of the above limits hold simultaneously. Since a finite intersection of probability-\(1\) events also has probability \(1\), it follows that \(\mathbb{P}_{z,k}(\Omega_*) = 1\). Thus, for any \(\omega \in \Omega_*\), by (\ref{Ini1}) and \(\ln i_1/t \to 0\), we obtain
\[
\lim_{t\to\infty} \frac{\ln I_1(t)}{t} = \lambda_{1|\phi} < 0.
\]

Consequently, since \((z,k) \in \mathbb{R}_+^{5,*}\times\mathcal{M}\) is arbitrary, the first strain goes extinct exponentially almost surely starting from any interior initial value, yielding
\begin{equation}\label{I1zhishu}
\mathbb{P}_{z,k}\left\{ \lim_{t\to\infty} \frac{\ln I_1(t)}{t} = \lambda_{1|\phi} < 0 \right\} = 1. 
\end{equation}

Furthermore, from (\ref{cedumu2}), Lemma \ref{lem2}, and (\ref{eq:stationaryf2}), it follows that
\[
\lim_{t\to\infty} \sum_{k \in \mathcal{M}} \int_{\mathbb{R}_+^5} \left( h(s, i_2, k) - c_4(k) - \frac{\sigma_5^2(k)}{2} \right) \widehat{\Pi}_{t,k}(\mathrm{d}z) =  \sum_{k \in \mathcal{M}} \int_{ E_0} \left( h(s, i_2, k) - c_4(k) - \frac{\sigma_5^2(k)}{2} \right) \widehat{\mu}_{\phi,k}(\mathrm{d}z) = 0.
\]

Let
$\mathcal{R}(t) := \frac{1}{t} \int_0^t \rho(r(u)) \frac{I_1(u)}{I_2(u)} \, \mathrm{d}u $.
By (\ref{Ini2}), we have \(\ln I_2(t)/t = \mathcal{R}(t) + o(1)\) a.s., while \(\limsup_{t\to\infty} \ln I_2(t)/t \le 0\). Therefore,
\[
0 \le \liminf_{t\to\infty} \mathcal{R}(t) \le \limsup_{t\to\infty} \mathcal{R}(t) \le 0.
\]

Hence, \(\mathcal{R}(t) \to 0\), which yields
\[
\lim_{t\to\infty} \frac{\ln I_2(t)}{t} = 0 \qquad \text{a.s.}
\]

Consequently,
\begin{equation}\label{I1I2zhishu}
\lim_{t\to\infty} \frac{1}{t} \ln \frac{I_1(t)}{I_2(t)} = \lambda_{1|\phi} < 0 \qquad \text{a.s.} 
\end{equation}

(ii) Let
$Y^c(t) = (S(t), V_1(t), V_2(t), I_2(t)),  Y(t) = (Y^c(t), r(t)),  \mathbf{B} = (W_1, W_2, W_3, W_5)^\top$. The drift of $I_2(t)$ boundary system is \(b_\phi\), and the diffusion matrix is
$D(y, k) = \operatorname{diag}(\sigma_1(k)s, \sigma_2(k)v_1, \sigma_3(k)v_2, \sigma_5(k)i_2)$.
 \(Y\) denotes the process including the environmental variable, with the convention
\[
b_\phi(Y) = b_\phi(Y^c, r), \qquad D(Y) = D(Y^c, r).
\]

The projection of the full system can be written as
\begin{equation}\label{touying}
\mathrm{d}Y^c(t) = b_\phi(Y(t)) \, \mathrm{d}t + D(Y(t))(\mathrm{d}\mathbf{B}(t) + u(t) \, \mathrm{d}t), 
\end{equation}
where
\[
u(t) = \left( -\frac{I_1(t)}{\sigma_1(r(t))F(S(t), I_1(t), r(t))}, 0, 0, \frac{\rho(r(t))I_1(t)}{\sigma_5(r(t))I_2(t)} \right)^\top.
\]

Due to the bounded environment, \(F \ge c_0\), and the positivity of the noise,
\[
|u(t)|^2 \le C \left[ I_1(t)^2 + \left( \frac{I_1(t)}{I_2(t)} \right)^2 \right].
\]

 By (\ref{I1zhishu}) and (\ref{I1I2zhishu}), on the same event of probability one, there exists a random time \(T_{\text{p}} < \infty\) such that for all \(t \ge T_{\text{p}}\),
\[
I_1(t) \le e^\frac{\lambda_{1|\phi}t}{2}, \qquad \frac{I_1(t)}{I_2(t)} \le e^\frac{\lambda_{1|\phi}t}{2}.
\]

Therefore,
\[
|u(t)|^2 \le 2C e^\frac{\lambda_{1|\phi}t}{2}, \qquad \int_T^\infty |u(t)|^2 \, \mathrm{d}t \le \frac{2C}{\chi} e^\frac{\lambda_{1|\phi}t}{2} \quad \forall T \ge T_{\text{p}}.
\]

On the other hand, on every finite interval \([0, L]\), we have
$\sup_{0 \le t \le L} I_1(t) < \infty, \inf_{0 \le t \le L} I_2(t) > 0 $ a.s..
Combining  with \(F \ge c_0\), we know that \(\int_0^L |u(t)|^2 \, \mathrm{d}t < \infty\). Hence
\begin{equation}\label{AT}
A_T := \int_T^\infty |u(t)|^2 \, \mathrm{d}t < \infty, \qquad A_T \to 0 \qquad \text{a.s.} \
\end{equation}

Fix a deterministic time \(T \ge 0\) and \(\varepsilon > 0\), and define
\[
\tau_{\text{e}} = \inf \left\{ t \ge T : \int_T^t |u(s)|^2 \, \mathrm{d}s \ge \varepsilon \right\}, \qquad v(s) = u(s)\mathbf{1}_{\{T \le s < \tau_{\text{e}}\}},
\]
Thus \(\int_T^\infty |v(s)|^2 \, \mathrm{d}s \le \varepsilon\). To avoid directly changing the measure on an infinite time horizon, for each fixed \(t > T\), define
\[
L_t = \exp \left[ -\int_T^t v(s)^\top \, \mathrm{d}\mathbf{B}(s) - \frac{1}{2} \int_T^t |v(s)|^2 \, \mathrm{d}s \right], \qquad \left. \frac{\mathrm{d}\mathbb{Q}^{(t)}}{\mathrm{d}\mathbb{P}_{z,k}} \right|_{\mathcal{F}_t} = L_t.
\]

Let
\[
\mathcal{H}_{T,t} = \mathcal{F}_T \vee \sigma\{r(a), W_4(a) - W_4(T) : T \le a \le t\}, \qquad \mathcal{G}_s = \mathcal{F}_s \vee \mathcal{H}_{T,t}, \quad T \le s \le t.
\]

Since \(\boldsymbol{B}\) is independent of \((r, W_4)\), its increments after \(T\) remain Brownian with respect to \((\mathcal{G}_s)\) under \(\mathbb{P}_{z,k}\). The energy bound and Novikov's criterion \cite[Section 3.5.D]{Karatzas1991} give \(\mathbb{E}_{z,k}[L_t \mid \mathcal{H}_{T,t}] = L_T = 1\), so the two measures agree on \(\mathcal{H}_{T,t}\). By Girsanov's theorem \cite[Section 3.5.A]{Karatzas1991} , the process
\[
\overline{\boldsymbol{B}}(s) - \overline{\boldsymbol{B}}(T) = \boldsymbol{B}(s) - \boldsymbol{B}(T) + \int_T^s v(a) \, \mathrm{d}a, \qquad T \le s \le t,
\]
is a four-dimensional standard Brownian motion with respect to \((\mathcal{G}_s)\) under \(\mathbb{Q}^{(t)}\), and is therefore independent of \(\mathcal{G}_T = \mathcal{H}_{T,t}\).
Therefore, for any \(A \in \mathcal{H}_{T,t}\) and any event \(C\) determined by these Brownian increments, we have
\begin{equation} \label{eq:conditional-drivers}
\mathbb{Q}^{(t)}(A \cap C \mid \mathcal{F}_T) = \mathbb{P}_{z,k}(A \mid \mathcal{F}_T) \cdot \mathbb{Q}^{(t)}(C).
\end{equation}

Taking \(A\) as an event of the environmental path, we know that, given \(\mathcal{F}_T\), \(r\) still evolves from \(r(T)\) according to the generator matrix \(Q\) and is independent of the aforementioned Brownian increments.

Let \(d_t\) denote the total variation distance between the two measures on \(\mathcal{F}_t\), i.e., 
\[
d_t = \sup_{A \in \mathcal{F}_t} |\mathbb{P}_{z,k}(A) - \mathbb{Q}^{(t)}(A)|.
\]

By the energy bound, the stochastic integral \(\int_T^t v(s)^\top \, \mathrm{d}\boldsymbol{B}(s)\) has zero mean under \(\mathbb{P}_{z,k}\). 
Substituting the density \(L_t\) into the relative entropy and applying Pinsker's inequality \cite[Lemma~2.5(i)]{Tsybakov2009}, we obtain
\begin{align*}
d_t \le \frac{1}{2} \left( \mathbb{E}_{z,k} \int_T^t |v(s)|^2 \, \mathrm{d}s \right)^{1/2}\le \frac{\sqrt{\varepsilon}}{2}.
\end{align*}

Under \(\mathbb{Q}^{(t)}\), starting from the initial value \(Y(T)\) at time \(T\), we construct $I_2(t)$ boundary process using the same \(\widetilde{\boldsymbol{B}}\) and environmental chain:
\[
Y^\phi(t) = (Y^{c,\phi}(t), r(t)), \qquad Y^{c,\phi} = (S_\phi, V_{1,\phi}, V_{2,\phi}, I_{2,\phi}), \qquad Y^{c,\phi}(T) = Y^c(T).
\]

Substituting \(\mathrm{d}\boldsymbol{B} = \mathrm{d}\widetilde{\boldsymbol{B}} - v \, \mathrm{d}t\) into (\ref{touying}) yields, under \(\mathbb{Q}^{(t)}\),
\[
\mathrm{d}Y^c = b_\phi(Y) \, \mathrm{d}t + D(Y) \, \mathrm{d}\widetilde{\boldsymbol{B}} + D(Y)(u-v) \, \mathrm{d}t.
\]

For \(T \le s < \tau_{\text{e}}\), \(v(s) = u(s)\), and the last term vanishes exactly. Therefore, \(Y\) and \(Y^\phi\) share the same initial value, the same driving process, and the same equation on this interval. For \(f \in C_c^2(E_\phi)\), applying Itô's formula to \(Y^\phi\) under \(\mathbb{Q}^{(t)}\) yields the same generator as the original boundary system:
\begin{align*}
\mathcal{L}_\phi f(y,k) &= b_\phi(y,k) \cdot \nabla_y f(y,k) + \frac{1}{2}\operatorname{tr}\left(D(y,k)D(y,k)^\top \nabla_y^2 f(y,k)\right)  + \sum_{\ell \neq k} q_{k\ell}[f(y,\ell) - f(y,k)].
\end{align*}

 Hence, for any bounded Borel function \(f\),
$\mathbb{E}_{\mathbb{Q}^{(t)}}[f(Y^\phi(t)) \mid \mathcal{F}_T] = P_{t-T}^\phi f(Y(T)) $ a.s..
Let \(\nu_T = \operatorname{Law}_{z,k}(Y(T))\) since the change of measure does not alter the distribution on \(\mathcal{F}_T\),
$\operatorname{Law}_{\mathbb{Q}^{(t)}}(Y^\phi(t)) = \nu_T P_{t-T}^\phi$.

For any Borel set \(A \subset E_\phi\), we have
\begin{align*}
\left| \mathbb{P}_{z,k}\{Y(t) \in A\} - \nu_T P_{t-T}^\phi(A) \right| &\le \left| \mathbb{P}_{z,k}\{Y(t) \in A\} - \mathbb{Q}^{(t)}\{Y(t) \in A\} \right| + \mathbb{Q}^{(t)}\{Y(t) \neq Y^\phi(t)\} \\
&\le d_t + \mathbb{Q}^{(t)}\{\tau_{\text{e}} \le t\}.
\end{align*}

Since \(\{\tau_{\text{e}} \le t\} \in \mathcal{F}_t\) and this implies \(A_T \ge \varepsilon\),
\[
\mathbb{Q}^{(t)}\{\tau_\varepsilon\leq t\}
\leq \mathbb{P}_{z,k}\{\tau_\varepsilon\leq t\}+d_t
\leq \mathbb{P}_{z,k}\{A_T\geq\varepsilon\}+d_t.
\]
Taking the supremum over \(A\), we obtain
\begin{equation}\label{final}
\begin{aligned}
\|\operatorname{Law}_{z,k}(Y(t)) - \nu_T P_{t-T}^\phi\|_{\text{TV}} &\le d_t + \mathbb{Q}^{(t)}(\tau_{\text{en}} \le t) \le 2d_t + \mathbb{P}_{z,k}(\tau_{\text{en}} \le t)\le \sqrt{\varepsilon} + \mathbb{P}_{z,k}(A_T \ge \varepsilon), \quad \forall t > T.
\end{aligned} 
\end{equation}

 Fix \(T\), \(Y(T) \in E_\phi\) almost surely. By (\ref{eq:boundaryTV}) and the bounded convergence theorem,
\begin{align*}
\|\nu_T P_{t-T}^\phi - \mu_\phi\|_{\text{TV}} &\le \sum_{k \in \mathcal{M}} \int_{(0,\infty)^4} \|P_{t-T}^\phi((y,k), \cdot) - \mu_\phi\|_{\text{TV}} \, \nu_{T,k}(\mathrm{d}y),
\end{align*}
where the integrand on the right-hand side  converges to zero as \(t \to \infty\). Combining with (\ref{final}),
\[
\limsup_{t \to \infty} \|\operatorname{Law}_{z,k}(Y(t)) - \mu_\phi\|_{\text{TV}} \le \sqrt{\varepsilon} + \mathbb{P}_{z,k}(A_T \ge \varepsilon).
\]

Letting \(T \to \infty\) and using (\ref{AT}), and then letting \(\varepsilon \to 0\), we obtain
\[
\lim_{t \to \infty} \|\operatorname{Law}_{z,k}(Y(t)) - \mu_\phi\|_{\text{TV}} = 0.
\]
\end{proof}

\section{Proof of two-strain coexistence}

We use the same proof for the following two systems:
1.The original system, with \(y=I_1\), \(j_y=4\), \(g_y=  h(s, i_1, k) - c_3(k) - \frac{\sigma_4^2(k)}{2}\), and noise indices \(\mathcal J=\{1,2,3,4,5\}\). 2.
 The restriction to \(I_1=0\), with \(y=I_2\), \(j_y=5\), \(g_y= h(s, i_2, k) - c_4(k) - \frac{\sigma_5^2(k)}{2}\), and \(\mathcal J=\{1,2,3,5\}\).
Thus \(g_y(s,y,k) = h(s,y,k) - b_y(k)\), where
\[
b_y(k) = 
\begin{cases} 
c_3(k) + \sigma_4^2(k)/2, & y = I_1, \\ 
c_4(k) + \sigma_5^2(k)/2, & y = I_2 \text{ on } I_1 = 0. 
\end{cases}
\]

\begin{assumption}\label{tiaojianb}
The set \(\{y=0\}\) has finitely many ergodic invariant measures \(\nu^{(1)},\ldots,\nu^{(m_0)}\), and
\[
\lambda_* := \min_{1\le j\le m_0}\int g_y(s,0,k)\,\nu^{(j)} (dz,dk)> 0.
\]
Equivalently,
\begin{equation}
\min_{\nu \in \mathrm{Conv}\{\nu^{(1)}, \dots, \nu^{(m_0)}\}} \int g_y(s,0,k) \, \nu(dz, dk) = \lambda_* > 0. 
\end{equation}
\end{assumption}

\begin{remark}
The assumptions of this paper follow the idea of Hening and
Nguyen\cite{Hening2018}, who characterize repulsion away from the boundary
in terms of invasion rates. Assumption~1.2 of that paper requires
$$
\max_{1\le i\le n}\lambda_i(\mu)>0,
\qquad \forall\,\mu\in\operatorname{Conv}(\mathcal M_\partial),
$$
where $\mathcal M_\partial$ denotes the set of ergodic invariant probability
measures supported on the whole extinction boundary. Thus, for every convex
combination $\mu$ of these ergodic measures, at least one species has a positive
invasion rate, and the species that does so may vary with $\mu$. Given the specific structure of our model, the
assumption adopted here concerns a prescribed invariant boundary $\{y=0\}$ and
requires that one and the same infected variable $y$ have a positive average
invasion rate under every invariant probability measure on that boundary, with a
common lower bound $\lambda_*>0$.

\end{remark}

By It\^o's formula
\[
d\ln y(t)=g_y(S(t),y(t),r(t))\,dt
+\sigma_{j_y}(r(t))\,dW_{j_y}(t),
\]
In particular \(|g_y|\le s/c_0+b_y(k)\).

Take a sufficiently small \(p \in (0,1)\) such that, for all \(k \in \mathcal{M}\), \(\mu(k) - p b_y(k) > 0\). Define
\[
\hat{\lambda}_1 := \frac{1}{3} \min_{k \in \mathcal{M}} \{ \mu(k) - p b_y(k) \} > 0.
\]

Let
\[
H^*(z, k) = \mathcal{L} \ln (1+N) - p g_y(s, y, k)= \frac{b_N}{1+N} - \frac{a_N}{2(1+N)^2}-p g_y(s, y, k).
,
\]
where $b_N,a_N$ is defined in (\ref{InN}). Since \(g_y \ge -b_y(k)\), we obtain 
\begin{align*}
H^*(z, k) &\le  \frac{b_N}{1+N} -p g_y(s, y, k) \le \frac{\Lambda(k) - \mu(k)N}{1 + N} + p b_y(k) =  -\mu(k) + p b_y(k) + \frac{\Lambda(k) + \mu(k)}{1 + N}.
\end{align*}

Take a sufficiently large \(H_1 \ge 1\) such that
$\frac{\max_{k \in \mathcal{M}} \{ \Lambda(k) + \mu(k) \}}{1 + H_1} \le \hat{\lambda}_1$.
\begin{equation}\label{Hc}
\begin{aligned}
&H^* \le -2 \hat{\lambda}_1 \quad \text{for any } z=(s,v_1,v_2,i_1,i_2,k) \text{ with } N(z) > H_1, \\
&H^* \le \max_{k \in \mathcal{M} }\{\Lambda(k)+p b_y(k)\} \quad \text{for any } (z,k) \in \mathbb{R}_+^{5} \times \mathcal{M},
\end{aligned}
\end{equation}

Finally, we define:
\[
\beta_j(z,k)=\frac{\sigma_j(k)z_j}{1+N}
-p\sigma_{j_y}(k)\mathbf{1}_{\{j=j_y\}}.
\]
Since $z_{j_y}=y$,
\begin{equation}\label{beta}
\begin{aligned}
\Gamma(z,k)
=\sum_{j\in\mathcal J}\beta_j^2
&=\frac{a_N}{(1+N)^2}+p^2\sigma_{j_y}^2(k)
-2p\sigma_{j_y}^2(k)\frac {y}{1+N}\\
&\le a_k(1+p^2) \le 2a_k
.
\end{aligned}
\end{equation}
where $a_k = \max_{j \in J} \sigma_j^2(k)$.

\begin{lemma}\label{lem5}
Define
$\theta_0=\min\left\{1,
\frac{\hat{\lambda}_1}{\max_{k\in\mathcal{M}}a_k}
\right\}$,
For \(0 < \theta \le \theta_0\), let
\[
V_\theta(z,k)  = e^{\theta(\ln(1+N) - p \ln y)} = (1 + N)^\theta y^{-p\theta}.
\]
For the original system, we consider
$(z,k)\in\mathbb{R}_+^5\times\mathcal{M}$ with $i_1>0$.
For the restricted system, we consider
$(z,k)\in E_0\times\mathcal{M}$ with $i_2>0$.
We have the following conclusions.

\begin{enumerate}
     \item[(i)] \(\mathcal{L}V_\theta(z,k) \le -\theta \hat{\lambda_1} V_\theta(z,k)\) for any \(z=(s,v_1,v_2,i_1,i_2,k)\) with \(N(z) > H_1\).
    
    \item[(ii)] Let \(\hat{c}_1=\max_{k\in\mathcal{M}}
\{\Lambda(k)+pb_y(k)\}
+\max_{k\in\mathcal{M}}a_k\). Then
    \[
        \mathcal{L}V_\theta(z,k) \le \theta \hat{c}_1 V_\theta(z,k)
    \]
   for any initial condition $(z,k)$ specified above. As a result,
    \[
       \mathbb{E}_{z,k}\left[
e^{-\theta\hat{c}_1\tau_0}
V_\theta(Z(\tau_0),r(\tau_0))
\right]\leq V_\theta(z,k)
    \]
    for any initial condition \((z,k) \in \mathbb{R}_+^{5,*} \times \mathcal{M}\) and any bounded stopping time \(\tau_0\).
    
    \item[(iii)] Define \(\tau_{H_1} = \inf\{t \ge 0 : N(Z(t)) \le H_1\}\). Then for every \(t \ge 0\),
    \[
    \mathbb{E}_{z,k} \left[ e^{\theta \hat{\lambda_1} (t \wedge \tau_{H_1})} V_\theta(Z(t \wedge \tau_{H_1}), r(t \wedge \tau_{H_1})) \right] \le V_\theta(z,k).
    \]
\end{enumerate}
\end{lemma}
\begin{proof}
Since \(V_\theta\) does not explicitly contain the environmental variable, the switching part is
\[
\sum_{\ell \in \mathcal{M}} q_{k\ell} V_\theta(z, \ell) = V_\theta(z) \sum_{\ell \in \mathcal{M}} q_{k\ell} = 0.
\]

Applying Itô's formula,
\begin{align}
\begin{aligned}
\frac{\mathcal{L}V_\theta(z,k)}{V_\theta(z,k)} &= \frac{\theta \mathcal{L}N}{1 + N} - p\theta \left[ \frac{s}{F(s,i_1,k)} - c_3(k) \right]  - \frac{\theta \sum_{j=1}^5 \sigma_j^2(k)z_j^2}{2(1 + N)^2}  + \frac{p\theta}{2} \sigma_4^2(k) \\
&\quad + \frac{\theta^2}{2} \left[ \frac{\sum_{j=1}^5 \sigma_j^2(k)z_j^2}{(1+N)^2} - \frac{2p\sigma_4^2(k)i_1}{1+N} + p^2\sigma_4^2(k) \right]\\
&= \theta \left[ \frac{\mathcal{L}N}{1+N} - \frac{\sum_{j=1}^5 \sigma_j^2(k)z_j^2}{2(1+N)^2}   - p \left(\frac{s}{F(s, i_1, k)} -c_3(k) - \frac{\sigma_4^2(k)}{2} \right)\right] \\
&\quad + \frac{\theta^2}{2} \left[ \frac{\sum_{j=1}^5 \sigma_j^2(k)z_j^2}{(1+N)^2} - \frac{2p\sigma_4^2(k)i_1}{1+N} + p^2\sigma_4^2(k) \right]\\
&= \theta \big( \mathcal{L} \ln (1+N) - p g_y(s, y, k) \big) + \frac{\theta^2}{2} \Gamma(z,k)\\
&=\theta H^*(z, k)+\frac{\theta^2}{2} \Gamma(z,k).
\end{aligned}
\end{align}

When \(N > H_1\), substituting equations (\ref{Hc}) and (\ref{beta}), we obtain
\begin{align*}
\frac{\mathcal{L}V_\theta(z,k)}{V_\theta(z,k)} 
&\le \theta(-2\hat{\lambda}_1) + \frac{\theta^2}{2}(1+p^2)a_k \\
&\le -2\theta\hat{\lambda}_1 + \frac{\theta^2}{2} \cdot 2a_k \\
&\le -\theta \hat{\lambda}_1 .
\end{align*}

On the other hand, by (\ref{beta}) we have
\begin{equation}\label{global}
\frac{\mathcal{L}V_\theta(z,k)}{V_\theta(z,k)} \le \theta \max_{k \in \mathcal{M}} \{ \Lambda(k) + p b_y(k) \} + \theta^2 a_k \le \theta \hat{c}_1, \quad \text{for any initial state $(z,k)$ with $y>0$.}
\end{equation}

By (\ref{global}) and Dynkin's formula, for any bounded stopping time \(\tau_0\), we have
\begin{equation}\label{tingshi}
\mathbb{E}_{z,k}\left[
e^{-\theta\hat{c}_1\tau_0}
V_\theta(Z(\tau_0),r(\tau_0))
\right]\leq V_\theta(z,k).
\end{equation}

In particular, taking \(\tau_0 = t\) in (\ref{tingshi}), we obtain
\begin{equation}
\mathbb{E}_{z,k} V_\theta(Z(t)) \le e^{\theta \hat{c}_1 t} V_\theta(z), \qquad t \ge 0. 
\end{equation}

Let
\[
\tau_{H_1} = \inf\{t \ge 0 : N(Z(t)) \le H_1\}.
\]

Similarly, by part (i),  we have
\begin{equation}
\mathbb{E}_{z,k} \left[ e^{\theta \hat{\lambda}_1 (t \wedge \tau_{H_1})} V_\theta(Z(t \wedge \tau_{H_1})) \right] \le V_\theta(z). 
\end{equation}

This completes the proof.
\end{proof}

\begin{lemma}\label{lem6}
For any $H\geq1$, let
\[
\begin{aligned}
B_H&=[0,H]^3\times[H^{-1},H]
\times[0,H]\times\mathcal M,\\
B_H^{(4)}&=[0,H]^3\times[H^{-1},H]
\times\mathcal M.
\end{aligned}
\]
For any $\Delta>0$, there exists a nontrivial measure
$\mu$ on the corresponding state space such that
$\mathbb P_{z,k}
\{(Z(\Delta),r(\Delta))\in A\}
\geq\mu(A)$
for any Borel set $A$ in the corresponding state space
and any $(z,k)\in B_H$ or $B_H^{(4)}$, respectively.
Consequently, these sets are small, and hence petite,
with respect to the corresponding sampled Markov chains.

Moreover, every nonempty open subset of the corresponding
interior is accessible from any interior initial state
at any positive time.
\end{lemma}

\begin{proof}
By Theorem \ref{ju} the solution starting from any point
in $B_H$ or $B_H^{(4)}$ enters the corresponding
interior almost surely at every positive time.
By the Feller property, compactness, and the
irreducibility of the Markov chain, the process enters
a common interior compact set in a prescribed regime
with uniformly positive probability.
The proof is omitted because it is very similar to the proof of \cite[Lemma 5.4]{nguyen2020}. 
\end{proof}

\begin{lemma}\label{lem7}
Let $n^*\geq 2$ be an integer such that
$\hat{c}_1-(n^*-1)\hat{\lambda}_1<0$ and $b=\frac{1}{8}p \lambda_*$. Suppose that Assumption~\ref{tiaojianb} holds. 
There exist a sufficiently large \(T^* \ge 1\) and sufficiently small \(\delta_2 \in (0,1)\) and \(\theta \in (0,\theta_0]\) 
such that, for any initial state \((z,k) \in \mathbb{R}_+^5 \times \mathcal{M}\) satisfying 
\(N(z) \le H_1\) and \(0 < y \le \delta_2\), 
\[
\mathbb{E}_{z,k} V_\theta(Z(T)) \le e^{-b \theta T} V_\theta(z), 
\qquad \forall T \in [T^*, n^*T^*],
\]
where \(V_\theta\) is defined in Lemma \ref{lem5}.
\end{lemma}

\begin{proof}
Let \(E_y^0\) denote the extinction boundary of the corresponding system; namely, \(E_y^0 = E_0\) if \(y = i_1\), and \(E_y^0 = E_{00}\) if \(y = i_2\).
For any $\nu\in\mathcal P_{\mathrm{inv}}(E_y^0\times\mathcal{M})$,
 applying Itô's formula to
$\ln(1+N)$ yields
\[
\begin{aligned}
&\ln(1+N(Z(t)))-\ln(1+N(Z(0)))=\int_0^t
\mathcal L\ln(1+N)(Z(u),r(u))\,du+\sum_{j\in J}\int_0^t
\frac{\sigma_j(r(u))Z_j(u)}
{1+N(Z(u))}\,dW_j(u).
\end{aligned}
\]
Since $\mathcal L\ln(1+N)$ and the integrands in
the stochastic integrals are bounded, by the
invariance of $\nu$ and Fubini's theorem, we obtain
\[
\begin{aligned}
0
&=\mathbb E_\nu\left[
\ln(1+N(Z(t)))-\ln(1+N(Z(0)))
\right]\\
&=\mathbb E_\nu\int_0^t
\mathcal L\ln(1+N)(Z(u),r(u))\,du\\
&=t\sum_{k\in\mathcal M}
\int_{\{z:y=0\}}
\mathcal L\ln(1+N)(z,k)\,\nu(dz,k).
\end{aligned}
\]
Consequently,
\[
\sum_{k\in\mathcal M}
\int_{\{z:y=0\}}
\mathcal L\ln(1+N)(z,k)\,\nu(dz,k)=0.
\]

By the definition of $H^*(z,k)$ and Assumption~\ref{tiaojianb}, for each
$j=1,\ldots,m_0$, we have
\[
\begin{aligned}
\sum_{k\in\mathcal M}
\int_{\{z:y=0\}}H^*(z,k)\,\nu^{(j)}(dz,k)&=\sum_{k\in\mathcal M}
\int_{\{z:y=0\}}
\left[\mathcal L\ln(1+N)(z,k)
-pg_y(s,0,k)\right]\nu^{(j)}(dz,k)\\
&=-p\sum_{k\in\mathcal M}
\int_{\{z:y=0\}}
g_y(s,0,k)\,\nu^{(j)}(dz,k)\\
&\leq-p\lambda_*=-8b.
\end{aligned}
\]

Since $H^*(z,k)$ is bounded from above and is integrable
with respect to each $\nu^{(j)}$, by the dominated
convergence theorem, there exists a sufficiently
large $M_0>0$ such that the bounded continuous function
\[
\widehat H^*(z,k)=\max\{H^*(z,k),-M_0\}
\]
satisfies
\begin{equation}
\sum_{k\in\mathcal M}
\int_{\{z:y=0\}}
\widehat H^*(z,k)\nu^{(j)}(dz,k)
\leq-4b,
\qquad j=1,\ldots,m_0.
\end{equation}
By the ergodic decomposition, for any $\nu\in\mathcal P_{\mathrm{inv}}(E_y^0\times\mathcal{M})$, we have
\[
\sum_{k\in\mathcal M}
\int_{\{z:y=0\}}
\widehat H^*(z,k)\nu(dz,k)
\leq-4b.
\]

We claim that there exists a sufficiently large
$T^*\geq1$ such that
\begin{equation}
\frac{1}{T}\mathbb E_{z,k}
\int_0^T\widehat H^*(Z(u),r(u))\,du
\leq-3b
\label{eq:boundary-average}
\end{equation}
for any $(z,k)\in E_y^0 \times \mathcal{M}$ with $N(z)\leq H_1$
and $T\geq T^*$.
Suppose that this is not true. Then there exist
sequences $(z_n,k_n)\in E_y^0$ and $T_n\to\infty$
with $N(z_n)\leq H_1$ such that
\begin{equation}
\frac{1}{T_n}\mathbb E_{z_n,k_n}
\int_0^{T_n}\widehat H^*(Z(u),r(u))\,du
>-3b.
\label{eq:contradiction-average}
\end{equation}
By (2.2), the family $\{\Pi_{z_n,k_n}^{T_n}\}$
is tight. Passing to a subsequence if necessary,
we may assume that $\Pi_{z_n,k_n}^{T_n}$
converges weakly to $\nu$.
By the Feller property and the closedness and positive
invariance of $E_y^0\times\mathcal{M}$,
we have $\nu\in\mathcal{P}_{\mathrm{inv}}
(E_y^0\times\mathcal{M})$.
Since $\widehat H^*$ is bounded and continuous, we obtain
\[
\begin{aligned}
&\lim_{n\to\infty}
\frac{1}{T_n}\mathbb E_{z_n,k_n}
\int_0^{T_n}\widehat H(Z(u),r(u))\,du=\sum_{k\in\mathcal M}
\int_{\{z:y=0\}}
\widehat H(z,k)\nu(dz,k)\leq-4b,
\end{aligned}
\]
which contradicts \eqref{eq:contradiction-average}.
Thus, \eqref{eq:boundary-average} holds.

By the Feller property and the boundedness of
$\widehat H^*$, the function
$(z,k,T)\mapsto
\frac{1}{T}\mathbb E_{z,k}
\int_0^T\widehat H^*(Z(u),r(u))\,du$
is continuous for $T>0$.
Consequently, by compactness, there exists a
sufficiently small $\delta_2\in(0,1)$ such that
\begin{equation}
\frac{1}{T}\mathbb E_{z,k}
\int_0^T\widehat H^*(Z(u),r(u))\,du
\leq-2b
\label{eq:neighborhood-average}
\end{equation}
for any initial state $(z,k)$ satisfying
$N(z)\leq H_1$, $0<y\leq\delta_2$, and
$T\in[T^*,n^*T^*]$.

By the calculations in Lemma \ref{lem5}, we have
\[
\begin{aligned}
&\ln\frac{1+N(Z(T))}{1+N(z)}
-p\ln\frac{y(T)}{y}=\int_0^T H^*(Z(u),r(u))\,du+M(T),
\end{aligned}
\]
where $M(T)$ is a continuous martingale satisfying
$\langle M\rangle_T\leq 2T\max_{k\in\mathcal{M}}a_k$.
Hence, $M(T)$ is a square-integrable martingale
with zero expectation.
Hence, $M(T)$ is a square-integrable martingale
with zero expectation.

Let
$\Xi(T)=
\int_0^T\widehat H^*(Z(u),r(u))\,du+M(T)$.
Since $H^*\leq\widehat H^*$, we have
\[
\ln\frac{1+N(Z(T))}{1+N(z)}
-p\ln\frac{y(T)}{y}
\leq\Xi(T).
\]

It follows from (\ref{eq:neighborhood-average}) and $\mathbb E_{z,k}M(T)=0$
that
\[
\mathbb E_{z,k}\Xi(T)\leq-2bT.
\]

Moreover, by the boundedness of $\widehat H^*$ and
the exponential martingale inequality, for any $a>0$,
\[
\mathbb{E}_{z,k}e^{a|\Xi(T)|}
\leq 2\exp\left\{
aT\|\widehat{H}^*\|_\infty
+a^2T\max_{k\in\mathcal{M}}a_k
\right\}.
\]

Consider the log-Laplace transform
$\varphi(\theta)
=\ln\mathbb E_{z,k}e^{\theta\Xi(T)}$.
By the above exponential moment estimate and
\cite[Lemma 3.5]{Hening2018}, we have
\[
\varphi(0)=0,\qquad
\varphi'(0)
=\mathbb E_{z,k}\Xi(T)\leq-2bT,
\]
and
\[
0\leq\varphi''(\theta)\leq C,
\qquad \theta\in[0,\theta_0/2],
\]
where $C>0$ is independent of the initial state
$(z,k)$ satisfying $N(z)\leq H_1$ and
$0<y\leq\delta_2$, and of
$T\in[T^*,n^*T^*]$.

By Taylor's formula , and satisfies $0<\theta\leq
\min\left\{
\frac{\theta_0}{2},
\frac{2bT^*}{C}\right\}$, we obtain
\[
\begin{aligned}
\ln\mathbb E_{z,k}e^{\theta\Xi(T)}
&\leq-2b\theta T+\frac{C}{2}\theta^2\leq-b\theta T,
\end{aligned}
\]
Therefore,
$\mathbb E_{z,k}e^{\theta\Xi(T)}
\leq e^{-b\theta T}$.
Consequently,
\[
\begin{aligned}
\mathbb E_{z,k}
\frac{V_\theta(Z(T))}{V_\theta(z)}
&=\mathbb E_{z,k}
\left[
\left(
\frac{1+N(Z(T))}{1+N(z)}
\right)^\theta
\left(
\frac{y(T)}{y}
\right)^{-p\theta}
\right]\leq\mathbb E_{z,k}e^{\theta\Xi(T)}\leq e^{-b\theta T}.
\end{aligned}
\]
Hence,
\[
\mathbb E_{z,k}V_\theta(Z(T))
\leq e^{-b\theta T}V_\theta(z),
\]
for all initial states $(z,k)$ of the corresponding
system with $N(z)\leq H_1$, $0<y\leq\delta_2$,
and $T\in[T^*,n^*T^*]$.
The proof is complete.
\end{proof}

\begin{proof}[\bfseries Proof of Theorem 2.3]
We first establish the desired result under Assumption \ref{tiaojianb}
for either of the two systems specified above.
Let $T_f=n^*T^*$ and $\tau_{H_1} = \inf\{t \ge 0 : N(Z(t)) \le H_1\}$ . Define
\[
\begin{aligned}
\mathcal A_1=\{\tau_{H_1}\leq(n^*-1)T^*\},
\mathcal A_2=\{(n^*-1)T^*<\tau_{H_1}\leq T_f\},
\mathcal A_3=\{\tau_{H_1}>T_f\}.
\end{aligned}
\]
By the strong Markov property and Lemmas \ref{lem5} and \ref{lem7},
we have the following estimates.

First, on $\mathcal A_1$, we have
$N(Z(\tau_{H_1}))\leq H_1$ and
$T_f-\tau_{H_1}\in[T^*,T_f]$.
Hence,
\begin{equation}
\begin{aligned}
\mathbb E_{z,k}
\left[\mathbf 1_{\mathcal A_1}V_\theta(Z(T_f))\right]&\leq
\mathbb E_{z,k}\left[
\mathbf 1_{\mathcal A_1}
e^{-b\theta(T_f-\tau_{H_1})}
V_\theta(Z(\tau_{H_1}))
\right]
+K_H\mathbb P_{z,k}(\mathcal A_1)\\
&\leq e^{-b\theta T^*}
\mathbb E_{z,k}\left[
\mathbf 1_{\mathcal A_1}
e^{\theta\widehat\lambda_1(\tau_{H_1}\wedge T_f)}
V_\theta(Z(\tau_{H_1}\wedge T_f))
\right]+K_H\mathbb P_{z,k}(\mathcal A_1),
\end{aligned}
\label{eq:early}
\end{equation}
where
$K_H=e^{\theta\widehat c_1T_f}
(1+H_1)^\theta\delta_2^{-p\theta}$
is an upper bound obtained from Lemma \ref{lem5}
when $y(\tau_{H_1})>\delta_2$.

Second, on $\mathcal A_2$, we have
$0\leq T_f-\tau_{H_1}<T^*$.
By Lemma \ref{lem5} and the strong Markov property,
\begin{equation}
\begin{aligned}
\mathbb E_{z,k}
\left[\mathbf 1_{\mathcal A_2}V_\theta(Z(T_f))\right]&\leq
\mathbb E_{z,k}\left[
\mathbf 1_{\mathcal A_2}
e^{\theta\widehat c_1(T_f-\tau_{H_1})}
V_\theta(Z(\tau_{H_1}))
\right]\\
&\leq e^{\theta\widehat c_1T^*}
\mathbb E_{z,k}\left[
\mathbf 1_{\mathcal A_2}
V_\theta(Z(\tau_{H_1}))
\right]\\
&\leq
e^{\theta[\widehat c_1-(n^*-1)
\widehat\lambda_1]T^*}
\mathbb E_{z,k}\left[
\mathbf 1_{\mathcal A_2}
e^{\theta\widehat\lambda_1(\tau_{H_1}\wedge T_f)}
V_\theta(Z(\tau_{H_1}\wedge T_f))
\right].
\end{aligned}
\label{eq:late}
\end{equation}

Third, on $\mathcal A_3$, we have
$\tau_{H_1}\wedge T_f=T_f$. Consequently,
\begin{equation}
\begin{aligned}
&\mathbb E_{z,k}
\left[\mathbf 1_{\mathcal A_3}V_\theta(Z(T_f))\right]=e^{-\theta\widehat\lambda_1T_f}
\mathbb E_{z,k}\left[
\mathbf 1_{\mathcal A_3}
e^{\theta\widehat\lambda_1(\tau_{H_1}\wedge T_f)}
V_\theta(Z(\tau_{H_1}\wedge T_f))
\right].
\end{aligned}
\label{eq:no-entrance}
\end{equation}

On the other hand,
by the stopped-process estimate in Lemma \ref{lem5}, we have
\begin{equation}
\begin{aligned}
&\mathbb E_{z,k}\bigg[
\left(\mathbf 1_{\mathcal A_1}
+\mathbf 1_{\mathcal A_2}
+\mathbf 1_{\mathcal A_3}\right)
e^{\theta\widehat\lambda_1(\tau_{H_1}\wedge T_f)}
V_\theta(Z(\tau_{H_1}\wedge T_f))
\bigg]
=\mathbb E_{z,k}\left[
e^{\theta\widehat\lambda_1(\tau_{H_1}\wedge T_f)}
V_\theta(Z(\tau_{H_1}\wedge T_f))
\right]
\leq V_\theta(z).
\end{aligned}
\label{eq:stopped-expectation}
\end{equation}

Putting
\[
\varrho_H=\max\left\{
e^{-b\theta T^*},
e^{\theta[\widehat c_1-(n^*-1)\widehat\lambda_1]T^*},
e^{-\theta\widehat\lambda_1T_f}
\right\}<1,
\]
where the last inequality follows from the choice
of $n^*$, and noting that
$\Omega=\mathcal A_1\cup\mathcal A_2\cup\mathcal A_3$
with $\mathcal A_1$, $\mathcal A_2$ and $\mathcal A_3$
being mutually disjoint, we obtain from
\eqref{eq:early}, \eqref{eq:late},
\eqref{eq:no-entrance} and
\eqref{eq:stopped-expectation} that
\begin{equation}
\begin{aligned}
\mathbb E_{z,k}V_\theta(Z(T_f))&=\mathbb E_{z,k}
\left[\mathbf 1_{\mathcal A_1}
V_\theta(Z(T_f))\right]+\mathbb E_{z,k}
\left[\mathbf 1_{\mathcal A_2}
V_\theta(Z(T_f))\right]+\mathbb E_{z,k}
\left[\mathbf 1_{\mathcal A_3}
V_\theta(Z(T_f))\right]\\
&\leq\varrho_H\mathbb E_{z,k}\left[
\mathbf 1_{\mathcal A_1}
e^{\theta\widehat\lambda_1(\tau_{H_1}\wedge T_f)}
V_\theta(Z(\tau_{H_1}\wedge T_f))
\right]+\varrho_H\mathbb E_{z,k}\left[
\mathbf 1_{\mathcal A_2}
e^{\theta\widehat\lambda_1(\tau_{H_1}\wedge T_f)}
V_\theta(Z(\tau_{H_1}\wedge T_f))
\right]\\
&+\varrho_H\mathbb E_{z,k}\left[
\mathbf 1_{\mathcal A_3}
e^{\theta\widehat\lambda_1(\tau_{H_1}\wedge T_f)}
V_\theta(Z(\tau_{H_1}\wedge T_f))
\right]+K_H\mathbb P_{z,k}(\mathcal A_1)\\
&\leq\varrho_HV_\theta(z)+K_H.
\end{aligned}
\label{eq:Harris-drift}
\end{equation}

Since $0<p<1$, we have
\[
V_\theta(z)\geq(1+N(z))^{(1-p)\theta},
\qquad
V_\theta(z)\geq y^{-p\theta},
\]
Hence, every level set of $V_\theta$ is contained
in the corresponding small set defined in Lemma \ref{lem6}.
The Lyapunov-type inequality (\ref{eq:Harris-drift}), together with
Lemma \ref{lem6} and Harris' ergodic theorem
(see \cite[Theorem 1.2]{Hairer2011}),
implies the existence and uniqueness of an invariant
probability measure on the corresponding state space
with $y>0$, as well as exponential convergence
in total variation.
It remains to verify Assumption (\ref{tiaojianb}) in the following two
cases.
 
 We first show that in Case 1, where $\lambda_1>0$
and $\lambda_\phi<0$, we have
$\mathcal{P}_{\mathrm{inv}}(E_0\times\mathcal{M})
=\{\widehat{\nu}_0\}$.
Fix $H_2\geq1$ and let the disease-free system start
from $(H_2,H_2,H_2,k)$. For the second-strain boundary
system with $0\leq s,v_1,v_2\leq H_2$ and $i_2>0$,
by the comparison result in Lemma~\ref{lem:comparison},
under the common driving noises, we have
\[
S_\phi(t)\leq\overline S(t),\qquad
V_{1,\phi}(t)\leq\overline V_1(t),\qquad
V_{2,\phi}(t)\leq\overline V_2(t),
\quad t\geq0,\quad\text{a.s.}
\]

Since $\lambda_\phi<0$, by (H2) and the monotonicity
of $h(s,0,k)$ with respect to $s$, there exists a
sufficiently small $\delta_{\rm b}>0$ such that
\[
\begin{aligned}
g_2(S_\phi(t),I_2(t),r(t))
&\leq g_2(S_\phi(t),0,r(t))-\frac{\lambda_\phi}{2}\leq g_2(\overline S(t),0,r(t))
-\frac{\lambda_\phi}{2},
\end{aligned}
\]
whenever $I_2(t)\leq\delta_{\rm b}$.

Define the stopping time
$\eta_{\rm b}
=\inf\{t\geq0:I_2(t)\geq\delta_{\rm b}\}$.
Applying It\^o's formula to $\ln I_2(t)$, for
$0<i_2<\delta_{\rm b}$ and $0\leq t\leq\eta_{\rm b}$,
we obtain
\begin{equation}
\begin{aligned}
\ln I_2(t)
&=\ln I_2(0)
+\int_0^t g_2(S_\phi(u),I_2(u),r(u))\,du
+\int_0^t\sigma_5(r(u))\,dW_5(u)\\
&\leq\ln I_2(0)
+\int_0^t\left[
g_2(\overline S(u),0,r(u))
-\frac{\lambda_\phi}{2}
\right]du
+\int_0^t\sigma_5(r(u))\,dW_5(u)\\
&=:\ln I_2(0)+\mathcal R(t).
\end{aligned}
\label{eq:boundary-log-estimate}
\end{equation}
Here, $\mathcal R(t)$ is defined by the above integrals
for all $t\geq0$.

By the ergodic theorem for the disease-free system
and the strong law of large numbers for continuous
martingales, we have
\[
\begin{aligned}
\lim_{t\to\infty}\frac{\mathcal R(t)}{t}
&=\sum_{k\in\mathcal M}
\int_{\{z:i_1=i_2=0\}}
g_2(s,0,k)\widehat\nu_0(dz,k)
-\frac{\lambda_\phi}{2}=\frac{\lambda_\phi}{2}<0,
\qquad\text{a.s.}
\end{aligned}
\]

Consequently, by the continuity of $\mathcal R(t)$,
we have $\sup_{t\geq0}\mathcal R(t)<\infty$ a.s.
For any $\varepsilon_{\rm b}\in(0,1)$, since the
comparison disease-free system starts from
$(H_2,H_2,H_2,k)$ and $\mathcal M$ is finite,
there exists a sufficiently large $M_2>0$ such that
$\mathbb P_{z,k}
\left\{\sup_{t\geq0}\mathcal R(t)\leq M_2\right\}
\geq1-\varepsilon_{\rm b},$
uniformly for all initial states with $i_1=0$,
$0\leq s,v_1,v_2\leq H_2$, $i_2>0$ and
$k\in\mathcal M$.

Define
\[
\Omega_{\rm b}:=
\left\{\sup_{t\geq0}\mathcal R(t)\leq M_2\right\}
\cap
\left\{
\lim_{t\to\infty}\frac{\mathcal R(t)}{t}
=\frac{\lambda_\phi}{2}
\right\}.
\]
Then $\mathbb P_{z,k}(\Omega_{\rm b})
\geq1-\varepsilon_{\rm b}$.
If, in addition,
$0<i_2\leq\delta_{\rm b}e^{-(M_2+1)}$,
we have $\eta_{\rm b}=\infty$ a.s. on
$\Omega_{\rm b}$. Otherwise, by (\ref{eq:boundary-log-estimate}) and
the continuity of $I_2(t)$,
\[
\begin{aligned}
\ln\delta_{\rm b}
&=\ln I_2(\eta_{\rm b})\leq\ln I_2(0)+\mathcal R(\eta_{\rm b})\leq\ln I_2(0)+M_2\leq\ln\delta_{\rm b}-1,
\end{aligned}
\]
which is a contradiction.

Therefore, (\ref{eq:boundary-log-estimate}) holds a.s. for all $t\geq0$
on $\Omega_{\rm b}$, and hence
\[
\begin{aligned}
\limsup_{t\to\infty}\frac{\ln I_2(t)}{t}
&\leq\lim_{t\to\infty}
\frac{\ln I_2(0)+\mathcal R(t)}{t}=\frac{\lambda_\phi}{2}<0,
\end{aligned}
\]
It follows that
\begin{equation}
\mathbb P_{z,k}
\left\{
\limsup_{t\to\infty}\frac{\ln I_2(t)}{t}
\leq\frac{\lambda_\phi}{2}
\right\}
\geq\mathbb P_{z,k}(\Omega_{\rm b})
\geq1-\varepsilon_{\rm b}.
\label{eq:boundary-extinction}
\end{equation}

Suppose that there exists an invariant probability
measure $\pi_{\rm b}$ concentrated on
$\{(z,k)\in E_0:i_2>0\}$. Let
\[
O_{\rm b}:=
\left\{
(z,k)\in  E_0\times\mathcal{M}:
0<s,v_1,v_2<H_2,\quad
0<i_2<\delta_{\rm b}e^{-(M_2+1)}
\right\}.
\]
By strict positivity, the accessibility of interior
open sets and the invariance of $\pi_{\rm b}$,
we have $\pi_{\rm b}(O_{\rm b})>0$.

It follows from \eqref{eq:boundary-extinction} that
\[
\mathbb P_{\pi_{\rm b}}
\left\{\lim_{t\to\infty}I_2(t)=0\right\}
\geq(1-\varepsilon_{\rm b})
\pi_{\rm b}(O_{\rm b})>0.
\]

However, by stationarity and Fatou's lemma,
for any $a>0$, we have
\[
\begin{aligned}
\mathbb P_{\pi_{\rm b}}
\left\{\lim_{t\to\infty}I_2(t)=0\right\}
&\leq\liminf_{n\to\infty}
\mathbb P_{\pi_{\rm b}}\{I_2(n)<a\}=\pi_{\rm b}\{i_2<a\}.
\end{aligned}
\]

Letting $a\to0$, we obtain
\[
\mathbb P_{\pi_{\rm b}}
\left\{\lim_{t\to\infty}I_2(t)=0\right\}
\leq\pi_{\rm b}\{i_2=0\}=0,
\]
which is a contradiction.

Consequently, by the uniqueness of the invariant
probability measure on the disease-free boundary
and the invariance of the two disjoint subsets
$\{i_1=i_2=0\}$ and $\{i_1=0,\ i_2>0\}$ of $E_0$,
we conclude that
$\mathcal{P}_{\mathrm{inv}}(E_0\times\mathcal{M})
=\{\widehat\nu_0\}$.
Taking $y=i_1$ in the original system, we have
\[
\lambda_*=
\sum_{k\in\mathcal M}
\int_{\{z:i_1=i_2=0\}}
g_y(s,0,k)\widehat\nu_0(dz,k)
=\lambda_1>0,
\]
Hence, Assumption \ref{tiaojianb} holds.

In Case 2, where $\lambda_1>0$, $\lambda_\phi>0$ and
$\lambda_{1\mid\phi}>0$, we first consider the
four-dimensional restricted system with $i_1=0$
and take $y=i_2$. Since $\widehat\nu_0$ is the unique
invariant probability measure on the disease-free
boundary and
\[
\lambda_*=
\sum_{k\in\mathcal M}
\int_{\{z:i_1=i_2=0\}}
g_y(s,0,k)\widehat\nu_0(dz,k)
=\lambda_\phi>0,
\]
Assumption \ref{tiaojianb} holds for the restricted system.
By the preceding result, the restricted system admits a
unique invariant probability measure $\mu_\phi$ on $E_\phi$,
whose embedding into $\mathbb{R}_+^5\times\mathcal{M}$
is $\widehat{\mu}_\phi$.

Since $\{i_1=i_2=0\}$ and $\{i_1=0,\ i_2>0\}$
are two disjoint invariant subsets of $E_0$,
each admitting a unique invariant probability
measure, we have
\[
\mathcal P_{\mathrm{inv}}(E_0\times\mathcal{M})
=
\left\{
a\widehat\nu_0+(1-a)\widehat\mu_\phi:
a\in[0,1]
\right\}.
\]
In particular, the ergodic invariant probability
measures on $E_0$ are precisely $\widehat\nu_0$
and $\widehat\mu_\phi$.

Taking $y=i_1$ in the original system, we have
\[
\sum_{k\in\mathcal{M}}\int_{\{z:i_1=i_2=0\}}g_y(s,0,k)\widehat{\nu}_0(dz,k)=\lambda_1>0 \quad \text{and} \quad \sum_{k\in\mathcal{M}}\int_{\{z:i_1=0,\ i_2>0\}}g_y(s,0,k)\widehat{\mu}_\phi(dz,k)=\lambda_{1\mid\phi}>0.
\]

Consequently,
$\lambda_*=
\min\{\lambda_1,\lambda_{1\mid\phi}\}>0.$
Therefore, Assumption \ref{tiaojianb} holds for the original
system in both cases, and the preceding result
implies the desired conclusion.
\end{proof}

\section{Numerical examples}
\subsection{Classification of long-term dynamics }
\begin{figure}[htbp]
    \centering
    \includegraphics[width=0.5\textwidth]{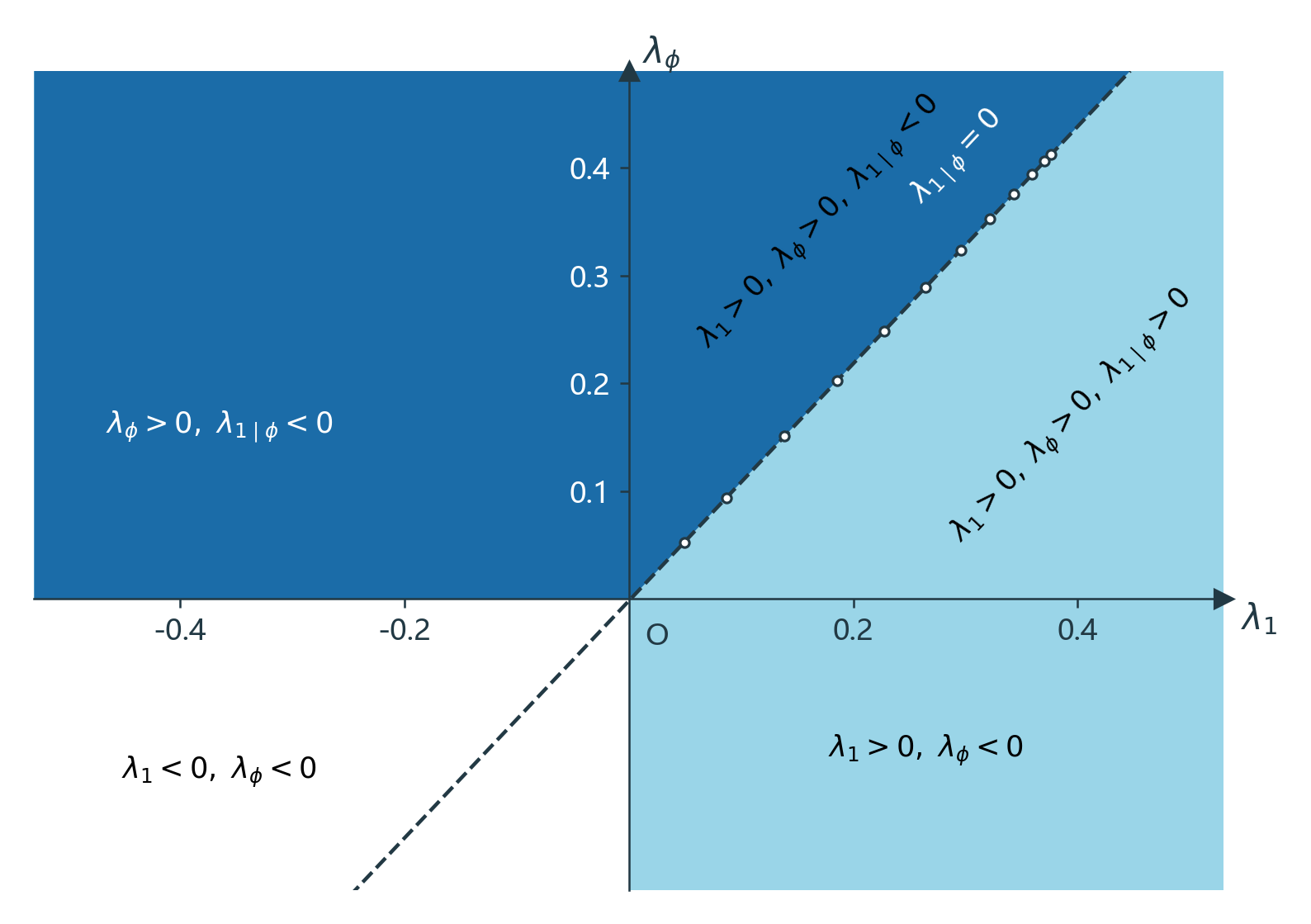} 
    \caption{Long-term outcome regions partitioned by three invasion thresholds}
    \label{figure1}
\end{figure}

In Figure~\ref{figure1}, the horizontal and vertical axes
represent the invasion rates of strains~1 and~2 under the disease-free
stationary distribution, denoted by $\lambda_1$ and $\lambda_\phi$,
respectively. The circles are derived from simulations on the boundary of the second strain, while the dashed slanted line is a linear fit of the zero line of the conditional threshold, used in the region \(\lambda_\phi > 0\) to approximate the boundary between coexistence and the persistence of the second strain alone.

The white region corresponds to $\lambda_1<0$ and
$\lambda_\phi<0$, where both strains go extinct.
The dark blue region represents extinction of strain 1
and persistence of strain 2, corresponding to
$\lambda_1<0<\lambda_\phi$ or
$\lambda_1>0$, $\lambda_\phi>0$, $\lambda_{1\mid\phi}<0$.
The light blue region represents coexistence of the two
strains, corresponding to $\lambda_\phi<0<\lambda_1$ or
$\lambda_1>0$, $\lambda_\phi>0$, $\lambda_{1\mid\phi}>0$. In the
lower-right region, strain~1 persists and provides a sustained input
into the strain~2 compartment through the unidirectional conversion term
$\rho(r(t))I_1(t)$. This input enables strain~2 to persist with a negative
invasion rate at the disease-free boundary.

\subsection{Sample paths and invariant measures in the five cases}
\textbf{Example 6.1.} We examine system (\ref{1.4}) with two switching states \(\mathcal{M} = \{1, 2\}\). We use the Beddington--DeAngelis incidence function  \cite{Beddington1975} \(F(s , i, 1) = (1+0.8s+0.2i)/0.8\) and \(F(s , i, 2) = (1+0.9s+0.21i)/0.9\). The other parameters are \(\Lambda(1) = 0.5\), \(\Lambda(2) = 0.4\), \(\alpha(1) = 0.05\), \(\alpha(2) = 0.02\), \(\mu(1) = 0.014\), \(\mu(2) = 0.01\), \(\sigma(1) = 0.6\), \(\sigma(2) = 0.5\), \(\omega(1) = 0.64\), \(\omega(2) = 0.5\), \(\kappa(1) = 0.019\), \(\kappa(2) = 0.2\), \(\delta(1) = 0.29\), \(\delta(2) = 0.1\), \(\psi_{1}(1) = 0.2\), \(\psi_{1}(2) = 0.25\), \(\psi_{2}(1) = 0.2\), \(\psi_{2}(2) = 0.3\), \(\rho(1) = 0.037\), \(\rho(2) = 0.035\), \(\gamma(1) = 0.3\), \(\gamma(2) = 0.2\),  \(\sigma_{1}(1) = \sigma_{1}(2)=0.1\), \(\sigma_{2}(1) = \sigma_{2}(2)= 0.1\), \(\sigma_{3}(1) = \sigma_{3}(2) = 0.1\), \(\sigma_{4}(1) = \sigma_{4}(2) =0.2\), \(\sigma_{5}(1) = \sigma_{5}(2) =0.5\). $\lambda_{1}\approx 0.464$, $\lambda_{\phi}\approx 0.289$, $\lambda_{1|\phi}\approx 0.195$.

\begin{figure}[H]
    \centering
    \includegraphics[width=14cm, height=6cm, keepaspectratio]{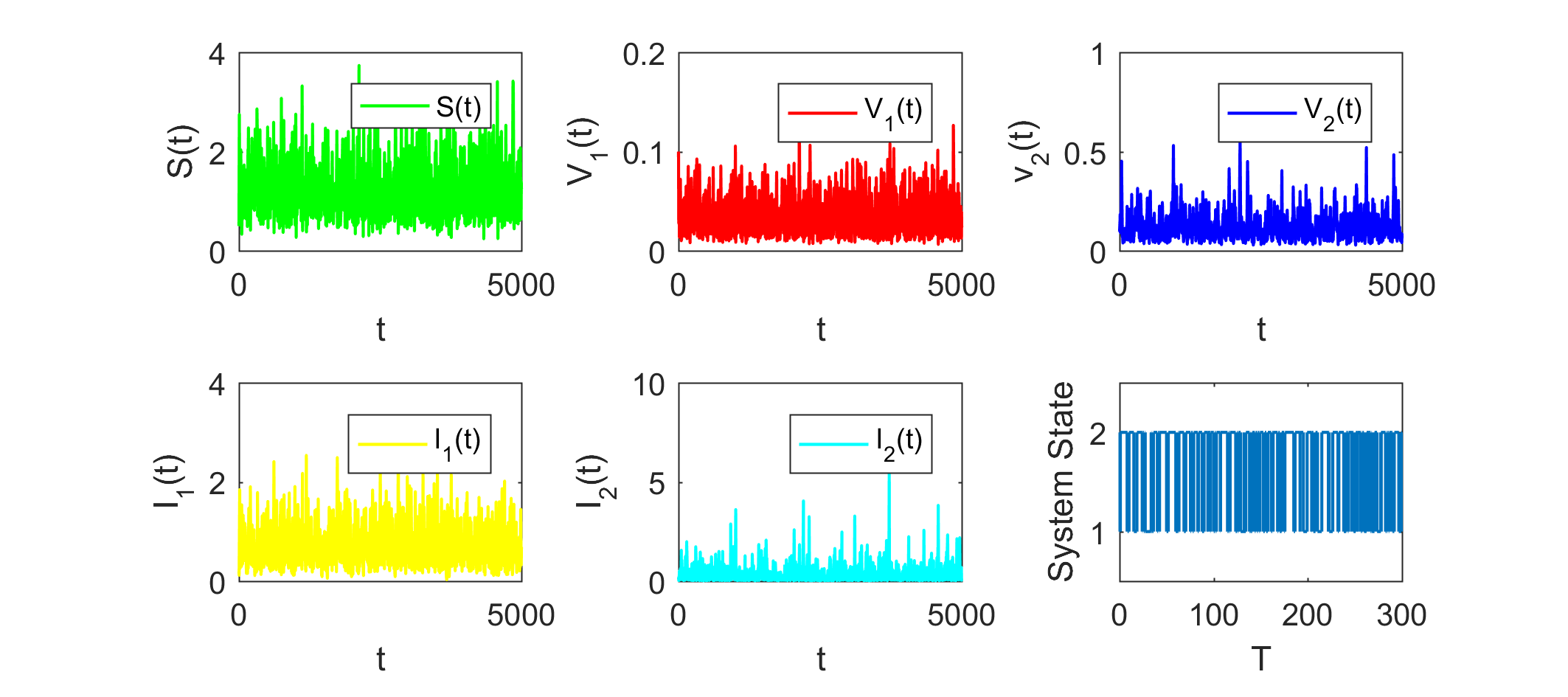} 
    \caption{Sample path of model \eqref{1.4} and dynamic process of state switching in Case 1. }
    \label{figure2}
\end{figure}

\begin{figure}[H]
    \centering
    \begin{subfigure}{0.45\textwidth}
        \centering
        \includegraphics[width=\textwidth]{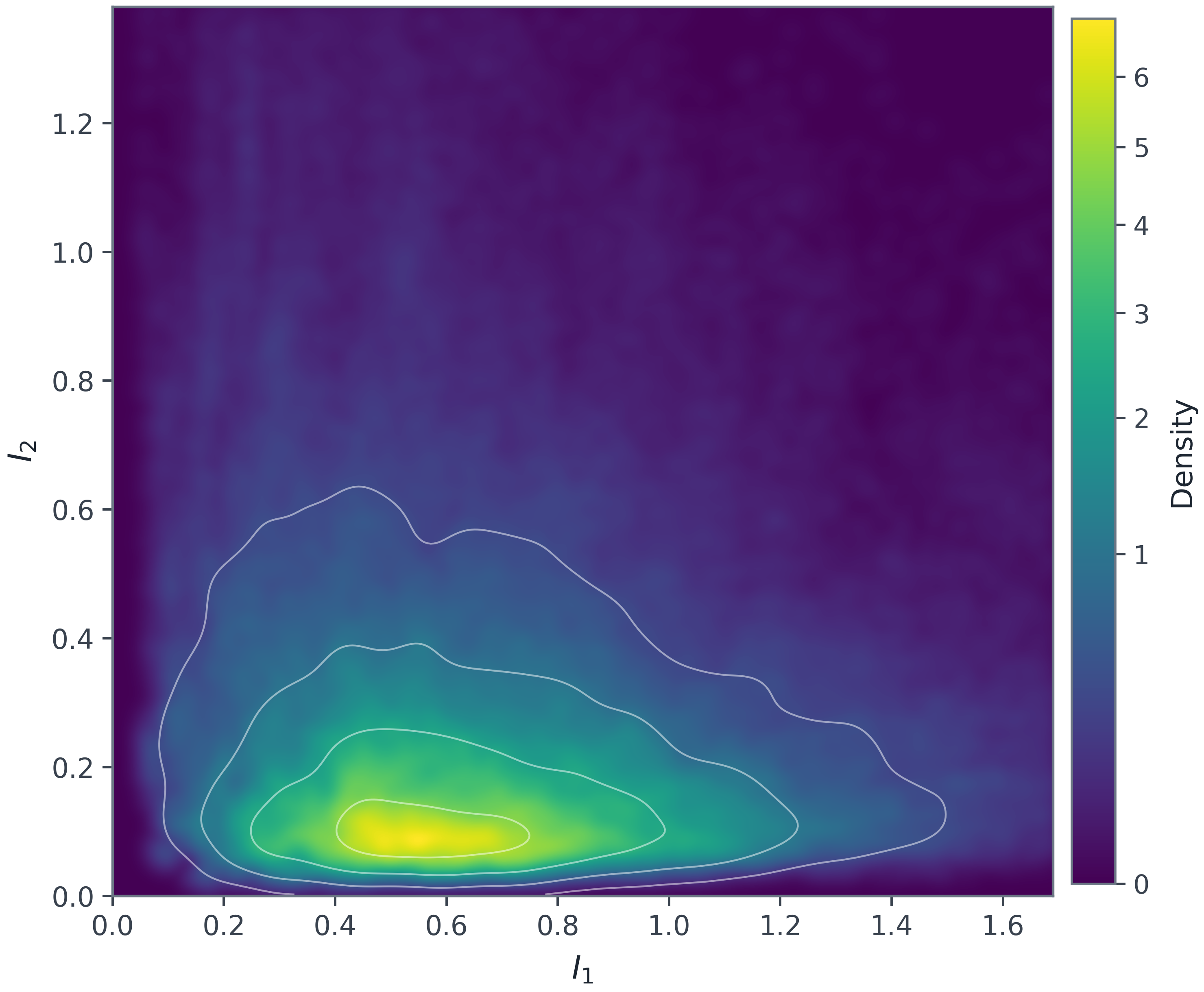}
        \caption{  }
        \label{figure3}
    \end{subfigure}
    \hfill 
    \begin{subfigure}{0.45\textwidth}
        \centering
        \includegraphics[width=\textwidth]{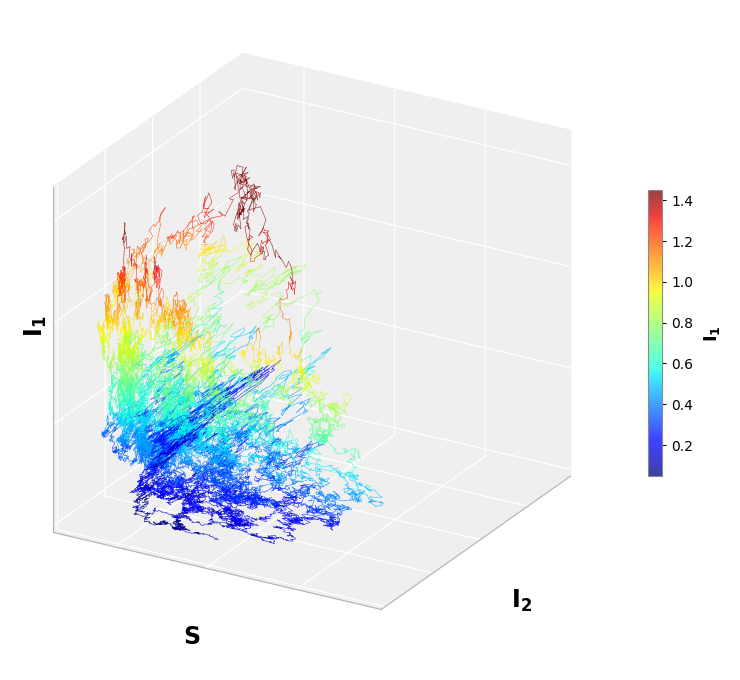}
        \caption{  }
        \label{figure4}
    \end{subfigure}
    
\caption{(a) Joint density contours of \(I_1\) and \(I_2\); (b) Sample trajectory in the \((S, I_1, I_2)\) space.}
    \label{fig:overall_results}
\end{figure}

Figure \ref{figure2} shows the sample paths of the five state variables and the switching
between the two environmental regimes. Figure \ref{figure3} shows that the estimated
joint density of $(I_1,I_2)$ peaks near $(0.5,0.1)$, indicating that the
system frequently visits states in which the infection level of strain~1
exceeds that of strain~2. Figure \ref{figure4} shows the projection of the sample
path onto the $(S,I_1,I_2)$ space. These numerical results are consistent
with the theoretical conclusion that the two strains coexist in Case~1.

\textbf{Example 6.2.} We examine system (\ref{1.4}) with two switching states \(\mathcal{M} = \{1, 2\}\). Suppose \(F(s , i, 1) = (1+0.8s+0.2i)/0.8\) and \(F(s , i, 2) = (1+0.9s+0.21i)/0.9\). The other parameters are \(\Lambda(1) = 0.5\), \(\Lambda(2) = 0.4\), \(\alpha(1) = 0.05\), \(\alpha(2) = 0.02\), \(\mu(1) = 0.014\), \(\mu(2) = 0.01\), \(\sigma(1) = 0.6\), \(\sigma(2) = 0.5\), \(\omega(1) = 0.64\), \(\omega(2) = 0.5\), \(\kappa(1) = 0.019\), \(\kappa(2) = 0.2\), \(\delta(1) = 0.29\), \(\delta(2) = 0.1\), \(\psi_{1}(1) = 0.37\), \(\psi_{1}(2) = 0.4\), \(\psi_{2}(1) = 0.5\), \(\psi_{2}(2) = 0.6\), \(\rho(1) = 0.037\), \(\rho(2) = 0.035\), \(\gamma(1) = 0.4\), \(\gamma(2) = 0.5\),  \(\sigma_{1}(1) = \sigma_{1}(2)=0.1\), \(\sigma_{2}(1) = \sigma_{2}(2)= 0.1\), \(\sigma_{3}(1) = \sigma_{3}(2) = 0.1\), \(\sigma_{4}(1) = \sigma_{4}(2) =0.2\), \(\sigma_{5}(1) = \sigma_{5}(2) =0.7\).
$\lambda_{1}\approx 0.307$, $\lambda_{\phi}\approx -0.367$.

\begin{figure}[H]
    \centering
    \includegraphics[width=14cm, height=6cm, keepaspectratio]{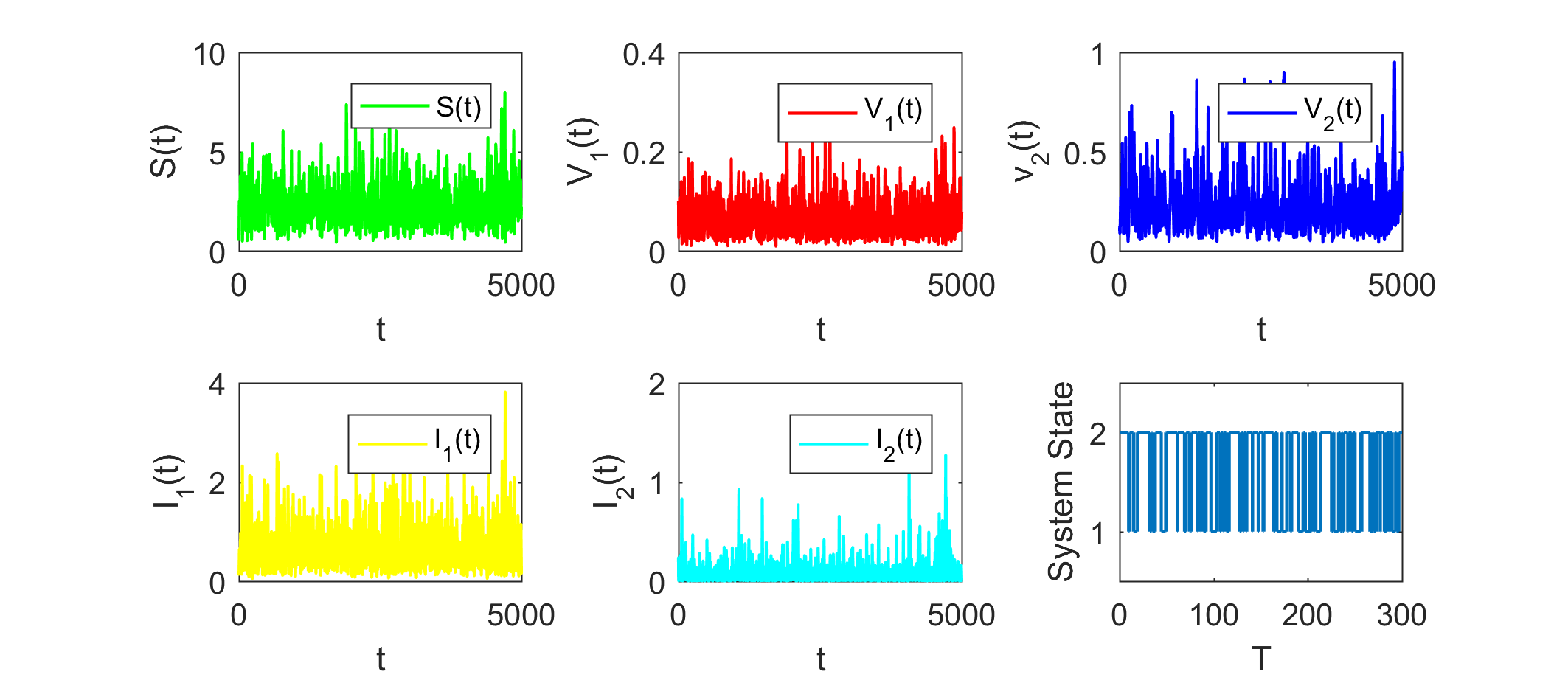} 
    \caption{Sample path of model \eqref{1.4} and dynamic process of state switching in Case 2. }
    \label{figure5}
\end{figure}

\begin{figure}[H]
    \centering
    \begin{subfigure}{0.45\textwidth}
        \centering
        \includegraphics[width=\textwidth]{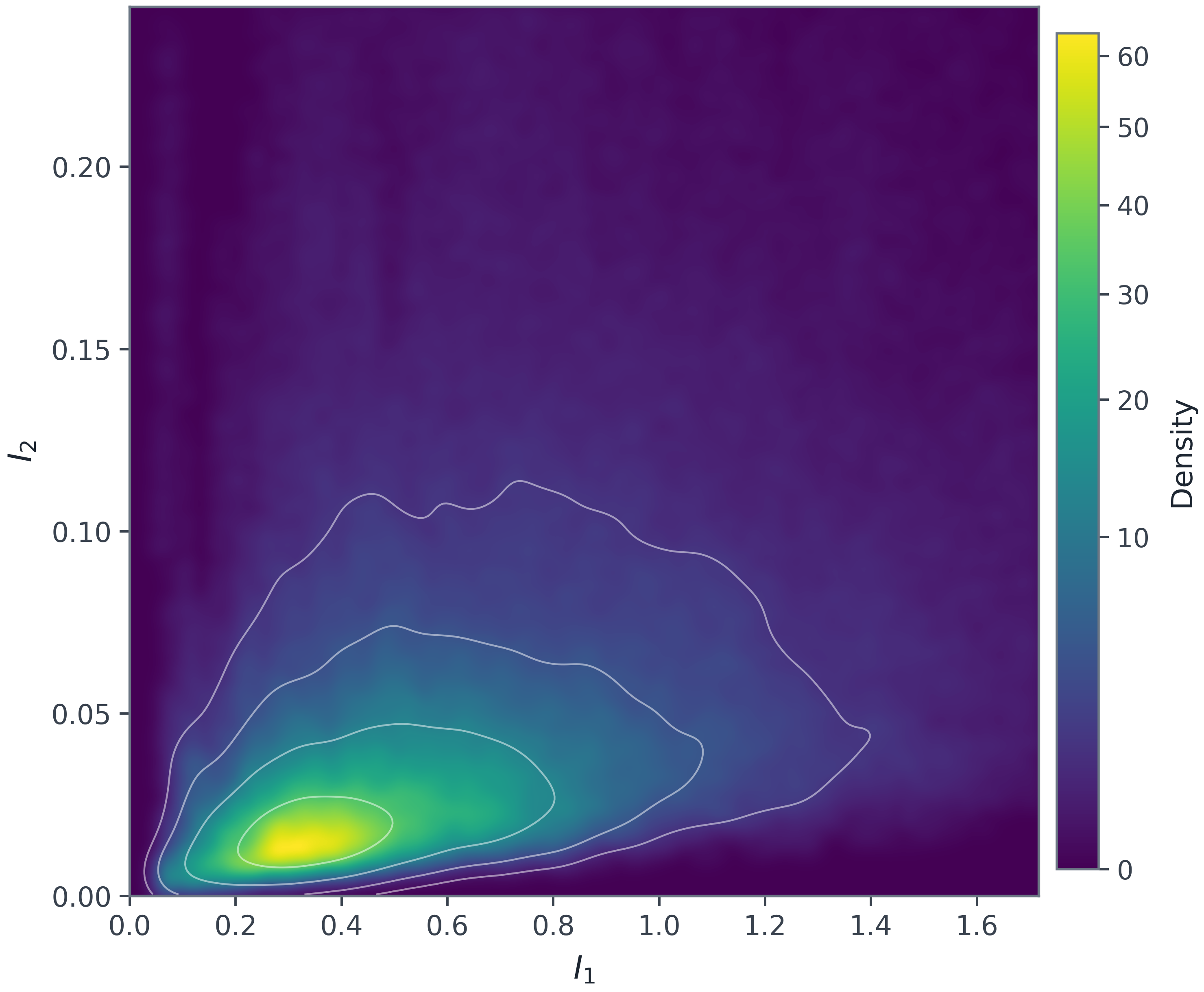}
        \caption{  }
        \label{figure6}
    \end{subfigure}
    \hfill 
    \begin{subfigure}{0.45\textwidth}
        \centering
        \includegraphics[width=\textwidth]{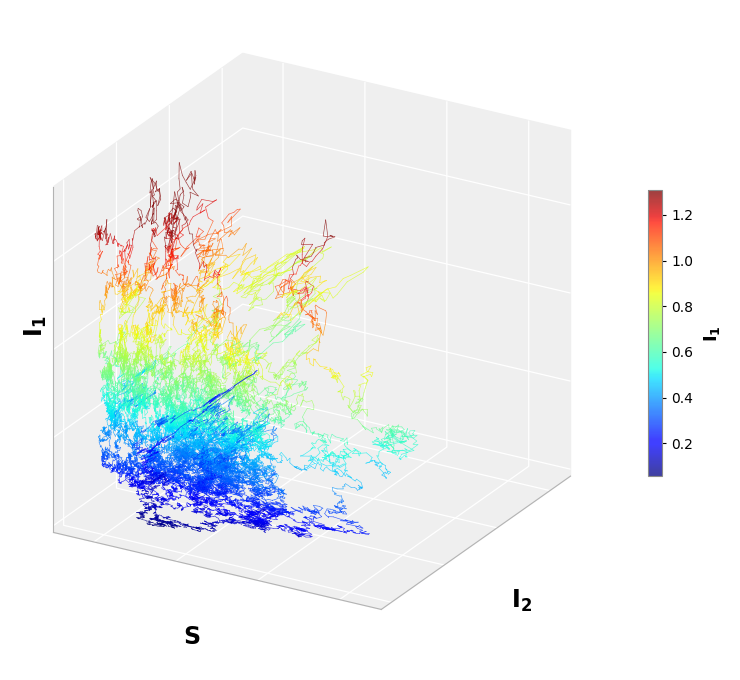}
        \caption{  }
        \label{figure7}
    \end{subfigure}
    
\caption{(a) Joint density contours of \(I_1\) and \(I_2\); (b) Sample trajectory in the \((S, I_1, I_2)\) space.}
\end{figure}

Figure \ref{figure5} shows the sample paths of the five state variables and the switching
between the two environmental regimes. Figure \ref{figure6} shows that the estimated
joint density of $(I_1,I_2)$ peaks near $(0.3,0.02)$, indicating that the
system frequently visits states in which the infection level of strain~1
exceeds that of strain~2. Figure \ref{figure7} shows the projection of the sample
path onto the $(S,I_1,I_2)$ space. These numerical results are consistent
with the theoretical conclusion that the two strains coexist in Case~2.

\textbf{Example 6.3.} We examine system (\ref{1.4}) with two switching states \(\mathcal{M} = \{1, 2\}\). Suppose \(F(s , i, 1) = (1+0.8s+0.2i)/0.8\) and \(F(s , i, 2) = (1+0.9s+0.21i)/0.9\). The other parameters are \(\Lambda(1) = 0.5\), \(\Lambda(2) = 0.4\), \(\alpha(1) = 0.05\), \(\alpha(2) = 0.02\), \(\mu(1) = 0.014\), \(\mu(2) = 0.01\), \(\sigma(1) = 0.6\), \(\sigma(2) = 0.5\), \(\omega(1) = 0.64\), \(\omega(2) = 0.5\), \(\kappa(1) = 0.019\), \(\kappa(2) = 0.2\), \(\delta(1) = 0.29\), \(\delta(2) = 0.2\), \(\psi_{1}(1) = 0.37\), \(\psi_{1}(2) = 0.4\), \(\psi_{2}(1) = 0.2\), \(\psi_{2}(2) = 0.15\), \(\rho(1) = 0.037\), \(\rho(2) = 0.035\), \(\gamma(1) = 0.3\), \(\gamma(2) = 0.2\),  \(\sigma_{1}(1) = \sigma_{1}(2)=0.1\), \(\sigma_{2}(1) = \sigma_{2}(2)= 0.1\), \(\sigma_{3}(1) = \sigma_{3}(2) = 0.1\), \(\sigma_{4}(1) = \sigma_{4}(2) =0.2\), \(\sigma_{5}(1) = \sigma_{5}(2) =0.3\). $\lambda_{1}\approx 0.239$, $\lambda_{\phi}\approx 0.471$, $\lambda_{1|\phi}\approx -0.196$.

\begin{figure}[H]
    \centering
    \includegraphics[width=14cm, height=6cm, keepaspectratio]{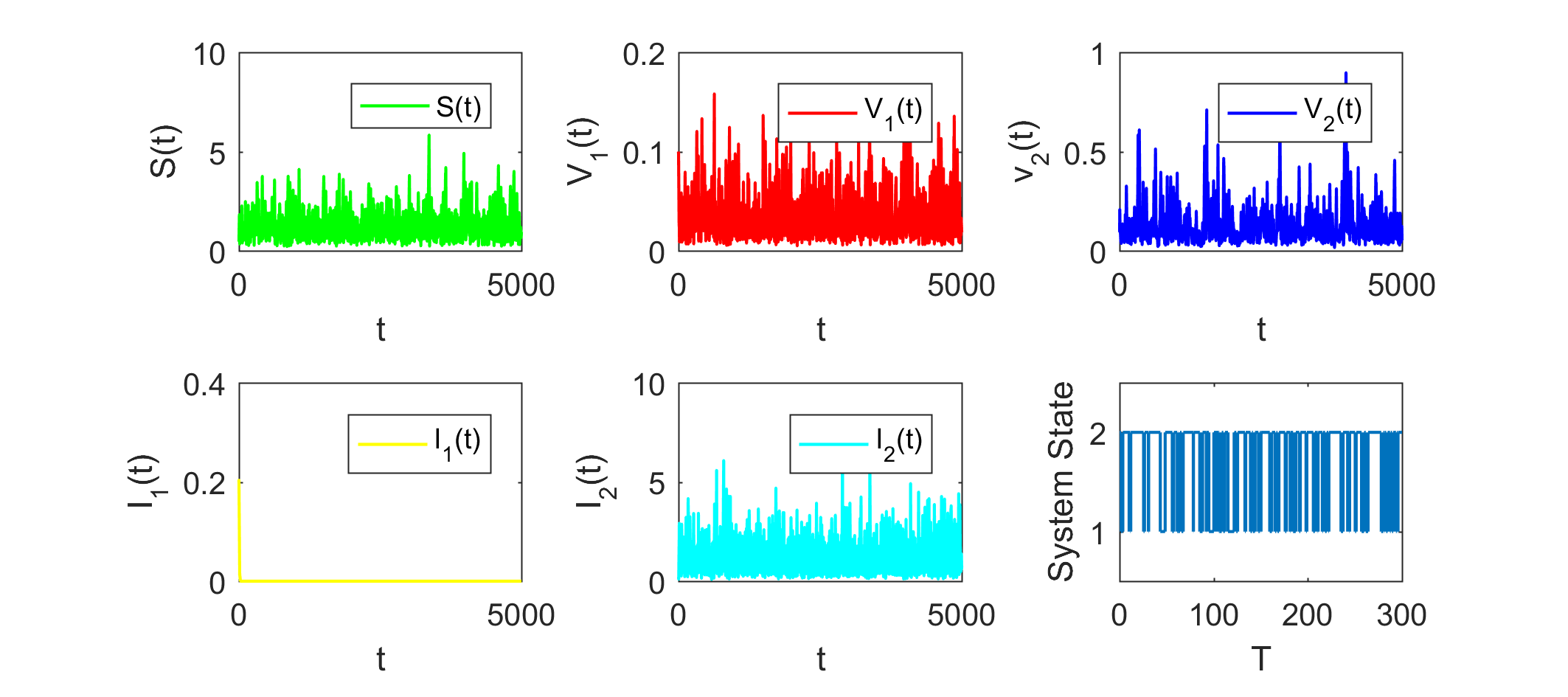} 
    \caption{Sample path of model \eqref{1.4} and dynamic process of state switching in Case 3. }
    \label{figure8}
\end{figure}

\begin{figure}[H]
    \centering
    \begin{subfigure}{0.45\textwidth}
        \centering
        \includegraphics[width=\textwidth]{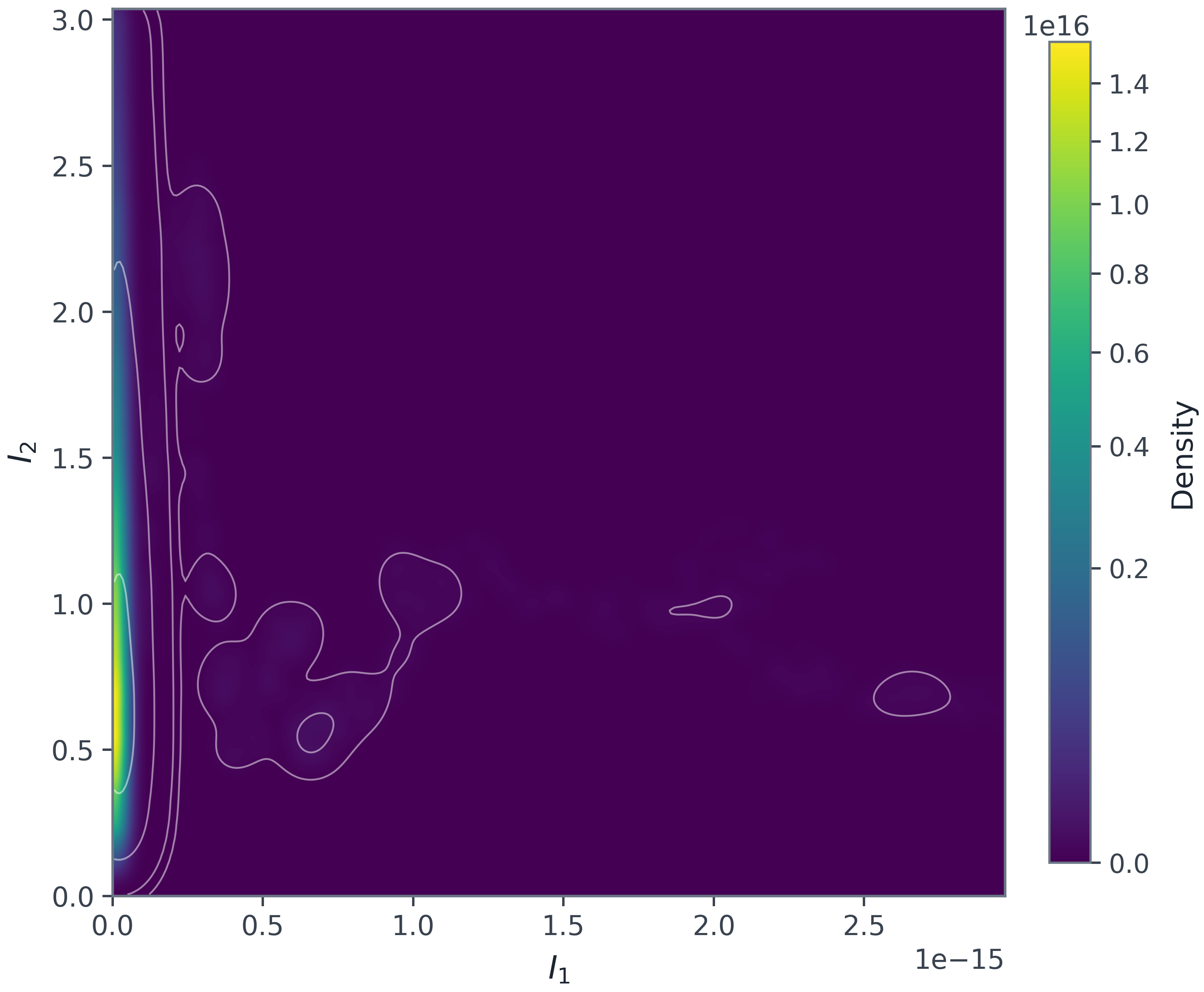}
        \caption{  }
        \label{figure9}
    \end{subfigure}
    \hfill 
    \begin{subfigure}{0.45\textwidth}
        \centering
        \includegraphics[width=\textwidth]{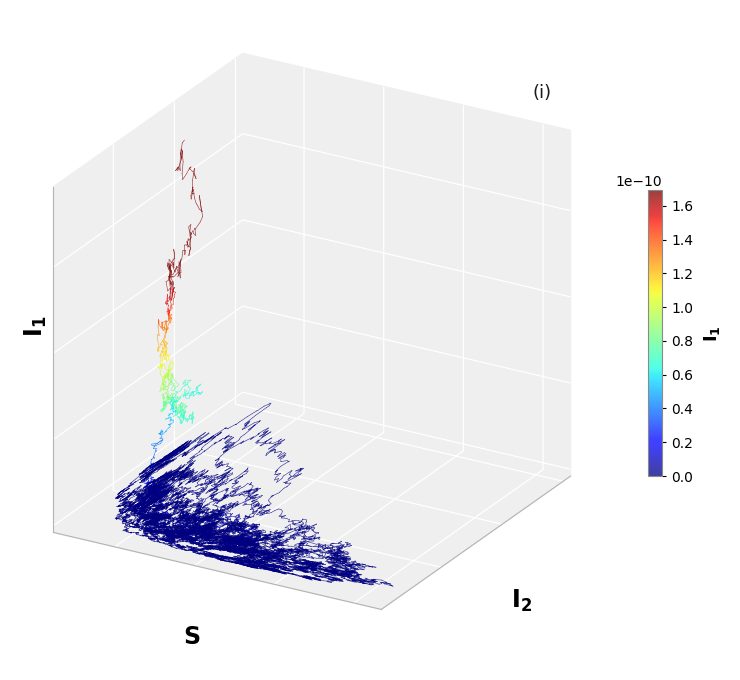}
        \caption{  }
        \label{figure10}
    \end{subfigure}
    
\caption{(a) Joint density contours of \(I_1\) and \(I_2\); (b) Sample trajectory in the \((S, I_1, I_2)\) space.}
\end{figure}

Figure \ref{figure8} shows the sample paths of the five state variables and the switching
between the two environmental regimes. Figure \ref{figure9} shows that the estimated
joint density of $(I_1,I_2)$ is concentrated near $I_1=0$, while $I_2$ fluctuates
over positive values. Figure \ref{figure10} shows that the sample trajectory
approaches the $(S,I_2)$-plane in the $(S,I_1,I_2)$ space. These numerical results
are consistent with the theoretical conclusion that strain~1 goes extinct
while strain~2 persists in Case~3.

\textbf{Example 6.4.} We examine system (\ref{1.4}) with two switching states \(\mathcal{M} = \{1, 2\}\). Suppose \(F(s , i, 1) = (1+0.8s+0.2i)/0.8\) and \(F(s , i, 2) = (1+0.9s+0.21i)/0.9\). The other parameters are \(\Lambda(1) = 0.5\), \(\Lambda(2) = 0.4\), \(\alpha(1) = 0.05\), \(\alpha(2) = 0.02\), \(\mu(1) = 0.014\), \(\mu(2) = 0.01\), \(\sigma(1) = 0.6\), \(\sigma(2) = 0.5\), \(\omega(1) = 0.64\), \(\omega(2) = 0.5\), \(\kappa(1) = 0.019\), \(\kappa(2) = 0.2\), \(\delta(1) = 0.6\), \(\delta(2) = 0.7\), \(\psi_{1}(1) = 0.37\), \(\psi_{1}(2) = 0.4\), \(\psi_{2}(1) = 0.3\), \(\psi_{2}(2) = 0.2\), \(\rho(1) = 0.037\), \(\rho(2) = 0.035\), \(\gamma(1) = 0.4\), \(\gamma(2) = 0.5\),  \(\sigma_{1}(1) = \sigma_{1}(2)=0.1\), \(\sigma_{2}(1) = \sigma_{2}(2)= 0.1\), \(\sigma_{3}(1) = \sigma_{3}(2) = 0.1\), \(\sigma_{4}(1) = \sigma_{4}(2) =0.5\), \(\sigma_{5}(1) = \sigma_{5}(2) =0.2\). $\lambda_{1}\approx -0.305$, $\lambda_{\phi}\approx 0.194$.

\begin{figure}[H]
    \centering
    \includegraphics[width=14cm, height=6cm, keepaspectratio]{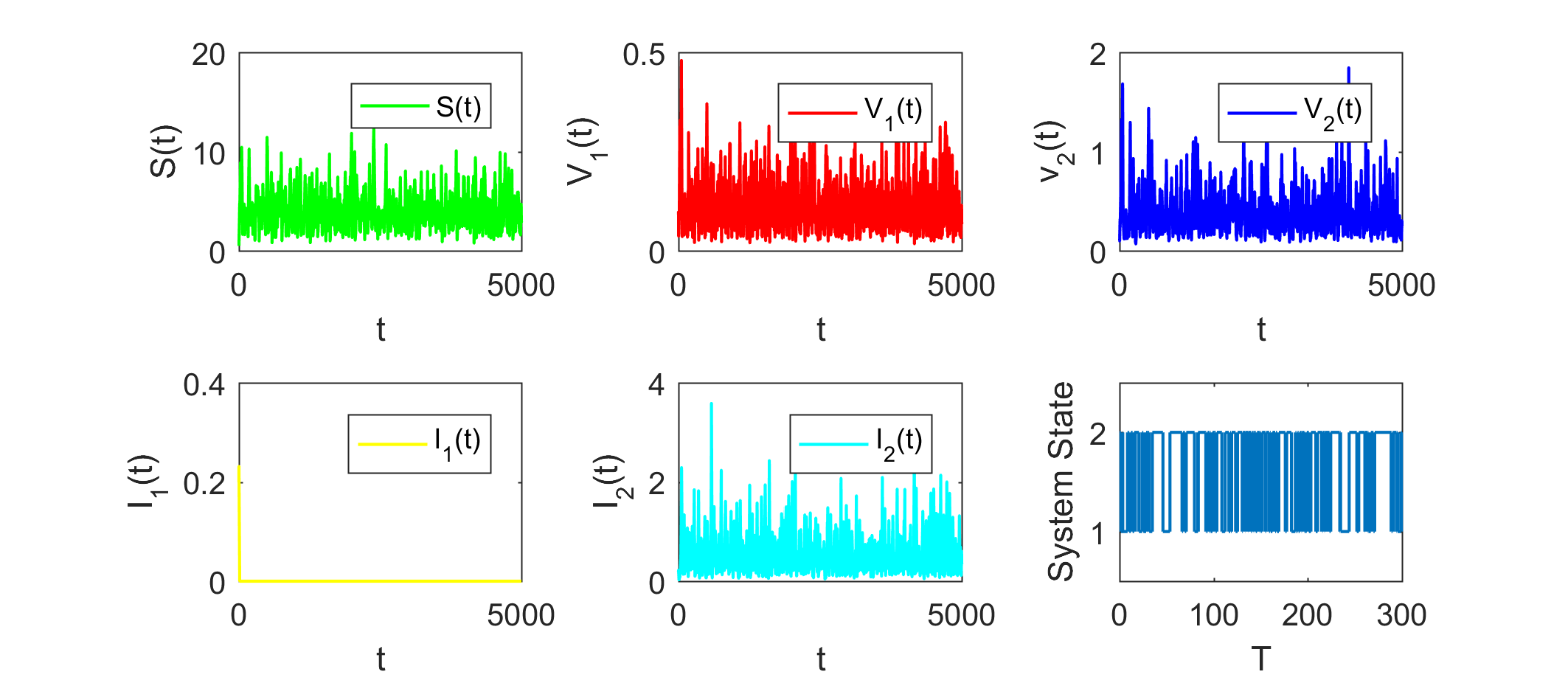} 
    \caption{Sample path of model \eqref{1.4} and dynamic process of state switching in Case 4. }
    \label{figure11}
\end{figure}

\begin{figure}[H]
    \centering
    \begin{subfigure}{0.45\textwidth}
        \centering
        \includegraphics[width=\textwidth]{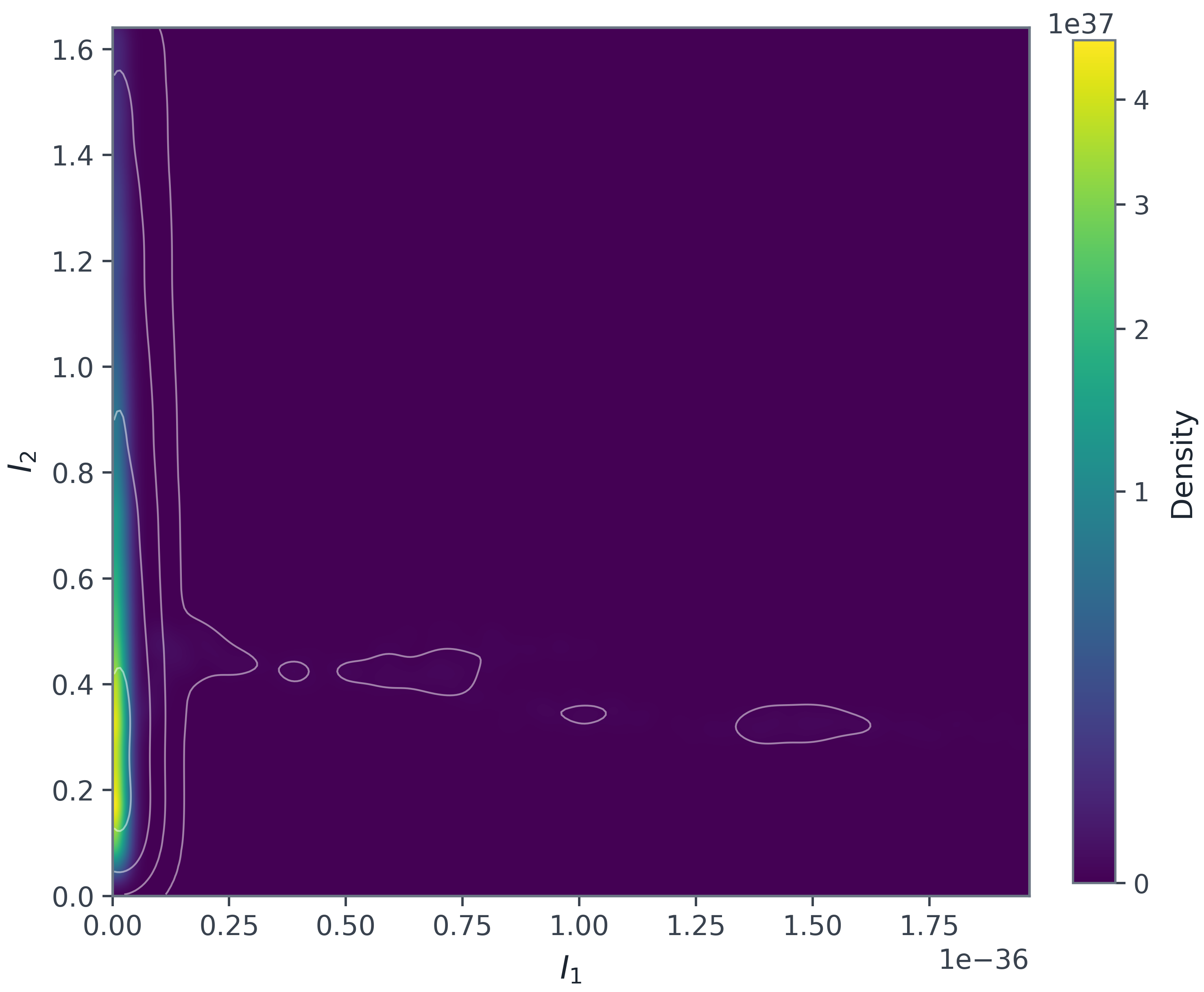}
        \caption{  }
        \label{figure12}
    \end{subfigure}
    \hfill 
    \begin{subfigure}{0.45\textwidth}
        \centering
        \includegraphics[width=\textwidth]{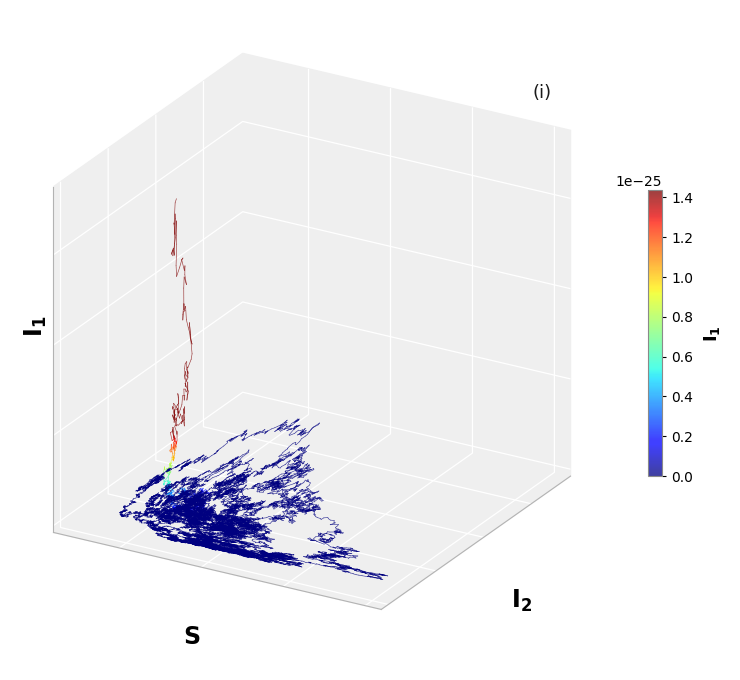}
        \caption{  }
        \label{figure13}
    \end{subfigure}
    
\caption{(a) Joint density contours of \(I_1\) and \(I_2\); (b) Sample trajectory in the \((S, I_1, I_2)\) space.}
\end{figure}

Figure \ref{figure11} shows the sample paths of the five state variables and the switching
between the two environmental regimes. Figure \ref{figure12} shows that the estimated
joint density of $(I_1,I_2)$ is concentrated near $I_1=0$, while $I_2$ fluctuates
over positive values. Figure \ref{figure13} shows that the sample trajectory
approaches the $(S,I_2)$-plane in the $(S,I_1,I_2)$ space. These numerical results
are consistent with the theoretical conclusion that strain~1 goes extinct
while strain~2 persists in Case~4.

\textbf{Example 6.5.} We examine system (\ref{1.4}) with two switching states \(\mathcal{M} = \{1, 2\}\). Suppose \(F(s , i, 1) = (1+0.8s+0.2i)/0.8\) and \(F(s , i, 2) = (1+0.9s+0.21i)/0.9\). The other parameters are \(\Lambda(1) = 0.5\), \(\Lambda(2) = 0.4\), \(\alpha(1) = 0.05\), \(\alpha(2) = 0.02\), \(\mu(1) = 0.014\), \(\mu(2) = 0.01\), \(\sigma(1) = 0.6\), \(\sigma(2) = 0.5\), \(\omega(1) = 0.64\), \(\omega(2) = 0.5\), \(\kappa(1) = 0.019\), \(\kappa(2) = 0.2\), \(\delta(1) = 0.6\), \(\delta(2) = 0.7\), \(\psi_{1}(1) = 0.37\), \(\psi_{1}(2) = 0.4\), \(\psi_{2}(1) = 0.5\), \(\psi_{2}(2) = 0.6\), \(\rho(1) = 0.037\), \(\rho(2) = 0.035\), \(\gamma(1) = 0.4\), \(\gamma(2) = 0.5\),  \(\sigma_{1}(1) = \sigma_{1}(2)=0.1\), \(\sigma_{2}(1) = \sigma_{2}(2)= 0.1\), \(\sigma_{3}(1) = \sigma_{3}(2) = 0.1\), \(\sigma_{4}(1) = \sigma_{4}(2) =0.5\), \(\sigma_{5}(1) = \sigma_{5}(2) =0.7\). $\lambda_{1}\approx -0.305$, $\lambda_{\phi}\approx -0.367$.

\begin{figure}[H]
    \centering
    \includegraphics[width=14cm, height=6cm, keepaspectratio]{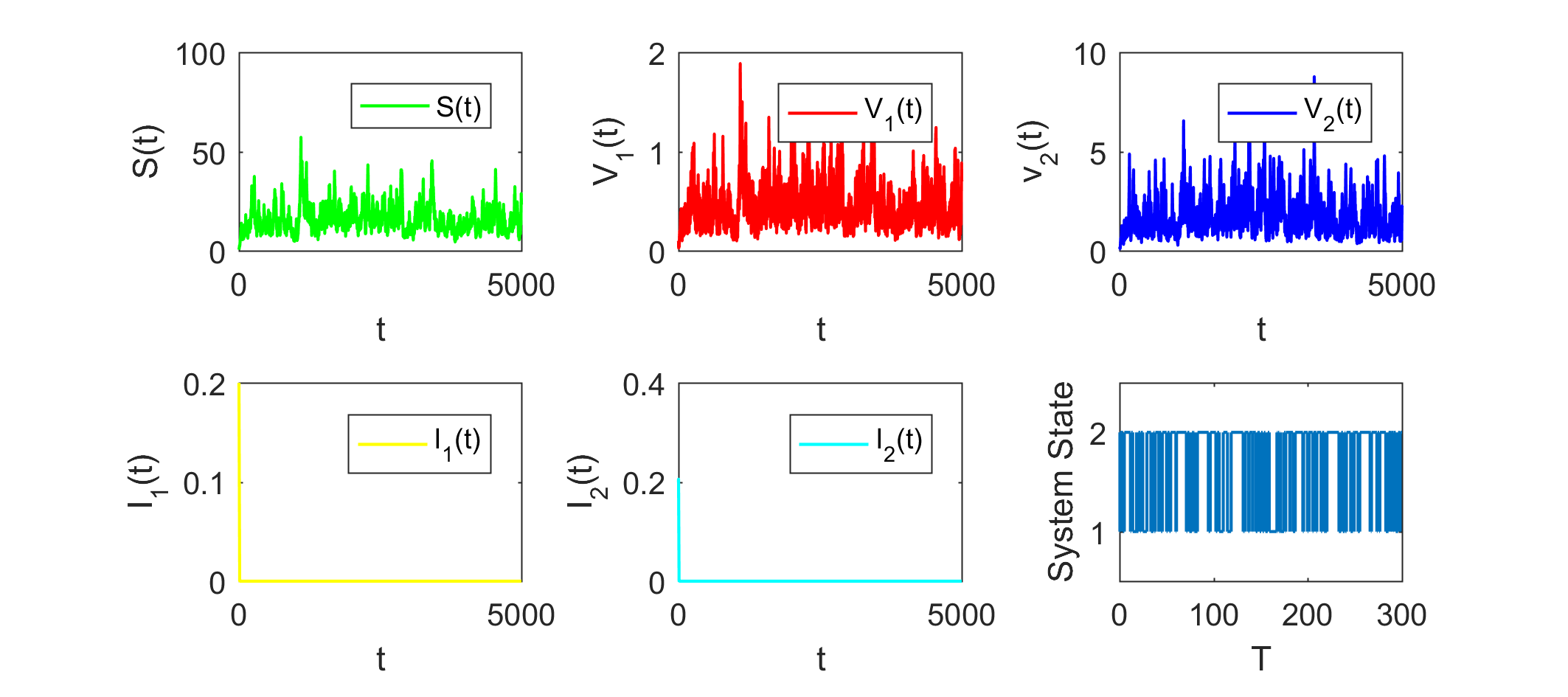} 
    \caption{Sample path of model \eqref{1.4} and dynamic process of state switching in Case 5. }
    \label{figure14}
\end{figure}

\begin{figure}[H]
    \centering
    \begin{subfigure}{0.45\textwidth}
        \centering
        \includegraphics[width=\textwidth]{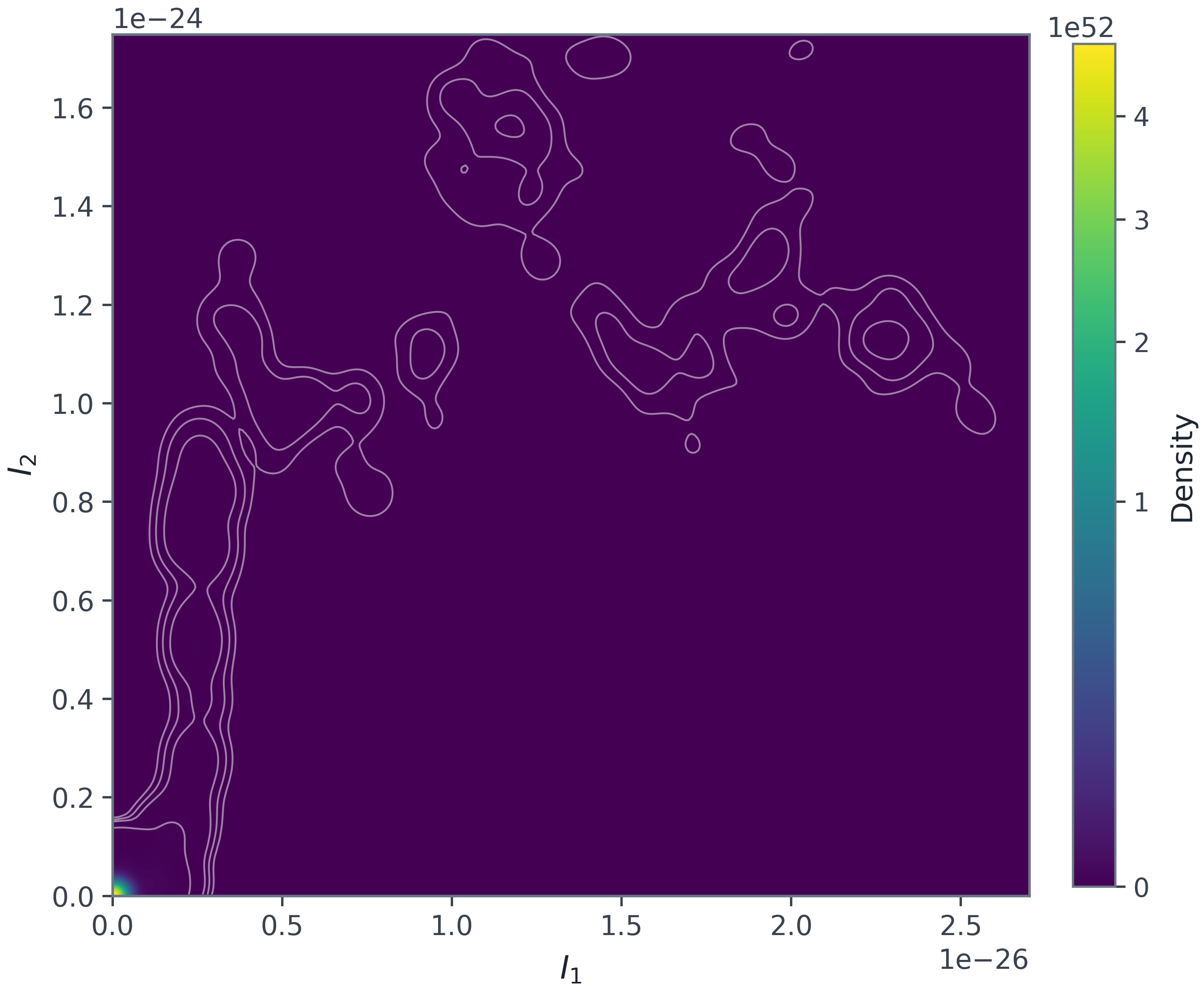}
        \caption{  }
        \label{figure15}
    \end{subfigure}
    \hfill 
    \begin{subfigure}{0.45\textwidth}
        \centering
        \includegraphics[width=\textwidth]{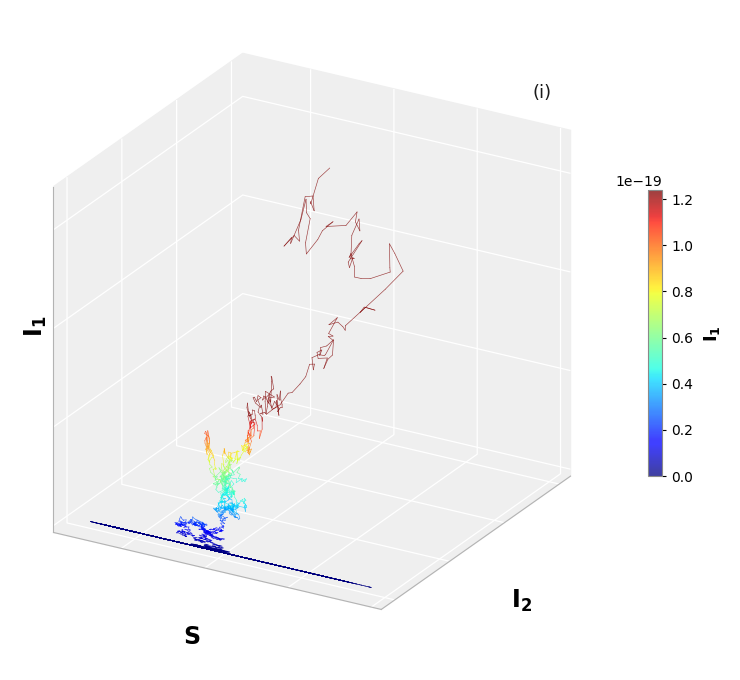}
        \caption{  }
        \label{figure16}
    \end{subfigure}
    
\caption{(a) Joint density contours of \(I_1\) and \(I_2\); (b) Sample trajectory in the \((S, I_1, I_2)\) space.}
\end{figure}

Figure \ref{figure14} shows the sample paths of the five state variables and the switching
between the two environmental regimes. Figure \ref{figure15} shows that the estimated
joint density of $(I_1,I_2)$ is concentrated near $(0,0)$, indicating that
the infection levels of both strains are close to zero.
Figure \ref{figure16} shows that the sample trajectory approaches
the $S$-axis in the $(S,I_1,I_2)$ space. These numerical results are consistent
with the theoretical conclusion that both strains go extinct in Case~5.

\subsection{Effects of stochastic noise on thresholds and long-term outcomes}
\begin{figure}[H]
    \centering
    
    \begin{subfigure}{0.45\textwidth}
        \centering
        \includegraphics[width=7cm, height=5cm, keepaspectratio]{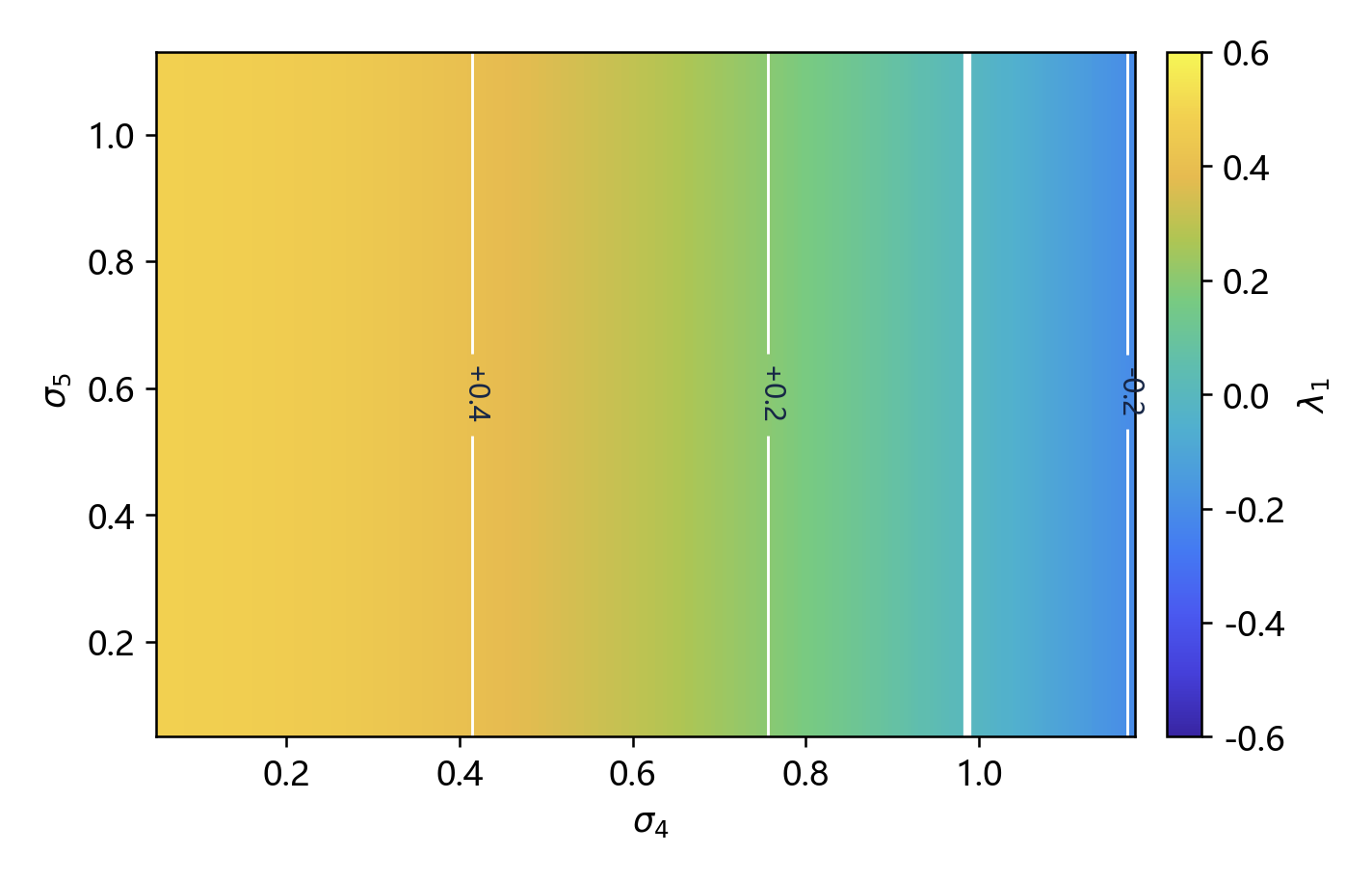}
        \caption{}
        \label{fig:sub1}
    \end{subfigure}
    \hfill 
    \begin{subfigure}{0.45\textwidth}
        \centering
        \includegraphics[width=7cm, height=5cm, keepaspectratio]{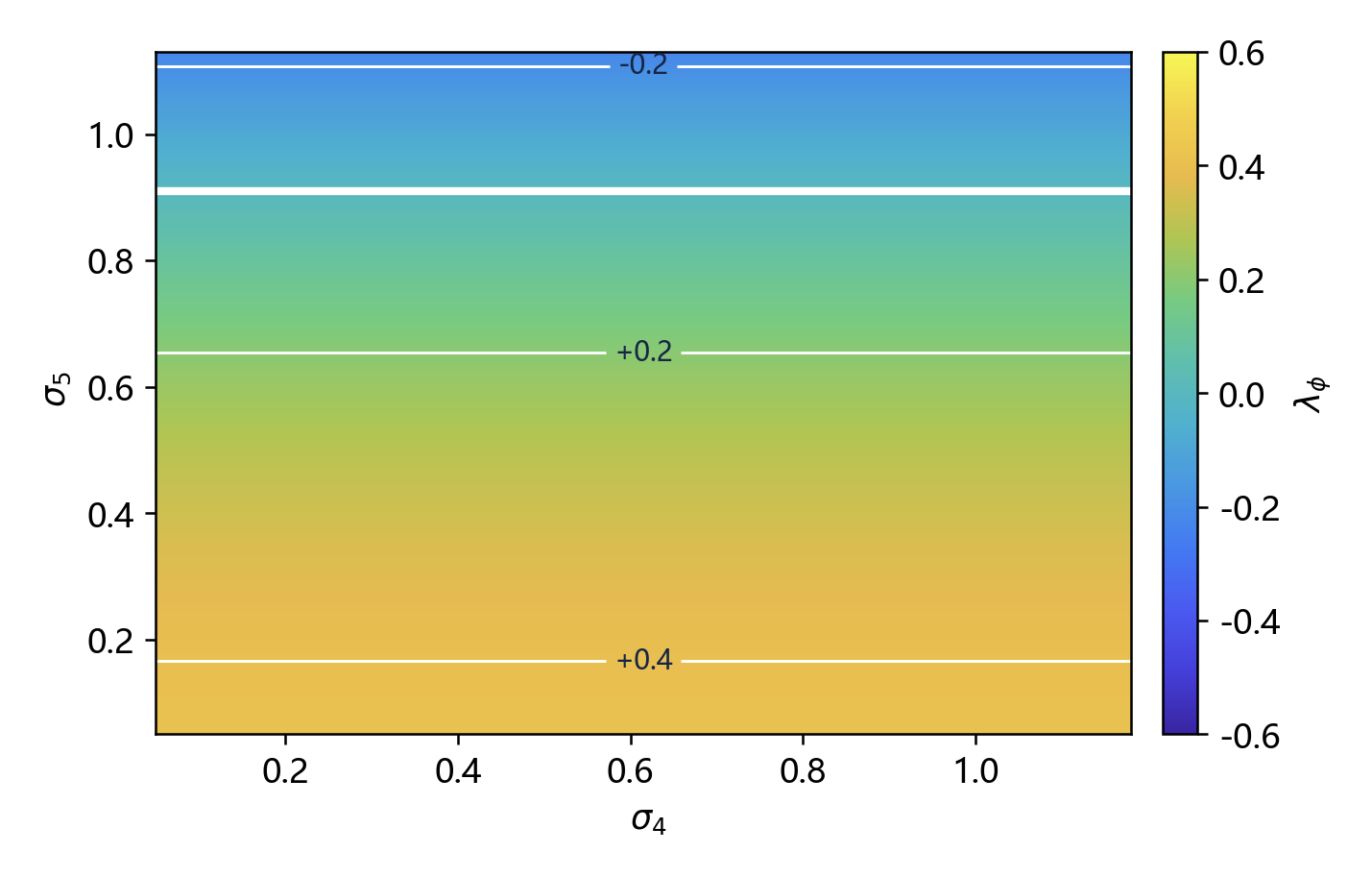}
        \caption{}
        \label{fig:sub2}
    \end{subfigure}
    
    \vspace{1em} 
    
    \begin{subfigure}{0.45\textwidth}
        \centering
        \includegraphics[width=7cm, height=5cm, keepaspectratio]{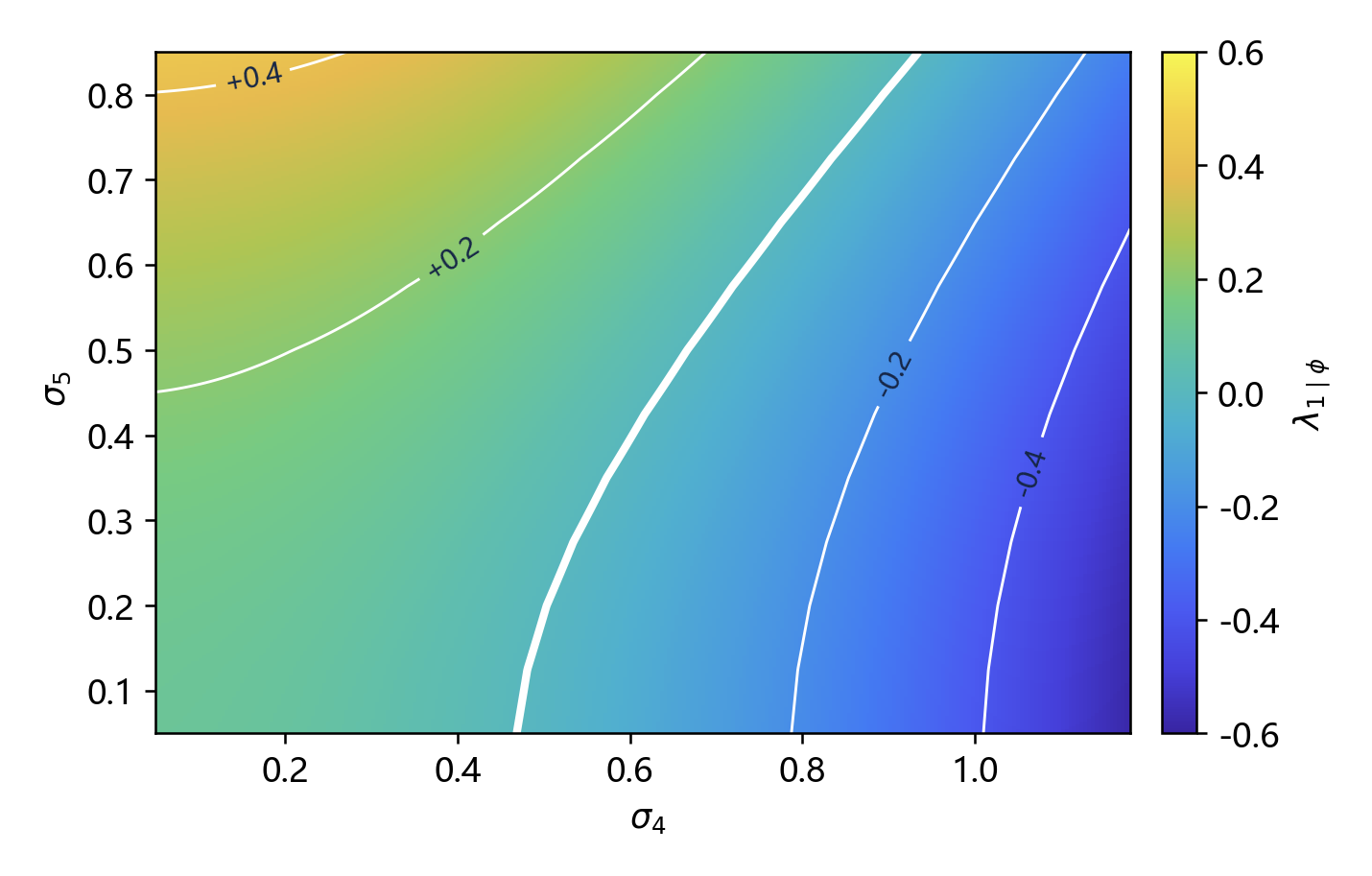}
        \caption{}
        \label{fig:sub3}
    \end{subfigure}
    \hfill
    \begin{subfigure}{0.45\textwidth}
        \centering
        \includegraphics[width=7cm, height=5cm, keepaspectratio]{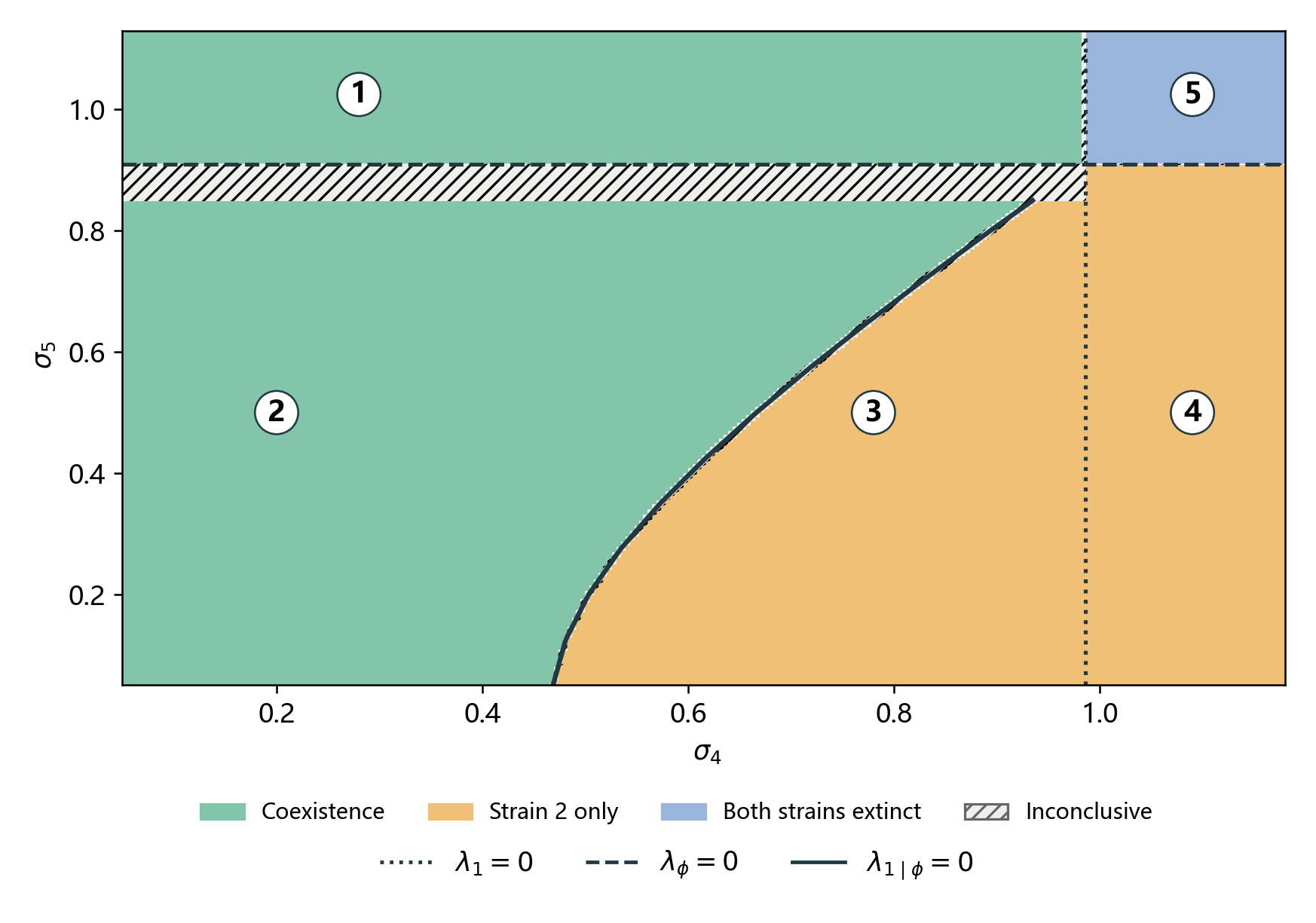}
        \caption{}
        \label{fig:sub4}
    \end{subfigure}
    
    \caption{(a) \(\lambda_1\) as a function of \(\sigma_4(1)=\sigma_4(2)=u\), and  \(\sigma_5(1)=\sigma_5(2)=w\) ; (b) \(\lambda_{\phi}\) as a function of \(\sigma_4(1)=\sigma_4(2)=u\), and  \(\sigma_5(1)=\sigma_5(2)=w\);  (c)\(\lambda_{1|\phi}\) as a function of \(\sigma_4(1)=\sigma_4(2)=u\), and  \(\sigma_5(1)=\sigma_5(2)=w\); (d)Partition of long-term outcomes on the \((\sigma_4, \sigma_5)\) plane.}
    \label{fig:overall}
\end{figure}

We let \(\sigma_4(1)=\sigma_4(2)=u\), \(\sigma_5(1)=\sigma_5(2)=w\), and the remaining parameters are the same as in Example 6.2. Figures \ref{fig:sub1}-\ref{fig:sub3} show the invasion rates
$\lambda_1$, $\lambda_\phi$, and $\lambda_{1|\phi}$
as functions of $u$ and $w$, respectively.

Figures \ref{fig:sub1}-\ref{fig:sub3} show how the three invasion rates vary with the
infection noise amplitudes $\sigma_4$ and $\sigma_5$, with all other
parameters held fixed. The vertical contours in Figure \ref{fig:sub1} show that
$\lambda_1$ decreases with $\sigma_4$ and is independent of $\sigma_5$.
Likewise, the horizontal contours in Figure \ref{fig:sub2} show that $\lambda_\phi$
decreases with $\sigma_5$ and is independent of $\sigma_4$.
The curved contours in Figure \ref{fig:sub3} show that the conditional invasion rate
$\lambda_{1\mid\phi}$ depends on both noise amplitudes. Over the range
examined, increasing $\sigma_5$ lowers the ability of strain~2 to invade
the disease-free population and increases the ability of strain~1 to
invade when strain~2 is already established.

 Figure \ref{fig:sub4} combines the three zero contours to show five threshold
regimes with three long-term outcomes. In the region where
$\lambda_1>0$ and $\lambda_\phi>0$, increasing $\sigma_5$ can change
the sign of $\lambda_{1\mid\phi}$ from negative to positive, shifting
the predicted outcome from persistence of strain~2 alone to coexistence.

\bibliographystyle{elsarticle-num-names} 
\bibliography{cas-refs}

\appendix

\section{Proof of extinction of both strains}
\label{app:joint-extinction}

We will establish the following lemma, which shows that if the solution starts from initial points very close to the boundary, then the number of $I_1$ and $I_2$
individuals tends asymptotically to zero with high probability.

\begin{lemma}
If $\lambda_1<0,\lambda_{\phi}<0$, for any $\epsilon > 0$, $H > 0$, there is a constant $\Theta > 0$ such that
\begin{equation}
\mathbb{P}_{\mathbf{z},k}\left\{ \lim_{t\to\infty} \frac{\ln I_1(t)}{t}  < 0 \text{ and } \lim_{t\to\infty}\frac{\ln I_2(t)}{t} < 0\right\} \ge 1-\epsilon,\ \forall (\mathbf{z},k) \in [0,H]^3 \times (0,\Theta]^2 \times \mathcal{M}.
\label{2.3}
\end{equation}\label{lemma2}
\end{lemma}

\begin{proof} We obtain from the ergodicity of $(\bar{S}(t), \bar{V}_1(t),\bar{V}_2(t), r(t))$ that
\begin{equation}
\begin{aligned}
\lim_{t\to\infty} \frac{1}{t}\int_{0}^{t} &\left(h(\bar{S}(u),0,r(u))-c_3(r(u))-\frac{\sigma_4^2(r(u))}{2}\right)\mathrm{d}u\\
&= \sum_{k\in\mathcal{M}} \int_{\mathbb{R}_+^3}\left(h(s,0,k)-c_3(k)-\frac{\sigma_4^2(k)}{2}\right)
\nu_0(\mathrm{d}s,\mathrm{d}v_1,\mathrm{d}v_2,k) = \lambda_1 \quad \text{a.s.},
\end{aligned}
\label{2.4}
\end{equation}
and
\begin{equation}
\begin{aligned}
\lim_{t\to\infty} \frac{1}{t}\int_{0}^{t} &\left(h(\bar{S}(u),0,r(u))-c_4(r(u))-\frac{\sigma_5^2(r(u))}{2}\right)\mathrm{d}u\\
&= \sum_{k\in\mathcal{M}} \int_{\mathbb{R}_+^3}\left(h(s,0,k)-c_4(k)-\frac{\sigma_5^2(k)}{2}\right)
\nu_0(\mathrm{d}s,\mathrm{d}v_1,\mathrm{d}v_2,k) = \lambda_{\phi} \quad \text{a.s.}.
\end{aligned}
\label{2.5}
\end{equation}
Let $m^*=\min \left\{ -\lambda_1,-\lambda_{\phi}\right\} >0 $ and \( \epsilon_1 \) be a positive constant such that 
$0 < \epsilon_1 < \frac{1} {32} m^*$.
By the strong law of large numbers for martingales,
\begin{equation}
\lim_{t\to\infty} \frac{1}{t}\int_{0}^{t} \sigma_\ell(r(u))\mathrm{d}W_\ell(u) = 0,\quad \ell=1,2,3,4,5. \label{2.6}
\end{equation}
Now, denote
\begin{equation}
\hat{\lambda}_2 := \frac{3}{8}\min \left\{ -\lambda_1,-\lambda_{\phi}\right\}=\frac{3}{8}m^*. \label{2.7}
\end{equation}
It follows from (\ref{2.4}) and (\ref{2.5}) that for any $\epsilon>0$, there exists a ${T} = \max \left\{\widetilde{T}_1(H,\epsilon),\widetilde{T}_2(H,\epsilon),\widetilde{T}_3(H,\epsilon)\right\}  > 0$ such that $\mathbb{P}_{(H,H,H),k}(\Omega_1) \ge 1 - \frac{\epsilon}{5}$ and $\mathbb{P}_{(H,H,H),k}(\Omega_2) \ge 1 - \frac{\epsilon}{5}$, where
\begin{equation}
\Omega_1 = \left\{ \omega : \frac{1}{t}\int_{0}^{t} \left(h(\bar{S}_{(H,H,H),k}(u),0,r(u))-c_3(r(u))-\frac{\sigma_4^2(r(u))}{2} \right)\mathrm{d}u \le  \lambda_1 +\hat{\lambda}_2,\quad \text{for all } t\ge \widetilde{T}_1 \right\}. \label{2.8}
\end{equation}
and
\begin{equation}
\Omega_2 = \left\{ \omega :\left| \frac{1}{t}\int_{0}^{t} \left(h(\bar{S}_{(H,H,H),k}(u),0,r(u))-c_4(r(u))-\frac{\sigma_5^2(r(u))}{2} \right )\mathrm{d}u-\lambda_{\phi} \right|\le  \epsilon_1 ,\quad \text{for all } t\ge \widetilde{T}_2 \right\}. \label{2.9}
\end{equation}
In the above, the subscript in $\mathbb{P}_{(H,H,H),k}$, $\bar{S}_{(H,H,H),k}(t), $ shows the initial value of $(\bar{S}(t), \bar{V}_1(t),\bar{V}_2(t), r(t))$.

By Assumption \ref{ass:H2}, choose $\varepsilon_0>0$ sufficiently small
such that
\[
h(s,i,k)\le h(s,0,k)+\varepsilon_1
\qquad
\text{for all }s\ge0,\quad 0\le i\le\varepsilon_0,\quad
k\in\mathcal M.
\]
With this choice of $\varepsilon_0$, define the stopping time
\begin{equation}
\tilde{\tau} := \inf \{ t \geq 0 : I_1(t) \vee I_2(t) \geq \epsilon_0 \}. \label{2.18}
\end{equation} Because of the comparison theorem \cite{Ikeda2014}, we have $S_{\mathbf{z},k}(u) \le \bar{S}_{(H,H,H),k}(u)$, $\forall\, 0\le u\le \widetilde{\tau}$ almost surely if $\mathbf{z}=(s,v_1,v_2,i_1,i_2,k)$ satisfies $s\le H$. For $0\le u\le\widetilde{\tau}$ and $j=1,2$, we have
\[
h(S(u),I_j(u),r(u))
\le h(S(u),0,r(u))+\varepsilon_1
\le h(\bar S_{(H,H,H),k}(u),0,r(u))+\varepsilon_1.
\]This (\ref{2.4}), (\ref{2.5}) and (\ref{2.6}) deduce that there exists $\widetilde{T}_3 = \widetilde{T}_3(\epsilon) > 0$ such that $\mathbb{P}(\Omega_3) \ge 1-\frac{\epsilon}{5}$ where
\begin{equation}
\Omega_3 = \left\{ \omega\in\Omega : \frac{1}{t}\left| \int_{0}^{t} \sigma_\ell(r(u))\mathrm{d}W_\ell(u) \right| \le \min\left\{\hat{\lambda}_2,\epsilon_1\right\}\ \ell=1,2,3,4,5\quad \text{for all } t\ge \widetilde{T}_3 \right\}, \label{2.10}
\end{equation}

As a consequence of (\ref{fangc2.3}) and the assumption of \( F(s, i, k) \),  
there exists \( M := M(\epsilon, T, H) > 0 \) such that \( \mathbb{P}(\Omega_4) \geq 1 - \frac{\epsilon}{5} \), for all \( (s,v_1,v_2 ,i_1,i_2, k) \in (0, H]^5 \times \mathcal{M} \), where  
\begin{equation}
\Omega_4
=
\left\{\omega\in\Omega:
\int_0^T
\bigl[h(\bar S_{(H,H,H),k}(u),0,r(u))+\varepsilon_1\bigr]
\,\mathrm{d}u
\le \frac{M}{2}
\right\}.
\label{2.11}
\end{equation}

It is noted that $\Omega_4$ (and other $\Omega_i$)  depends on initial values of the solution, and it would be labeled as $\Omega_4^{z,k}$ to indicate the corresponding initial values. However, to simplify notation, we will remove this superscript. Moreover, Doob's inequality allows us to choose $M$ sufficiently large such that

\begin{align}
\mathbb{P}(\Omega_5) \geq 1 - \frac{\epsilon}{5}, \quad \text{where } \Omega_5 = \Bigg\{ \omega \in \Omega : \left| \int_0^t \sigma_{\ell}(r(u))  \, \mathrm{d}W_{\ell}(u) \right| \leq \frac{M}{2}, \quad \text{for all } t \in [0, {T}] \text{ and } \ell = 1, 2, 3, 4 ,5\Bigg\}. \label{2.12}
\end{align}

Choose $\Theta>0$ sufficiently small that
\[
\Theta\left[
    1+e^{4\varepsilon_1T}
       \bigl(e^M+\breve{\rho}T e^{5M/2}\bigr)
    +\frac{\breve{\rho}}
           {-m^*/4-\lambda_\phi+\varepsilon_1}
\right]<\varepsilon_0.
\]

From the forth equation of (\ref{1.4}) we get
\begin{equation}
I_1(t) = I_1(0) \exp \left\{ \int_0^t \left( h({S}(u),I_1(u),r(u)) - c_3(r(u)) - \frac{\sigma_4^2(r(u))}{2} \right) \mathrm{d}u + \int_0^t \sigma_4(r(u)) \mathrm{d}W_4(u) \right\}.  \label{2.14}
\end{equation}

Using (\ref{2.11}) and (\ref{2.12}) we obtain

\begin{equation}
I_1(t) \leq I_1(0) \exp \left\{ \int_0^t h({S}(u),I_1(u),r(u))  \mathrm{d}u + \int_0^t \sigma_4(r(u)) \mathrm{d}W_4(u) \right\} \leq \Theta e^M < \epsilon_0 ,
\end{equation}
$\text{ for any } t \in [0, T\wedge\tilde{\tau}], \, I(0) \leq \Theta
\text{ and } \omega \in \Omega_4 \cap \Omega_5.$

Define
\[
\Phi(t) = \exp \left\{ \int_0^t \left(h({S}(u),I_2(u),r(u))- c_4(r(u)) - \frac{1}{2} \sigma_5^2(r(u)) \right) \mathrm{d}u + \int_0^t\sigma_5(r(u)) \mathrm{d}W_5(u) \right\}.
\]

The fifth equation of (\ref{1.4}) implies that
\begin{equation}
I_2(t) = \Phi(t) \left( I_2(0) +  \int_0^t \rho(r(u))\frac{I_1(u)}{\Phi(u)} \, \mathrm{d}u \right).\label{2.16}
\end{equation}

On $\Omega_4\cap\Omega_5$, let $0\le u\le t\le T\wedge\tilde{\tau}$.
By the Assumption \ref{ass:H2} and the definitions of $\Omega_4$ and $\Omega_5$,
\[
\begin{aligned}
\ln\frac{\Phi(t)}{\Phi(u)}
&=\int_u^t
\left[
h(S(v),I_2(v),r(v))
-c_4(r(v))
-\frac{\sigma_5^2(r(v))}{2}
\right]\,\mathrm{d}v
+\int_0^t \sigma_5(r(v))\,\mathrm{d}W_5(v)-\int_0^u \sigma_5(r(v))\,\mathrm{d}W_5(v)\\
&\le \frac{M}{2}+\int_0^t \sigma_5(r(v))\,\mathrm{d}W_5(v)-\int_0^u \sigma_5(r(v))\,\mathrm{d}W_5(v)
\le \frac{3M}{2}.
\end{aligned}
\]

For
$(i_1,i_2)\in(0,\Theta]^2$, 
\begin{equation}
\begin{aligned}
I_2(t)
&=I_2(0)\Phi(t)
+\int_0^t \rho(r(u))I_1(u)\frac{\Phi(t)}{\Phi(u)}\,\mathrm{d}u\\
&\le \Theta e^M
+\int_0^t \breve{\rho}\,\Theta e^M e^{3M/2}\,\mathrm{d}u\\
&\le \Theta\left(e^M+\breve{\rho}\,T e^{5M/2}\right)
<\epsilon_0,
\qquad 0\le t\le T\wedge\tilde{\tau}.
\end{aligned}
\label{2.17}
\end{equation}

As a consequence, for $\omega \in \Omega_4 \cap \Omega_5$ we have $\tilde{\tau} > T$.
Note that, one has $ S(t) \leq \bar{S}(t) $ for $ t \in [T, \tilde{\tau}] $ given that they have the same initial value. Then for almost every $ \omega \in \bigcap_{j=1}^5 \Omega_j $, and $ i_1 \in (0, \Theta] $,
\begin{equation}
\begin{aligned}
I_1(t) &= I_1(0) \exp \left\{ \int_0^t \left( h({S}(u),I_1(u),r(u)) - c_3(r(u)) - \frac{\sigma_4^2(r(u))}{2} \right) \mathrm{d}u + \int_0^t \sigma_4(r(u)) \mathrm{d}W_4(u) \right\}  \\
&\le I_1(0)\exp\!\left\{
    \int_0^t\left[
        h(\bar S_{(H,H,H),k}(u),0,r(u))
        -c_3(r(u))-\frac{\sigma_4^2(r(u))}{2}
    \right]\mathrm{d}u
    +\int_0^t \sigma_4(r(u))\,\mathrm{d}W_4(u)
    +\varepsilon_1 t
\right\} \\
&\le I_1(0)\exp\!\left\{
    (\lambda_1+\widehat{\lambda}_2+2\varepsilon_1)t
\right\} \\
&\le \Theta\exp\!\left\{-\frac{m^*}{4}t\right\}
<\varepsilon_0,
\qquad t\in[T,\widetilde{\tau}].
\end{aligned}\label{I1}
\end{equation}
Furthermore, by (\ref{2.16}), for $t \in [T, \tilde{\tau}]$, we have 
\begin{align*}
I_2(t) &= \Phi(t) \left( I_2(0) +  \int_0^t \rho(r(u))\frac{I_1(u)}{\Phi(u)} \, \mathrm{d}u \right)= \frac{\Phi(t)}{\Phi(T)}I_2(T)
+\Phi(t)\int_T^t
\rho(r(u))I_1(u)\Phi^{-1}(u)\,\mathrm du.
\end{align*}
Define
\[\Psi(t) = \exp \left\{ \int_0^t \left[ h(\bar{S}(u),0,r(u)) - c_4(r(u)) - \frac{\sigma_5^2(r(u))}{2} \right] \mathrm{d}u + \int_0^t \sigma_5(r(u)) \, \mathrm{d}W_5(u) \right\}.\]
 When $ \omega \in \Omega_2 \cap \Omega_3 $,
\begin{equation}\label{phi}
e^{(\lambda_\phi - 2\epsilon_1)t} \le \Psi(t) \le e^{(\lambda_\phi + 2\epsilon_1)t},\quad \forall t \ge T.
\end{equation}

For $T\le u\le t\le\widetilde{\tau}$, the stopped incidence
comparison and (\ref{phi}) give
\[
\frac{\Phi(t)}{\Phi(u)}
\le e^{\varepsilon_1(t-u)}\frac{\Psi(t)}{\Psi(u)}
\le \exp\!\left\{
    (\lambda_\phi+3\varepsilon_1)(t-u)+4\varepsilon_1u
\right\}.
\]
Taking $u=T$ in the preceding estimate and using (\ref{2.17}), we obtain
\[
\frac{\Phi(t)}{\Phi(T)}I_2(T)
\le
\Theta\bigl(e^M+\breve{\rho}T e^{5M/2}\bigr)
\exp\!\left\{
    (\lambda_\phi+3\varepsilon_1)(t-T)+4\varepsilon_1T
\right\},
\qquad T\le t\le\widetilde{\tau}.
\]
By (\ref{I1}) and the preceding estimate for $\Phi(t)/\Phi(u)$,
for $\omega\in\bigcap_{j=1}^5\Omega_j$ and
$T\le t\le\widetilde{\tau}$, we have,

\begin{equation}
\begin{aligned}
\Phi(t)\int_T^t \rho(r(u))I_1(u)\Phi(u)^{-1}\,\mathrm{d}u
&\le \breve{\rho}\Theta
    \int_T^t e^{-m^*u/4}
    e^{(\lambda_\phi+3\varepsilon_1)(t-u)+4\varepsilon_1u}
    \,\mathrm{d}u \\
&= \breve{\rho}\Theta e^{(\lambda_\phi+3\varepsilon_1)t}
    \int_T^t e^{(-m^*/4-\lambda_\phi+\varepsilon_1)u}
    \,\mathrm{d}u \\
&\le
    \frac{\breve{\rho}\Theta}
         {-m^*/4-\lambda_\phi+\varepsilon_1}
    e^{(-m^*/4+4\varepsilon_1)t} \\
&\le
    \frac{\breve{\rho}\Theta}
         {-m^*/4-\lambda_\phi+\varepsilon_1}.
\end{aligned}\label{2.20}
\end{equation}

Combining the estimate(\ref{2.20}),
we obtain, on $\bigcap_{j=1}^5\Omega_j$ and for
$T\le t<\widetilde{\tau}$,
\begin{equation}
\begin{aligned}\label{2.21}
I_2(t)
&\le \Theta\bigl(e^M+\breve{\rho}T e^{5M/2}\bigr)
    \exp\!\left\{
        (\lambda_\phi+3\varepsilon_1)(t-T)+4\varepsilon_1T
    \right\} 
    +\frac{\breve{\rho}\Theta}
          {-m^*/4-\lambda_\phi+\varepsilon_1}
    \exp\!\left\{\left(-\frac{m^*}{4}+4\varepsilon_1\right)t\right\} \\
&\le \Theta\left[
    e^{4\varepsilon_1T}\bigl(e^M+\breve{\rho}T e^{5M/2}\bigr)
    +\frac{\breve{\rho}}
          {-m^*/4-\lambda_\phi+\varepsilon_1}
    \right]
<\varepsilon_0.
\end{aligned}
\end{equation}
If $\widetilde{\tau}<\infty$, continuity gives
$I_1(\widetilde{\tau})\vee I_2(\widetilde{\tau})=\varepsilon_0$.
Taking $t\to\widetilde{\tau}$ in (\ref{I1}) and (\ref{2.21})
gives a uniform upper bound strictly below $\varepsilon_0$
for both coordinates, a contradiction. Hence
$\widetilde{\tau}=\infty$ on $\bigcap_{j=1}^5\Omega_j$.
The exponential bounds then yield
\[
\limsup_{t\to\infty}\frac{\ln I_1(t)}{t}
\le -\frac{m^*}{4}<0,
\qquad
\limsup_{t\to\infty}\frac{\ln I_2(t)}{t}
\le -\frac{m^*}{4}+4\varepsilon_1
<-\frac{m^*}{8}.
\]

Note that
$\mathbb{P}_{z,k}(\bigcap_{j=1}^{5}\Omega_j)
\geq 1-\epsilon$.
Next, we determine the exact extinction rates of 
$I_1(t)$ and $I_2(t)$.
Next, we define a randomized occupation measure
\begin{equation}
\widehat{\Pi}_t(\cdot) := \frac{1}{t} \int_0^t \mathbf{1}_{\{(Z(u), r(u)) \in \cdot\}} \, \mathrm{d}u, \quad t > 0, 
\end{equation}
in which, the subscript in $\widehat{\Pi}_t(\cdot)$ indicates the initial condition. By the moment estimate(\ref{fangc2.4}),
for some $\bar p>0$,
\[
\limsup_{t\to\infty}\frac{1}{t}\int_0^t
(1+N(u))^{1+\bar p}\,\mathrm{d}u
<\infty,\qquad \text{a.s.}
\]
Consequently, for almost every $\omega$, the family
$\{\widehat{\Pi}_t(\cdot;\omega):t\geq 1\}$ is tight
in $\mathbb{R}_+^5\times\mathcal{M}$, and any weak limit
of $\widehat{\Pi}_t(\cdot)$ as $t\to\infty$ is an
invariant probability measure of the process
$(S(t),V_1(t),V_2(t),I_1(t),I_2(t),r(t))$.

By the extinction of $I_1(t)$ and $I_2(t)$ on
$\bigcap_{j=1}^{5}\Omega_j$,
any such weak limit must be supported on
$E_{00}\times\mathcal{M}$.
Furthermore, $\nu_0$, regarded as an invariant
probability measure of
$(S(t),V_1(t),V_2(t),I_1(t),I_2(t),r(t))$,
is the unique invariant probability measure on
$E_{00}\times\mathcal{M}$.
Therefore,
$\widetilde{\Pi}_{z,k}^{t}(\cdot)$
converges weakly to $\nu_0$ as $t\to\infty$,
for almost every
$\omega\in\bigcap_{j=1}^{5}\Omega_j$. This means that
\begin{equation}
\lim_{t \to \infty} \frac{1}{t} \int_0^t \bigg( h({S}(u),I_1(u),r(u))-c_3(r(u))-\frac{\sigma_4^2(r(u))}{2}\bigg) \, \mathrm{d}u = \sum_{k \in \mathcal{M}} \int_{(0, \infty)^3} \bigg( h({s},0,k)-c_3(k)-\frac{\sigma_4^2(k)}{2} \bigg) \, \nu_0(\mathrm{d}s,\mathrm{d}v_1,\mathrm{d}v_2, k) = \lambda_1, \label{2.22}
\end{equation}
and
\begin{equation}
\lim_{t \to \infty} \frac{1}{t} \int_0^t \bigg( h({S}(u),I_2(u),r(u))-c_4(r(u))-\frac{\sigma_5^2(r(u))}{2}\bigg) \, \mathrm{d}u = \sum_{k \in \mathcal{M}} \int_{(0, \infty)^3} \bigg( h({s},0,k)-c_4(k)-\frac{\sigma_5^2(k)}{2} \bigg) \, \nu_0(\mathrm{d}s,\mathrm{d}v_1,\mathrm{d}v_2, k) = \lambda_{\phi},\label{2.23}
\end{equation}
for almost every $\omega \in \bigcap_{j=1}^5 \Omega_j$.

Using the assumption \ref{ass:H2} and (\ref{2.14}), we obtain
\[
\frac{\ln I_1(t)}{t} = \frac{\ln I_1(0)}{t} + \frac{1}{t} \int_0^t  \left(  h({S}(u),I_1(u),r(u)) - c_3(r(u)) - \frac{ \sigma_4^2(r(u))}{2} \right)\mathrm{d}u +\frac{1}{t} \int_0^t\sigma_4(r(u))\mathrm{d}W_4(u),
\]
and hence,  by (\ref{2.6}) and (\ref{2.22}), we obtain
\begin{equation}\label{2.24}
\lim_{t \to \infty} \frac{\ln I_1(t)}{t} = \lambda_1, 
\end{equation}
for almost every $\omega \in \bigcap_{k=1}^5 \Omega_k$. For almost every $\omega\in\bigcap_{j=1}^5\Omega_j$,
the definition of $\Phi$, (\ref{2.23}), and the martingale strong law give
\begin{equation}
\begin{aligned}\label{2.25}
\lim_{t\to\infty}\frac{\ln\Phi(t)}{t}
&= \lim_{t\to\infty}\frac{1}{t}\int_0^t
    \left[
        h(S(u),I_2(u),r(u))
        -c_4(r(u))
        -\frac{\sigma_5^2(r(u))}{2}
    \right]\mathrm{d}u + \lim_{t\to\infty}\frac{1}{t}\int_0^t
    \sigma_5(r(u))\,\mathrm{d}W_5(u) = \lambda_\phi.
\end{aligned}
\end{equation}
Write the factor in parentheses in (\ref{2.16}) as
\[
J(t)=I_2(0)+\int_0^t
    \rho(r(u))\frac{I_1(u)}{\Phi(u)}\,\mathrm{d}u.
\]
Since $\rho(k)>0$ on the finite regime space, (\ref{2.24}) and (\ref{2.25})
imply that
\[
\lim_{u\to\infty}\frac{1}{u}
    \ln\!\left(\rho(r(u))\frac{I_1(u)}{\Phi(u)}\right)
=\lambda_1-\lambda_\phi.
\]
Thus, for every $\delta>0$ and all sufficiently large $u$, the
integrand in $J(t)$ lies between
$\exp\{(\lambda_1-\lambda_\phi-\delta)u\}$ and
$\exp\{(\lambda_1-\lambda_\phi+\delta)u\}$. Integrating these bounds,
using $J(t)\ge I_2(0)>0$, and letting $\delta\to0$ gives
\begin{equation}
\lim_{t\to\infty}\frac{\ln J(t)}{t}
=\max\{0,\lambda_1-\lambda_\phi\}.
\end{equation}
Taking logarithms in $I_2(t)=\Phi(t)J(t)$, we obtain
\[
\lim_{t\to\infty}\frac{\ln I_2(t)}{t}
=\lambda_\phi+\max\{0,\lambda_1-\lambda_\phi\}
=\max\{\lambda_1,\lambda_\phi\}
\]
for almost every $\omega\in\bigcap_{j=1}^5\Omega_j$. Recall that
$\mathbb{P}_{z,k}\left(\bigcap_{j=1}^{5}\Omega_j\right)
\geq 1-\epsilon$
for all $(z,k)\in[0,H]^3\times(0,\Theta]^2
\times\mathcal{M}$.
The proof is therefore complete.

\end{proof}
 
\begin{proof}[\bfseries Proof of Theorem 2.4]
Let $\widehat{\nu}_0$ denote the embedding of $\nu_0$ into the
full state space. Fix $H>0$ and take $\Theta$ from the local
extinction lemma with $\varepsilon=1/2$. The stopped estimates
also apply when $i_1=0$ and $0<i_2\le\Theta$. In that case,
$I_1(t)\equiv0$, so the input term in (A.14) vanishes, and
$I_2(t)$ converges to zero with probability at least $1/2$
whenever $(s,v_1,v_2)\in[0,H]^3$.

Suppose that $\pi$ is an invariant probability measure on the
interior or on the part of the face $\{i_1=0\}$ where
$s,v_1,v_2,i_2>0$. By accessibility, $\pi$ gives positive mass
to the corresponding small-infection neighborhood. The local
extinction estimates therefore give
\[
\mathbb P_\pi\!\left\{\lim_{t\to\infty}I_j(t)=0\right\}>0,
\]
where $j=1$ in the interior and $j=2$ on the second-strain
boundary. On the other hand, stationarity and Fatou's lemma
give, for every $a>0$,
\[
\mathbb P_\pi\!\left\{\lim_{t\to\infty}I_j(t)=0\right\}
\le \liminf_{n\to\infty}\mathbb P_\pi\{I_j(n)<a\}
=\pi\{i_j<a\}.
\]
Since $\pi\{i_j>0\}=1$, letting $a\to0$ yields a
contradiction. By positivity at every positive time, any
invariant probability measure is concentrated on the union
of these two invariant regions and the disease-free boundary.
Thus every invariant probability measure is concentrated on
the disease-free boundary, where the invariant probability
measure is unique. It follows that $\widehat{\nu}_0$ is the
unique invariant probability measure of the full process.

For $(z,k)\in \mathbb{R}_+^5\times\mathcal{M}$, define the averaged occupation measure
\[
\Pi_{z,k}^{t}(\cdot)
:=\frac{1}{t}\int_0^t
\mathbb{P}_{z,k}\{(Z(u),r(u))\in\cdot\}
\,\mathrm{d}u.
\]
It follows from (2.2) that
$\{\Pi_{z,k}^{t}:t\geq1\}$ is tight. By the Feller property, every
weak limit as $t\to\infty$ is invariant. Consequently, $\Pi_{z,k}^t(\cdot)$ converges weakly
to $\widehat{\nu}_0$ as $t\to\infty$.

Given $\epsilon\in(0,1)$, choose $H>0$ such that $
\nu_0([0,H)^3\times\mathcal{M})
>1-\frac{\epsilon}{2}$. By Lemma \ref{lemma2}, there exists $\Theta>0$ such that
\[
\inf_{(z,k)\in[0,H]^3\times(0,\Theta]^2\times\mathcal{M}}
\mathbb{P}_{z,k}\left\{
\lim_{t\to\infty}\frac{\ln I_1(t)}t=\lambda_1,\quad
\lim_{t\to\infty}\frac{\ln I_2(t)}t=\max\{\lambda_1, \lambda_{\phi}\}
\right\}
\ge1-\frac{\epsilon}{2}.
\]

Since $[0,H)^3\times[0,\Theta)^2\times\mathcal{M}$ is open relative to $\mathbb{R}_+^5\times\mathcal{M}$, the Portmanteau theorem gives
\[
\liminf_{t\to\infty}\Pi_{z,k}^t([0,H)^3\times[0,\Theta)^2\times\mathcal{M})
\ge\nu_0^\partial([0,H)^3\times[0,\Theta)^2\times\mathcal{M})
>1-\frac{\epsilon}{2}.
\]
Thus there exists $T>0$ such that $\Pi_{z,k}^T([0,H)^3\times[0,\Theta)^2\times\mathcal{M})>1-\epsilon/2$.

Define the stopping time
\[
\tau:=\inf\{t\ge0:(S(t),V_1(t),V_2(t),I_1(t),I_2(t),r(t))\in [0,H]^3\times[0,\Theta)^2\times\mathcal{M}\}.
\]
Then
\[
\mathbb{P}_{z,k}\{\tau\le T\}
\ge
\frac1T\int_0^T\mathbb{P}_{z,k}\{(S(u),V_1(u),V_2(u),I_1(u),I_2(u),r(u))\in [0,H)^3\times[0,\Theta)^2\times\mathcal{M}\}\,\mathrm{d}u
>1-\frac{\epsilon}{2}.
\]

Since strong Markov property and Lemma \ref{lemma2} yield
\[
\begin{aligned}
\mathbb{P}_{z,k}\left\{
\lim_{t\to\infty}\frac{\ln I_1(t)}t=\lambda_1,\quad
\lim_{t\to\infty}\frac{\ln I_2(t)}t=\max\{\lambda_1, \lambda_{\phi}\}
\right\}
\ge
\left(1-\frac{\epsilon}{2}\right)
\mathbb{P}_{z,k}\{\tau\le T\}
\ge
\left(1-\frac{\epsilon}{2}\right)^2
\ge1-\epsilon.
\end{aligned}
\]
Because $\epsilon > 0$ is arbitrary, we obtain (\ref{2.2}). The proof of Theorem \ref{theorem1} is complete. 
\end{proof}

\section{Proofs of preliminary lemmas}
\label{app:prelim}

\begin{proof}[\bfseries Proof of Lemma 2.5]
By Theorem~\ref{ju}(iii) there exists $p>0$ such that
\begin{equation*}
\limsup_{t\to\infty}\int_{\mathbb{R}_+^5\times\mathcal M}(1+N)^{p+1}\,\mathrm{d}\widehat\Pi_t
\le\frac{C_p}{D_p}<\infty\qquad\text{a.s.}
\end{equation*}
Since $(1+N)^{p+1}$ has compact sublevel sets, Prokhorov's theorem implies that
$\{\widehat\Pi_t:\,t\ge1\}$ is almost surely relatively compact.

To verify that any limit is invariant we invoke
\cite[Theorem~2.2(ii)]{benaim2023}. The state space $\mathbb{R}_+^5\times\mathcal M$ is a locally compact
Polish space, and Theorem~\ref{ju}(i) already provides right-continuous
paths together with the joint $C_b$-Feller property. Set $W=(1+N)^{1/2}$. By
Itô's formula,
\begin{equation*}
\mathcal LW
=\frac{b_N}{2(1+N)^{1/2}}-\frac{a_N}{8(1+N)^{3/2}}
\le\frac{\breve\Lambda+\hat\mu}{2}-\frac{\hat\mu}{2}W .
\end{equation*}
Both $W$ and $\hat\mu W/2$ have compact sublevel sets. The continuous local
martingale $M_W$ appearing in It\^o's formula satisfies
\begin{equation}\label{eq:Mw-quadratic}
\frac{\mathrm{d}\langle M_W\rangle_t}{\mathrm{d}t}
=\frac{a_N(Z(t))}{4\bigl(1+N(t)\bigr)}\le C\bigl(1+N(t)\bigr).
\end{equation}
By \eqref{fangc2.2}, $\mathbb E_x\langle M_W\rangle_t\le C_xt$, so that $M_W$
is a square-integrable martingale. Doob's maximal inequality combined with the
Borel--Cantelli lemma along dyadic times then gives $M_W(t)/t\to0$ almost surely.
Consequently $(W,\mathcal LW)$ satisfies the extended generator condition and the
martingale strong law of large numbers required by that theorem, and every weak
limit obtained along a sequence $t_n\to\infty$ is an invariant probability
measure.
\end{proof}

\begin{proof}[\bfseries Proof of Lemma 2.6]
By Theorem~\ref{ju}(iii) there exists $p>0$ such that, on an event of
probability one,
\begin{equation*}
\limsup_{t\to\infty}\frac1t\int_0^t\bigl(1+N(u)\bigr)^{p+1}\,\mathrm{d}u
\le\frac{C_p}{D_p}<\infty .
\end{equation*}

Fix a sample path belonging to that event. Then there is a finite constant
\(K_\omega>0\) such that
\[
\sup_n\int_{\mathbb{R}_+^5\times\mathcal{M}}(1+N)^{p+1}\,\mathrm{d}\widehat{\Pi}_{T_n}\le K_\omega.
\]

Let $\pi$ be a weak limit of the sequence $\{\widehat\Pi_{T_n}\}$, the subsequence
being again indexed by $T_n$. Since $(1+N)^{p+1}$ is continuous, the
Portmanteau theorem yields
$\int_{\mathbb{R}_+^5\times\mathcal{M}}(1+N)^{p+1}\,\mathrm{d}\pi\le K_\omega$.
Choose a continuous cut-off function \(\chi_R\) that equals \(1\) on \(\{N\le R\}\) and
\(0\) on \(\{N\ge2R\}\), and put \(g_R=g\chi_R\). Since \(g_R\in C_b({\mathbb{R}_+^5\times\mathcal{M}})\), weak
convergence gives
\[
\int_{\mathbb{R}_+^5\times\mathcal{M}}g_R\,\mathrm{d}\widehat{\Pi}_{T_n}\longrightarrow\int_{\mathbb{R}_+^5\times\mathcal{M}} g_R\,\mathrm{d}\pi .
\]

On the other hand, \(|g|\le C(1+N)\), so for \(\eta=\widehat{\Pi}_{T_n}\) or
\(\eta=\pi\),
\begin{equation}\label{eq:truncation-error}
\int_{\mathbb{R}_+^5\times\mathcal{M}}|g-g_R|\,\mathrm{d}\eta
\le C\int_{\{N>R\}}(1+N)\,\mathrm{d}\eta
\le CK_\omega(1+R)^{-p}.
\end{equation}

 Consequently,
\[
\limsup_{n\to\infty}
\left|\int_{\mathbb{R}_+^5\times\mathcal{M}} g\,\mathrm{d}\widehat{\Pi}_{T_n}-\int_{\mathbb{R}_+^5\times\mathcal{M}} g\,\mathrm{d}\pi\right|
\le 2CK_\omega(1+R)^{-p}.
\]

Letting \(R\to\infty\) and using \(p>0\), the right-hand side tends to zero, and the
assertion follows.
\end{proof}

\begin{proof}[\bfseries Proof of Lemma 2.7]
We follow the proof of \cite[Lemma~3.6]{Hening2018}.
Fix $T>0$ and work in logarithmic coordinates. Let
$K\subset\mathbb R^d\times\mathcal M$ be compact, where
$d\in\{3,4,5\}$, and let $B\subset\mathbb R^d$ be a closed ball
of positive radius. Choose an open ball $D$ containing both $B$
and the continuous projection of $K$. By (H3), in each fixed regime
the diffusion killed upon leaving $D$ has a continuous, strictly
positive transition density \cite[Theorem~4.6]{KimSong2006}.
Fix $\ell\in\mathcal M$. From each initial regime, irreducibility
of $Q$ gives a path to $\ell$ with positive transition rates.
Requiring its jumps to occur in prescribed, separated subintervals
of $(0,T)$ and no other jumps to occur has positive probability.
Conditioning on these jump times and composing the killed densities
over $B$ gives, by compactness and finiteness of $\mathcal M$,
\[
  P_T(x,A\times\{\ell\})
  \ge c_{K,B,T,\ell}\,\operatorname{Leb}_d(A\cap B),
  \qquad x\in K,
\]
for some $c_{K,B,T,\ell}>0$ and every Borel set $A\subset\mathbb R^d$.

Thus every compact set is one-step small and hence petite.
Since $B$ and $\ell$ are arbitrary, every set having a section of
positive Lebesgue measure in some regime is reachable in one step
from every initial state. This proves irreducibility and rules out
any cyclic decomposition of period greater than one. Returning to
the original coordinates completes the proof.
\end{proof}

\begin{proof}[\bfseries Proof of Lemma 2.8]
Fix $T>0$. In logarithmic coordinates, each  boundary
diffusion has a locally Lipschitz drift and a constant nondegenerate
diffusion matrix. Thus, whenever an
invariant probability measure exists on that space, Doob's theorem
gives its uniqueness and convergence to it in total variation
from every initial state in that space
\cite[Theorem~1 and Remark~2]{KulikScheutzow2015}.

For the disease-free subsystem, the moment estimate gives tightness
of the expected occupation measures on the closed state space.
The Feller property and the Krylov--Bogoliubov theorem yield an
invariant probability measure $\nu_0$. Since $S,V_1,V_2$ are strictly
positive at every positive time, invariance gives
$\nu_0((0,\infty)^3\times\mathcal M)=1$. The preceding argument
then gives uniqueness.

On $I_1=0$ let $J$ denote the second strain. Its positive interior is invariant,
and
\begin{equation}\label{eq:logJ}
\ln J(t)=\ln j+\int_0^t\bigl[h(S_\phi(u),J(u),r(u))-c_4(r(u))-\frac{\sigma_5^2(r(u))}{2}\bigr]\,\mathrm{d}u
+\int_0^t\sigma_5(r(u))\,\mathrm{d}W_5(u).
\end{equation}
By properties (\ref{fangc2.3}), its family of occupation
measures is tight. Suppose that it admits no positive interior invariant
probability measure. Then, for any invariant probability measure $\pi$ of the
subsystem, restricting $\pi$ to the two invariant sets $\{J=0\}$ and $\{J>0\}$
and normalizing on the latter yields an invariant probability measure supported
on $E_\phi$, which contradicts the hypothesis. Hence $\pi=\widehat\nu_0$ is the
only invariant probability measure. Lemma~\ref{lem1} therefore shows
that the sample occupation measures started from any $j>0$ converge weakly to
$\widehat\nu_0$.

By uniqueness of the invariant probability measure together with
Lemma~\ref{lem1}, the sample occupation measures of this boundary
process converge weakly to $\widehat\nu_0$. Lemma~\ref{lem2} then gives,
\begin{equation}\label{eq:lambda-phi-integral}
\lim_{t\to\infty}\frac1t\int_0^t\bigl[h(S_\phi(u),J(u),r(u))-c_4(r(u))-\frac{\sigma_5^2(r(u))}{2}\bigr]\,\mathrm{d}u
=\lim_{t\to\infty}\int_{E_0}h(s,i_2,k)-c_4(k)-\frac{\sigma_5^2(k)}{2}\,\widehat\nu_0(\mathrm{d}z,\mathrm{d}k)=\lambda_\phi ,
\end{equation}
 Combining \eqref{eq:lambda-phi-integral} with the strong law of
large numbers for the stochastic integral with respect to $W_5$ in
\eqref{eq:logJ}, we obtain
\begin{equation}\label{eq:logJ-rate}
\lim_{t\to\infty}\frac{\ln J(t)}{t}=\lambda_\phi>0\qquad\text{a.s.},
\end{equation}
which contradicts (\ref{fangc2.5}). Hence the second-strain boundary system must admit a
positive interior invariant probability measure. By Lemma~\ref{lem3}
this measure is unique. It is denoted by $\mu_\phi$. Fix $T>0$ and let
$t=nT+s$ with $0\le s<T$. Using $\mu_\phi Q_s=\mu_\phi$ and the contractivity of
transition kernels in total variation,
\begin{equation}\label{eq:TV-decay}
\bigl\|Q_t(y,\cdot)-\mu_\phi\bigr\|_{\mathrm{TV}}
\le\bigl\|Q_{nT}(y,\cdot)-\widehat\mu_\phi\bigr\|_{\mathrm{TV}}
\longrightarrow0,\qquad y\in E_\phi,
\end{equation}
where the last step follows from the skeleton chain statement of
Lemma~\ref{lem3}, and $\widehat\mu_\phi$ denotes the image of
$\mu_\phi$ under $\iota_\phi$. This proves (\ref{eq:boundaryTV}).

Assume now that the system already starts from the stationary distribution
$\mu_\phi$. Since $h(s,i_2,k)-c_4(k)-\frac{\sigma_5^2(k)}{2}$ is integrable, the ergodic strong law of large numbers
yields
\begin{equation}\label{eq:ergodic-mean}
\lim_{t\to\infty}\frac{\ln J(t)-\ln J(0)}{t}
=\lim_{t\to\infty}\int_{E_0}h(s,i_2,k)-c_4(k)-\frac{\sigma_5^2(k)}{2}\,\widehat\mu_\phi(\mathrm{d}z)\qquad\text{a.s.},
\end{equation}
while $\ln J(t)/t$ tends to $0$ in probability and $\ln J(0)/t$ tends to $0$
almost surely. Hence (\ref{eq:stationaryf2}) holds.

Finally, on $E_0$ the sets $\{J=0\}$ and $\{J>0\}$ are two disjoint invariant
components. Take any $\pi\in\mathcal P_{\mathrm{inv}}(E_0)$ and let
$\theta=\pi(\{J=0\})$. Restricting $\pi$ to these two components and normalizing
each restriction produces two invariant probability measures: the one supported
on $\{J=0\}$ can only be $\widehat\nu_0$, whereas the one supported on $\{J>0\}$
is an invariant probability measure on $E_0$ with support in
$\{i_1=0,\ i_2>0\}$, and hence coincides with $\widehat\mu_\phi$ by uniqueness.
Since an invariant measure assigns no mass to the boundary on which $S$, $V_1$ or
$V_2$ vanishes, we have $\pi(\{J=0\})+\pi(\{J>0\})=1$, so that neither
normalization loses mass and
$$
\pi=\theta\,\widehat\nu_0+(1-\theta)\,\widehat\mu_\phi .
$$
This proves (\ref{eq:boundarymeasures}).
\end{proof}

\begin{proof}[\bfseries Proof of Lemma 2.9]
Let the second-strain boundary system and the disease-free system start from the
same $(s,v_1,v_2,k)$, let the initial value of the second strain be $j>0$, and
drive both systems by the same environmental chain and the same triple
$W_1,W_2,W_3$. Define
$$
D_S=\overline S-S_\phi,\qquad
D_1=\overline V_1-V_{1,\phi},\qquad
D_2=\overline V_2-V_{2,\phi} .
$$
Subtracting the corresponding equations of the two systems gives
\begin{equation}\label{eq:comparison-diff}
\left\{
\begin{aligned}
\mathrm{d}D_S&=\bigl[-(\alpha+\mu)D_S+\sigma D_1+h(S_\phi,J,r)J\bigr]\mathrm{d}t
+\sigma_1D_S\,\mathrm{d}W_1,\\
\mathrm{d}D_1&=\bigl[\alpha D_S-c_1D_1\bigr]\mathrm{d}t+\sigma_2D_1\,\mathrm{d}W_2,\\
\mathrm{d}D_2&=\bigl[\omega D_1-c_2D_2\bigr]\mathrm{d}t+\sigma_3D_2\,\mathrm{d}W_3,
\end{aligned}
\right.
\end{equation}
where all coefficients are evaluated at $r(t)$ and $D_S(0)=D_1(0)=D_2(0)=0$.

Set
$$
G_j(t)=\exp\Bigl\{\int_0^t\sigma_j(r(u))\,\mathrm{d}W_j(u)
-\frac12\int_0^t\sigma_j^2(r(u))\,\mathrm{d}u\Bigr\}>0,\qquad j=1,2,3,
$$
and let $R_S=D_S/G_1$, $R_1=D_1/G_2$, $R_2=D_2/G_3$. After the multiplicative
noise is removed by It\^o's formula, we obtain the pathwise system of ordinary
differential equations with random coefficients
\begin{equation}\label{eq:random-ode}
\left\{
\begin{aligned}
\dot R_S&=-(\alpha+\mu)R_S+\sigma\frac{G_2}{G_1}R_1
+\frac{h(S_\phi,J,r)J}{G_1},\\
\dot R_1&=\alpha\frac{G_1}{G_2}R_S-c_1R_1,\\
\dot R_2&=\omega\frac{G_2}{G_3}R_1-c_2R_2,
\qquad (R_S,R_1,R_2)(0)=0 .
\end{aligned}
\right.
\end{equation}
Fix a finite time horizon $T$. The coefficients are pathwise bounded on $[0,T]$,
and the off-diagonal coefficients together with the input are nonnegative.
Writing $R^-=\max\{-R,0\}$, we obtain, for some finite random constant
$C_{T,\omega}$,
$$
R_S^-(t)+R_1^-(t)+R_2^-(t)
\le C_{T,\omega}\int_0^t\bigl[R_S^-(u)+R_1^-(u)+R_2^-(u)\bigr]\,\mathrm{d}u,
\qquad t\le T .
$$
Gronwall's inequality then yields
$R_S^-(t)+R_1^-(t)+R_2^-(t)=0$. Consequently, almost surely, for all $t\ge0$,
$$
S_\phi(t)\le\overline S(t),\qquad
V_{1,\phi}(t)\le\overline V_1(t),\qquad
V_{2,\phi}(t)\le\overline V_2(t).
$$
Since $s\mapsto h(s,0,k)$ is nondecreasing,
$$
\frac1t\int_0^t\bigl[h(S_\phi(u),0,r(u))-b_1(r(u))\bigr]\,\mathrm{d}u
\le\frac1t\int_0^t\bigl[h(\overline S(u),0,r(u))-b_1(r(u))\bigr]\,\mathrm{d}u .
$$
Both integrands grow at most linearly and are integrable with respect to the
respective invariant probability measures. By Lemma~\ref{lem:comparison} and the
ergodic strong law of large numbers for the corresponding processes, the two
sides converge almost surely to
$\lambda_{1\mid\phi}\text{and}\lambda_1$,
respectively. Letting $t\to\infty$ gives $\lambda_{1\mid\phi}\le\lambda_1$.
\end{proof}

\end{document}